\documentclass[11pt,twoside]{article}
\usepackage[T1]{fontenc}
\usepackage{lmodern}
\usepackage[letterpaper,textwidth=6.24in,textheight=8.68in,centering,headheight=14pt]{geometry}
\usepackage{amsmath,amssymb,amsthm,mathtools,booktabs,enumitem}
\usepackage{graphicx}
\usepackage{microtype}
\usepackage{fancyhdr}
\usepackage[bookmarksnumbered=true,hidelinks,pdfusetitle]{hyperref}
\usepackage{bookmark}
\setlist{itemsep=2pt,parsep=0pt,topsep=4pt}
\numberwithin{equation}{section}
\newtheorem{theorem}{Theorem}[section]
\AddToHook{env/theorem/begin}{\interlinepenalty=1000}
\newtheorem{proposition}[theorem]{Proposition}
\newtheorem{lemma}[theorem]{Lemma}
\newtheorem{corollary}[theorem]{Corollary}
\newcommand{\eps}{\varepsilon}
\newcommand{\lead}[1]{\par\smallskip\noindent\textit{#1.}\enspace}
\title{\textbf{Strictly convex Schiffer and Berenstein
  counterexamples in every dimension}}
\author{Matthew J. Colbrook and George Stepaniants}
\date{January 3, 2027}

\newcommand{\R}{\mathbb R}
\newcommand{\Normal}{\mathbf n}
\newcommand{\cD}{c_{\mathrm D}}
\newcommand{\cN}{c_{\mathrm N}}
\newcommand{\Q}{\mathbb Q}
\newcommand{\Z}{\mathbb Z}
\newcommand{\den}{\operatorname{den}}
\newcommand{\htn}{\operatorname{ht}}
\newcommand{\ord}{\operatorname{ord}}
\hypersetup{
  pdfsubject={Constant Cauchy data for the Helmholtz equation on strictly convex domains},
  pdfkeywords={Schiffer conjecture, Pompeiu problem, Berenstein conjecture,
    Helmholtz equation, constant Cauchy data, spherical harmonics, Diophantine approximation}
}

\begin{document}

\maketitle
\begin{abstract}
We disprove the Schiffer, Pompeiu and Berenstein conjectures in every dimension $n\ge2$, even for strictly convex domains. More generally, let $a,b\in\mathbb{R}$ be any two constants, not both zero. We give an analytic construction of a sequence of pairwise nonsimilar bounded strictly convex domains $\Omega_j\subset\mathbb{R}^n$ with real-analytic boundary on which $(\Delta+1)u=0$ has a solution with $u=a$ and $\partial_{\mathbf{n}}u=b$ on $\partial\Omega_j$. For each $j$ the same problem has a solution on a ball $B_{R_j}$, where $R_j\to\infty$. The Hausdorff distance between $\partial\Omega_j$ and $\partial B_{R_j}$ is $o(R_j^{-1/2})$. After rescaling, $\partial\Omega_j$ converges to the unit sphere in $C^2$. We seek a perturbation of a ball for which the Fourier transform of $a\mathbf1_\Omega\,dx+b\,dS_{\partial\Omega}$ vanishes on the unit sphere. We choose the radius so that small divisors allow the linear and quadratic terms to balance in one or two spherical harmonics. To estimate the remaining small divisors at the same radius we use Vojta's truncated height inequality.
\end{abstract}%
\begin{NoHyper}
\renewcommand{\thefootnote}{}
\end{NoHyper}

\section{Introduction}\label{ch:theorem}
On a ball, infinitely many distinct positive Neumann eigenvalues
admit an eigenfunction that is constant on the boundary. Similarly,
infinitely many Dirichlet eigenvalues admit an eigenfunction with
constant normal derivative. Among bounded domains with smooth
connected boundary, either property characterises the ball, as
Berenstein \cite{Berenstein} proved in the plane and Berenstein
and Yang \cite{BY} proved in higher dimensions. Schiffer conjectured
that a single such Neumann eigenvalue suffices
(see \cite[Problem~80, p.~688]{Yau} for the planar formulation).
Berenstein \cite{Berenstein} posed the analogous problem for a
single Dirichlet eigenvalue.

We consider the more general problem of prescribing both the
boundary value and the normal derivative. Let $\Omega\subset\R^n$
be a bounded domain with exterior unit normal $\Normal$. We fix
the frequency at one and seek a real-valued solution of
\begin{equation}\label{eq:main-pde}
 (\Delta+1)u=0\quad\text{in }\Omega,\qquad
 u=a,\quad\partial_{\Normal}u=b\quad\text{on }\partial\Omega.
\end{equation}
The cases $(a,b)=(1,0)$ and $(a,b)=(0,1)$ correspond to the
Schiffer and Berenstein problems, respectively. If $a\ne0$, we
can divide $u$ by $a$ and prescribe $q=b/a$. Even for
complex-valued solutions, $q$ must be real, since Green's identity
applied to $u$ and $\overline u$ gives
$(q-\overline q)|a|^2|\partial\Omega|=0$.

\begin{theorem}\label{thm:main}
Let $n\ge2$ and fix either $(a,b)=(1,q)$ with $q\in\R$ or
$(a,b)=(0,1)$. There exists a sequence of pairwise nonsimilar
bounded strictly convex domains $\Omega_j\subset\R^n$ with
real-analytic boundary, none of which is a ball, such that
\eqref{eq:main-pde} admits a real-valued sign-changing solution
$u_j\in C^\infty(\overline{\Omega_j})$ for each $j$.
Moreover, there are radii $R_j\to\infty$ such that
\eqref{eq:main-pde} also has a solution on the ball $B_{R_j}$
centred at the origin. The boundary of $\Omega_j$ is a radial
graph $r=R_j+h_j$ with
\[
 \|h_j\|_\infty=o(R_j^{-1/2}),\qquad
 \|h_j/R_j\|_{C^2(S^{n-1})}=o(1).
\]
\end{theorem}

Thus the ball and the perturbed domain admit the same Cauchy
data at the same frequency. Even before rescaling, the Hausdorff
distance between their boundaries tends to zero. The domains depend on the prescribed data. The cases $(1,0)$
and $(0,1)$ disprove the Schiffer and Berenstein conjectures,
respectively.\footnote{In the Dirichlet case the change of sign is essential.
By Serrin's symmetry theorem \cite[Theorem~2]{Serrin}, a smooth
domain admitting a solution of one sign must be a ball.}

\lead{The Pompeiu problem}
Pompeiu \cite{Pompeiu} asked whether a continuous function is
determined by its integrals over all rigid motions of a given
planar set. A domain in $\R^n$ has the \emph{Pompeiu property}
if the only continuous function on $\R^n$ for which all these
integrals vanish is the zero function. The Pompeiu conjecture asserted that every bounded Lipschitz domain in \(\mathbb R^n\) with boundary homeomorphic to \(S^{n-1}\) has this property unless it is a ball. Brown, Schreiber and Taylor
\cite[Theorem~4.1]{BST} characterised the Pompeiu property in the
plane in terms of the complex quadrics contained in the zero set
of the Fourier--Laplace transform of the indicator function.

Suppose that $\Omega$ is a bounded Lipschitz domain with connected
exterior. Williams \cite{Williams} proved that if $\Omega$ fails
to have the Pompeiu property, then some dilation of $\Omega$
admits a solution of \eqref{eq:main-pde} with $(a,b)=(1,0)$.
In this case $\partial\Omega$ is necessarily real analytic
\cite{Williams81}. The converse follows from Green's identity
applied to plane waves (Section~\ref{sec:moments}). Hence the
domains in Theorem~\ref{thm:main} with $q=0$ also disprove the
Pompeiu conjecture for strictly convex domains.

\lead{Counterexamples}
In~\cite{CSplane}, we gave a counterexample to the planar Schiffer and
Pompeiu conjectures. The domain constructed in~\cite{CSplane} is
simply connected, has real-analytic boundary and possesses tenfold
rotational symmetry. In a subsequent preprint, Cao-Labora and de Dios
Pont~\cite{CDP} constructed infinitely many planar counterexamples.\footnote{A joint account of the two constructions is available at
\url{https://pompeiu-schiffer.org/}.}
Guo \cite{Guo,GuoInf} constructed convex examples in dimensions
$2$--$18$, $20$ and $21$, and in infinitely many higher dimensions,
both odd and even.
In joint work with Cakoni and Levitin~\cite[Theorem~1.4]{CCLS},
we perturbed the tenfold-symmetric domain of~\cite{CSplane} to
construct infinitely many non-convex planar domains that are
non-scattering for the same incident wave.

The first counterexample to Berenstein's conjecture was obtained by
Colbrook, Sadeghi and Stepaniants~\cite{CSS} by adapting the
construction in~\cite{CSplane} to the overdetermined Dirichlet
problem. The domain constructed in~\cite{CSS} has real-analytic
boundary and thirteenfold rotational symmetry, and the corresponding
eigenfunction changes sign.
Guo \cite{Guo,GuoB} obtained strictly convex examples in dimensions
two and four and a convex example in dimension fourteen.

For each of the three conjectures, it remained open whether
counterexamples exist in every dimension $n\ge2$, even without
assuming convexity.

\lead{General constant Cauchy data}
Willms and Gladwell \cite{WG} and Williams \cite{Williams02}
considered the problem with both constants nonzero. The change
of variable $v=u-a$ in \eqref{eq:main-pde} gives
\[
 (\Delta+1)v=-a\quad\text{in }\Omega,\qquad
 v=0,\quad\partial_{\Normal}v=b\quad\text{on }\partial\Omega.
\]
Suppose that $\Omega$ is a smooth convex planar domain of positive
curvature and nonconstant width, and has the Pompeiu property.
Dalmasso \cite{Dalmasso10} proved that, for fixed
$b\ne0$, only finitely many pairs $(\lambda,\gamma)$ admit a
solution of $\Delta v+\lambda v+\gamma=0$ with the above
boundary conditions.

Wheeler \cite{Wheeler}
constructed branches of noncircular domains bifurcating from
the disc, with boundary value one and constant normal derivative
$b<0$. Both the frequency $k$ and $b$ are unknowns in the
bifurcation problem. After rescaling to frequency one, the normal
derivative is $b/k$. In Theorem~\ref{thm:main}, we prescribe this
quantity in advance and allow either sign.

\lead{Restrictions on the eigenvalue}
Let $\lambda_j^{\rm D}$ and $\lambda_j^{\rm N}$ denote the Dirichlet
and Neumann eigenvalues, respectively, in nondecreasing order
and counted with multiplicity, starting with $\lambda_1^{\rm N}=0$
in the Neumann case.
Suppose that a Neumann eigenfunction with eigenvalue $\lambda>0$
is constant on the boundary. Its gradient vanishes there, so its
partial derivatives are Dirichlet eigenfunctions with eigenvalue
$\lambda$. If the boundary is smooth and connected and $\Omega$
is not a ball, the Dirichlet multiplicity of $\lambda$ is at
least $n+1$ \cite[Theorem~1]{AS}.

Several results show that $\Omega$ must be a ball if $\lambda$
is sufficiently low in the spectrum. For convex domains in
dimension $n\ge3$, Aviles \cite[Theorem~1(b)(ii)]{Aviles}
proved this for $\lambda<\lambda_{2n+2}^{\rm N}$. In the plane,
Deng \cite{Deng} proved the corresponding result for
$\lambda<\lambda_8^{\rm N}$ on smooth domains with connected
boundary, and for $\lambda<\lambda_{13}^{\rm N}$ if the domain
is also strictly convex and centrally symmetric.
For $\lambda=\lambda_2^{\rm D}$, the conclusion holds without
convexity by the results of Berenstein \cite{Berenstein} in the
plane and Dai, Liu and Sun \cite{DLS} in all dimensions.
For general constant Cauchy data, Dalmasso
\cite[Theorem~1]{Dalmasso14} considered nonconstant solutions
$u\in C^2(\overline\Omega)$ of $\Delta u+\lambda u=0$ on
$C^1$ domains. He proved that $\Omega$ must be a ball if
$\lambda\le\lambda_1^{\rm D}$, or if $\lambda\le\lambda_2^{\rm D}$
and $\Omega$ is convex and symmetric about a hyperplane.

\lead{Local rigidity and high frequencies}
The rescaled domains in Theorem~\ref{thm:main} converge to the
unit ball in $C^2$, but the frequency tends to infinity. Indeed,
$v_j(x)=u_j(R_jx)$ satisfies
\[
 (\Delta+R_j^2)v_j=0\quad\text{in }R_j^{-1}\Omega_j,\qquad
 v_j=a,\quad\partial_{\Normal}v_j=R_jb
 \quad\text{on }\partial(R_j^{-1}\Omega_j).
\]
In the Schiffer and Berenstein problems the index of the eigenvalue
$R_j^2$ also tends to infinity. Indeed, the rescaled domains
contain a fixed ball $B$ for all sufficiently large $j$. By the
min--max principle and domain monotonicity,
\[
 \lambda_\ell^{\rm N}(R_j^{-1}\Omega_j)\le
 \lambda_\ell^{\rm D}(R_j^{-1}\Omega_j)\le\lambda_\ell^{\rm D}(B)
\]
for every fixed $\ell$.

Agranovsky \cite{Agranovsky} proved that an analytic family of
planar domains with real-analytic boundaries, starting at a disc
and admitting an analytic branch of Schiffer eigenvalues, consists
entirely of discs. In any dimension, consider a $C^{1,\alpha}$
deformation of the unit ball whose initial normal velocity has a
nonzero spherical harmonic component of degree at least two.
Kobayashi \cite[Corollary~2]{Kobayashi} proved that along any
sequence of Schiffer domains in this family approaching the initial
ball, the corresponding eigenvalues must tend to infinity, provided
none of the domains is a ball. Canuto \cite{Canuto} obtained
stability results for classes of perturbations that depend on the
chosen radial Neumann eigenvalue of the ball. For infinitesimal
rigidity in both problems, see Seck
\cite[Theorem~6.3 and Proposition~6.4]{Seck}.

For smooth uniformly convex planar domains, Dai, Sun, Wei and
Zhang \cite[Theorems~1.1--1.2 and Remark~3.15]{DSWZ} proved that
in either problem the domain must be a disc above a frequency
threshold that depends on the domain. For the planar Schiffer problem,
Gui, Hu, Hu and Li \cite[Theorems~1.1--1.2]{GHHL} obtained a
uniform bound on the normalised Hausdorff distance to a disc
and constructed strictly convex noncircular examples with
$k\,\operatorname{diam}\Omega$ arbitrarily large.

\subsection{Outline of the proof}
Our planar construction \cite{CSplane}, also formalised in Lean
\cite{CSLean}, used a conformal map of the unit disc. To treat all
dimensions simultaneously, we seek a domain whose boundary is a
radial graph $r=R+h$ over a sphere of radius $R$. Green's identity
leads to a system of moment equations for $h$, one for each
spherical harmonic. When $h=0$, only the equation for the constant
harmonic remains. Its solutions give a discrete sequence of radii
tending to infinity.

The linearisation about each ball is diagonal in spherical
harmonics. A small diagonal entry allows the linear and
quadratic terms in the corresponding equation to balance
for small $h$. For $n\ge4$, the square of a zonal
harmonic of even degree $N$ has a nonzero projection onto the
harmonic itself. Thus a single quadratic equation determines
the leading term of $h$. In the plane, $\cos^2(N\phi)=(1+\cos(2N\phi))/2$
has no component of degree $N$. We therefore use both
$\cos(N\phi)$ and $\cos(2N\phi)$, whose product has a component
of degree $N$. In dimension three the square of a zonal harmonic
of even degree also has a nonzero projection onto the harmonic
itself. However, with the normalisation used in
Section~\ref{sec:solve}, the other product coefficients are no
longer uniformly bounded. We overcome this difficulty by using
a zonal harmonic of degree $N$ and a second harmonic of the same
degree with azimuthal order $M$. These two harmonics have the
same radial factor. Thus only in the plane do we need to make
two distinct divisors small.

\begin{figure}[t]
  \centering
  \includegraphics[width=\textwidth]{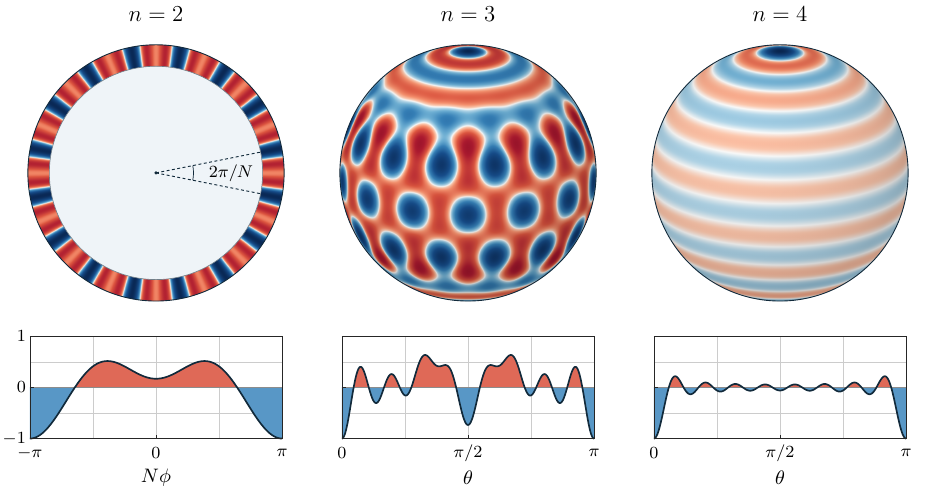}
  \small
  \caption{The distinguished modes in dimensions two, three
    and four. Red and blue indicate outward and inward radial
    displacements, respectively. Each profile is normalised to
    have maximum modulus one. In the plane, the dashed radii
    delimit one period of
    $\sqrt{2}\cos(N\phi)-\cos(2N\phi)$.
    For $n=3$, we take $M=14$ and plot the restriction to
    the meridian $\phi=0$ below. For $n=4$, we show a
    three-dimensional section containing the axis of symmetry.
    In the last two plots, $\theta$ denotes the polar angle.}
  \label{fig:boundary-modes}
\end{figure}

We call these the \emph{distinguished modes}.
Figure~\ref{fig:boundary-modes} illustrates their contribution
to the radial displacement $h$. We have taken $N=16$ so that
the oscillations are visible. In the proof, $N\to\infty$ and
$\|h/R\|_{C^2}\to0$.

To solve the remaining equations by contraction, we need
estimates on the other small divisors. The implicit parametrisation
\eqref{eq:implicit} compensates for the rapid radial growth of
the Bessel factors, so we need not truncate the system.

In Section~\ref{sec:construction} we reduce Theorem~\ref{thm:main}
to estimates for Bessel functions and their derivatives
(Proposition~\ref{mh:prop:bifQnonlinear}). A product of two cosines
has at most two frequencies, whereas a product of two spherical
harmonics can involve many degrees. Thus the first bound in
\eqref{mh:eq:bifQsum} involves a maximum in the plane and a sum
in higher dimensions.

The difficulty is to prove these estimates at the same radii
for which the linear and quadratic terms balance. In the oscillatory
range a small divisor corresponds to a Bessel phase close to a
point of an arithmetic progression. If the estimates fail at
every candidate radius, there are many such coincidences.
We use Vojta's truncated height inequality (Proposition~\ref{prop:V})
to deduce polynomial relations among the indices and show that
these are incompatible with the derivatives of the phase.

Section~\ref{sec:height} gives the counting arguments. We find
the required radii in Section~\ref{sec:plane} for $n=2$
(Theorem~\ref{mv:main}) and in Sections~\ref{sec:higher}
and~\ref{sec:osc} for $n\ge3$ (Theorem~\ref{mh:vq:main}).
All implied constants may depend on the dimension and boundary data.

\small\noindent
\textbf{AI declaration}
We began working on the constructions in this paper in August 2026. We used OpenAI's ChatGPT 5.6, 6.1-6.3 to help us with several of the estimates used in the proofs. We independently checked all the mathematics and take full responsibility for the results, proofs and manuscript.\normalsize

\section{The analytic construction}\label{sec:construction}
Suppose that \eqref{eq:main-pde} has a solution on the ball of
radius $R$ centred at the origin. We seek a nonconstant $h$ for
which the same holds on the domain bounded by $r=R+h$. To exclude
translations of the ball, we require $h$ to be even.

\subsection{The moment equation}\label{sec:moments}
Let $(\cD,\cN)=(a,b)/\sqrt{a^2+b^2}$. If $u$ solves
\eqref{eq:main-pde} with these normalised data and $(\Delta+1)v=0$
in a neighbourhood of $\overline\Omega$, Green's identity gives
\[
 0=\int_{\partial\Omega}(\cN v-\cD\partial_{\Normal}v)\,dS
   =\cD\int_\Omega v\,dx+\cN\int_{\partial\Omega}v\,dS .
\]
See also the integral formulation of Willms, Chamberland and
Gladwell \cite[Theorem~1]{WCG}. Taking $v(x)=e^{-\mathrm i\omega\cdot x}$
with $|\omega|=1$ gives
\begin{equation}\label{eq:fourier}
 \widehat\mu(\omega)=0\qquad (|\omega|=1),\qquad
 \mu=\cD\mathbf1_\Omega\,dx+\cN\,dS_{\partial\Omega}.
\end{equation}
In the Schiffer case $\cos(\omega\cdot x)$ integrates to zero
over every rigid motion of $\Omega$, since orthogonal maps
preserve $|\omega|$ and translations only change the phase.

Conversely, let $\Omega$ be smooth with connected exterior and
suppose \eqref{eq:fourier} holds. The outgoing potential $V$ of
$\mu$ for $-(\Delta+1)$ has far-field pattern $C_n\widehat\mu(\omega)$
on the unit sphere, with $C_n\ne0$. Thus $V$ vanishes in the
exterior by Rellich's lemma and unique continuation. It is
continuous across $\partial\Omega$ and the single-layer jump
relation gives
\[
 \partial_{\Normal}V_{\rm int}-\partial_{\Normal}V_{\rm ext}=\cN,
\]
with both derivatives in the direction of the exterior normal.
Since $(\Delta+1)V=-\cD$ in $\Omega$, $u=\Re V+\cD$ has the
required data and is smooth up to the boundary by elliptic
regularity. For a characterisation by layer potentials see
Williams \cite{Williams02}.

\lead{Expansion in spherical harmonics}
Let $\nabla_S$ and $\Delta_S$ denote the gradient and Laplacian
on the unit sphere. For $\nu=n/2-1$, $c=\nu+1$, $d=n-1$ and
$i\ge0$, define
\[
 g_i(r)=r^cJ_{i+\nu}(r),\quad
 d_i=\cD g_i+\cN g_i',\quad e_i^{\rm rad}=\cD g_i'-\cN g_i,\quad
 \lambda_i=i(i+n-2).
\]
On the ball of radius $R$ the moment of the constant harmonic is
\[
 \cD\int_0^R g_0(r)\,dr+\cN g_0(R)=d_1(R),
\]
since $g_1'=g_0$. The other moments vanish by symmetry.
Henceforth $R$ is a large zero of $d_1$, and we evaluate radial
functions at $R$ unless stated otherwise. The harmonics of degree
one lie in the kernel of the linearisation by translation
invariance. They are odd, so do not occur in $h$.

Let $N$ be even with $N\to\infty$ and $N=o(R)$. We impose the
following additional symmetries.
\begin{itemize}[nosep]
\item For $n=2$, reflection in $x_2=0$ and rotation through
$2\pi/N$ give the basis $E_i(\phi)=\cos(i\phi)$, $i=0,N,2N,\ldots$.
\item For $n=3$, the same reflection and rotation through
$2\pi/M$ in the $(x_1,x_2)$-plane give the real harmonics of
even degree $i$ and orders $0,M,2M,\ldots$ up to $i$, with
cosine dependence on the azimuthal angle. We choose $M$ in
Section~\ref{sec:solve}.
\item For $n\ge4$, invariance under orthogonal maps fixing an
axis pointwise gives $E_i=(1+i)Z_i$ for even $i$, with $Z_i$
the zonal harmonic normalised to equal one at the pole.
\end{itemize}
In dimension three we suppress the azimuthal order in the
notation. Sums over harmonics include all the allowed orders,
whereas sums over degrees count each degree once.
Let $[f]_i$ denote the coefficient of $E_i$ in $f$ and
let $C_{ijk}=[E_jE_k]_i$.

By the plane-wave expansion, \eqref{eq:fourier} is equivalent to
the vanishing of the integrals of $r^{-\nu}J_{i+\nu}(r)E_i$
against $\mu$. Each degree has a nonzero multiplier and averaging
over the symmetries leaves only the invariant harmonics. See
\cite[(10.12.3)]{DLMF} for $n=2$ and \cite[Theorem~3]{BS} for $n\ge3$.

In polar coordinates the volume element is $r^d\,dr\,d\omega$,
and the surface element of the graph $r=R+h$ is
$(R+h)^d\sqrt{1+|\nabla_S h|^2/(R+h)^2}\,d\omega$.
Subtracting the moments of the ball gives
\begin{equation}\label{eq:reduced-moment}
 \left[\int_0^h d_i(R+y)\,dy+\cN g_i(R+h)
 \left(\sqrt{1+\frac{|\nabla_S h|^2}{(R+h)^2}}-1\right)\right]_i=0.
\end{equation}
\lead{An implicit parametrisation}
For fixed $R$ and large $i$, the leading term in the power series
for $J_{i+\nu}$ gives $g_i(R+y)/g_i(R)\sim(1+y/R)^{i+n-1}$.
Even a small outward displacement can therefore produce a large
relative change in $g_i$. We compensate for this growth by
parametrising $h$ implicitly. For $T>0$, let
\begin{equation}\label{eq:implicit}
 h=P(h),\qquad P(y)=T\sum_j z_j(1+y/R)^{-j}E_j.
\end{equation}
We show in Section~\ref{sec:solve} that
$|P|+|P_y|+|\nabla_S P|/R=o(1)$ for $|y|\le1$.
To expand the moments in powers of $z$, define
\[
 Q=\frac{\nabla_S P\cdot\nabla_S P}{(R+y)^2},\qquad
 F(A,B)=\sqrt{(1-A)^2+B}-(1-A).
\]
The dot product is bilinear over $\mathbb C$. We choose the
branches of the square root and logarithm that take the values
one and zero, respectively, at $P=P_y=Q=0$. Then the left-hand
side of \eqref{eq:reduced-moment} equals
\begin{equation}\label{eq:contour}
 \left[\oint_{|y|=1}
 \left(-d_i(R+y)\log(1-P/y)
  +\cN g_i(R+y)\frac{F(P_y,Q)}{y-P}\right)
       \frac{dy}{2\pi\mathrm i}\right]_i .
\end{equation}
Indeed, $h$ is the unique zero of $y-P(y)$ inside the contour and
\[
 \frac{1-P_y}{y-P}=\frac1y+\partial_y\log(1-P/y).
\]
For the first term in \eqref{eq:contour}, let $D$ be the
primitive of $d_i(R+y)$ with $D(0)=0$. Apply the residue
theorem to $D(y)(1-P_y)/(y-P)$ and integrate by parts.
For the second term use
$(1-P_y(h))\nabla_S h=\nabla_S P(h)$.

The linear term in \eqref{eq:contour} is $Td_i z_i$. For
$d_i\ne0$, division by $Td_i$ gives
$G_i=z_i+\sum_{l\ge2}G_i^{[l]}$, with $G_i^{[l]}$ homogeneous
of degree $l$ in $z$. Since $F(A,B)=B/2+O(|AB|+|B|^2)$,
\begin{equation}\label{mh:eq:bifQsecond}
 G_i^{[2]}=\frac{T}{2d_i}\sum_{j,k} C_{ijk} z_jz_k
 \left(d'_i-\frac{j+k}{R}d_i
       +\cN g_i\frac{\lambda_j+\lambda_k-\lambda_i}{2R^2}\right).
\end{equation}
Here $2[\nabla_S E_j\cdot\nabla_S E_k]_i
=(\lambda_j+\lambda_k-\lambda_i)C_{ijk}$ by the product rule
for $\Delta_S$. We shall also use Bessel's equation in the form
\begin{equation}\label{mh:eq:bifQode}
 g_i''=\frac d r g_i'+\left(\frac{(i+\nu)^2-c^2}{r^2}-1\right)g_i.
\end{equation}

\subsection{The spectral criterion}\label{mh:sec:bifQnonlinear}
Suppose first that $i,j,k=o(R)$. By \eqref{mh:eq:bifQode},
\[
 d_i'=e_i^{\rm rad}+o\bigl(|d_i|+|e_i^{\rm rad}|\bigr).
\]
Thus for the distinguished degrees we require
$|d_i|\asymp T|e_i^{\rm rad}|$ so that the linear and quadratic
terms can balance. For degrees comparable to $R$ the angular
derivatives in \eqref{mh:eq:bifQsecond} also contribute at
leading order.

Let $\mathcal I$ denote the degrees of the invariant harmonics
and $\mathcal P$ the distinguished degrees. Thus
\[
 (\mathcal I,\mathcal P)=(N\Z_{\ge0},\{N,2N\})\quad(n=2),\qquad
 (\mathcal I,\mathcal P)=(2\Z_{\ge0},\{N\})\quad(n\ge3).
\]
The degrees in $\mathcal I\setminus\mathcal P$ are
\emph{complementary}. We need small divisor estimates only on
\[
 \mathcal I_{\rm fin}=\{i\in\mathcal I:i+\nu\le A_*R\},\qquad
 A_*=8(1+|\cD/\cN|)\quad (\cN\ne0),\qquad A_*=8\quad (\cN=0).
\]
Let $h_0=N/R$. Normally $\gamma_i=h_0$ and $v_i=1$.
For $q<0$ the two terms in $d_i$ can cancel even when $i+\nu>R$.
We therefore allow one exceptional degree $e_*\in\mathcal I$
when $n\ge3$, with $e_*\asymp R$ and $e_*+\nu\le A_*R/2$.
In this case we change only
\[
 \gamma_{e_*}=h_0^2,\qquad
 v_i=1+\frac R{N+|i-e_*|}\quad(i\ne e_*).
\]
For $i\in\mathcal I_{\rm fin}$, define
\[
 W_i=\left|1-\cN^2(i+\nu)^2/R^2\right|+R^{-1}+\cN^2\gamma_i,
 \qquad Q_i=W_i\left|\frac{e_i^{\rm rad}}{d_i}\right|,
\]
with $Q_i=\infty$ if $d_i=0$. Let $L_i=T(1+Q_i)$ on
$\mathcal I_{\rm fin}$ and $L_i=T$ elsewhere. We use
$(\tau_n,p_n)=(0,\infty)$ for $n=2$ and $(\tau_n,p_n)=(1,1)$
for $n\ge3$.

\begin{proposition}[Spectral criterion]\label{mh:prop:bifQnonlinear}
Suppose that $N,R\to\infty$ as above and that $T,\delta>0$
satisfy
\[
 T N^{2\tau_n}+T N^{2+\tau_n}/R=o(1),\qquad
 \delta=o(N^{-\tau_n/3}).
\]
For $i\in\mathcal P$, suppose that the ratios
$\delta_i^*=d_i/(T e_i^{\rm rad})$ are well defined, have the
same sign and satisfy $|\delta_i^*|\asymp1$. If
\begin{equation}\label{mh:eq:bifQsum}
 \|(v_iL_i)_{i\in\mathcal I_{\rm fin}\setminus\mathcal P}\|_{\ell^{p_n}}\ll\delta,
 \qquad \sum_{\substack{i\in\mathcal I\setminus\mathcal P\\i\le2\max\mathcal P}} L_i\ll\delta^2,
\end{equation}
then, for all sufficiently large $R$, there exists a strictly
convex domain with real-analytic boundary $r=R+h$ on which
\eqref{eq:main-pde} has a solution with data $(\cD,\cN)$.
The domain is not a ball and $\|h/R\|_{C^2}=o(1)$.
\end{proposition}

The second bound in \eqref{mh:eq:bifQsum} stops at
$2\max\mathcal P$ since above this degree every quadratic term
contains a complementary mode. Its weight supplies an extra
factor of $\delta$.

\subsection{Solving the moment equation}\label{sec:solve}
We prove Proposition~\ref{mh:prop:bifQnonlinear} in a weighted
$\ell^1$ space.
The choice of basis matters since the coefficients $C_{ijk}$
in \eqref{mh:eq:bifQsecond} need not be uniformly bounded.

\lead{Products of spherical harmonics}\label{tool:angular-product}
A product of two cosines is a sum of at most two cosines with
coefficients of modulus at most one. For $n\ge3$, consider first
the zonal harmonics $E_i=(1+i)Z_i$ and let $C^z_{ijk}=[E_jE_k]_i$.
Suppose that $j\le k$. The only degrees that occur are
$i=j+k-2l$ for $0\le l\le j$. With $p=j+k-l$, the Gegenbauer
product formula \cite[(18.18.22)]{DLMF} and Stirling's formula give
\[
 C^z_{ijk}\asymp
 \left(\frac{(1+p)(1+l)(1+j-l)(1+k-l)}
 {(1+j)^2(1+k)^2}\right)^{\nu-1}.
\]
For $n\ge4$, we obtain $C^z_{NNN}\asymp1$ and
$C^z_{ijk}\ll1$. The second estimate fails for $n=3$ since
$\nu-1=-1/2$. For instance, $C^z_{2N,N,N}\asymp\sqrt N$.
In this case we exploit the freedom to choose the azimuthal order.

\lead{Products on the two-sphere}
Let $Y_j^m$ be the standard complex spherical harmonics,
orthonormal for normalised surface measure on $S^2$ and zero
for $|m|>j$. Fix an order $u$ in degree $i$, and let $n_m=u-m$
and $D_i=2i+1$. Then
\[
 w_m=\langle Y_j^m Y_k^{n_m},Y_i^u\rangle,\qquad
 U^2=\sum_m |w_m|^2
 =\frac{D_jD_k}{D_i}\frac{1+i}{(1+j)(1+k)}C^z_{ijk}
 \asymp C^z_{ijk}.
\]
Indeed, we may sum over both orders since the integral vanishes
unless they add to $u$. By the addition formula, $U^2$ is the
eigenvalue in degree $i$ of the operator with kernel $D_jD_kZ_jZ_k$,
namely the coefficient of $Z_i$ divided by $D_i$.

Let
$A_m=\sqrt{(\lambda_j-m(m+1))_+}$ and
$B_m=\sqrt{(\lambda_k-n_m(n_m-1))_+}$. Then
\[
 (\lambda_i-\lambda_j-\lambda_k-2m n_m)w_m
     =A_mB_mw_{m+1}+A_{m-1}B_{m-1}w_{m-1}.
\]
This follows by applying $-\Delta_S=J_1^2+J_2^2+J_3^2$ to
$Y_j^mY_k^{n_m}$, since the angular momentum operators satisfy
$J_3Y_j^m=mY_j^m$ and $(J_1+\mathrm iJ_2)Y_j^m=A_mY_j^{m+1}$.

Suppose that $i\ge\max(j,k)$, $b=\min(j,k)>0$ and $g=1+j+k-i\ge1$.
The estimate for $C^z_{ijk}$ gives $U^2\ll\sqrt{b/g}$. We multiply
the recurrence by $\overline{w_m}/(jk)$ and sum over $m$. Let
$v_m=|w_m|$. Taking absolute values on the right and using
$2A_mB_m/(jk)\le P_m:=A_m^2/j^2+B_m^2/k^2$, we obtain
\[
 \tfrac12\sum P_m(v_{m+1}-v_m)^2
 \le\left(2+1/j+1/k-\frac{\lambda_i-\lambda_j-\lambda_k}{jk}\right)U^2
 \ll (g/b)U^2,
\]
where we used
\[
 (P_m+P_{m-1})/2+2mn_m/(jk)
 =2+1/j+1/k-(m/j-n_m/k)^2
\]
on the support of $w_m$. Since $P_m\gg1$ for $|m|\le .9j$,
we sum successive differences of $v_m^2$ from a minimum on
this interval and apply Cauchy--Schwarz to obtain
\begin{equation}\label{pair:edge}
 |w_a|^2\ll U^2(1/j+\sqrt{g/b})\ll1
 \qquad (|a|\le .88j).
\end{equation}
If $jk=0$, the bound $|w_a|\ll1$ follows directly from
orthonormality.

\lead{Choice of the azimuthal order}
For even $N$, let $t_m=\int Y_N^0|Y_N^m|^2$ and $b_m=(-1)^m t_m$.
If $M>0$ and $V_M=\sqrt2\,\Re Y_N^M$, integration in longitude gives
\[
 \langle V_M^2,Y_N^0\rangle=\langle Y_N^0 V_M,V_M\rangle=t_M .
\]
We seek $M\in(.85N,.88N)$ with $|t_M|\gg N^{-1/3}$.
Dividing $Y_N^0$ and $V_M$ by $t_M$ then makes both product
coefficients equal to one. The coefficient of the zonal harmonic
in its own square becomes $t_0/t_M=o(1)$ since the zonal product
formula gives $|t_0|\asymp N^{-1/2}$. The distinction between
the exponents $1/3$ and $1/2$ is important for the contraction.
With the parameters of Section~\ref{sec:reduction},
\[
 \frac{\delta}{|t_M|}\ll\delta N^{1/3}=o(1),
 \qquad
 \frac{\delta}{|t_0|}\asymp\delta N^{1/2}\to\infty.
\]

Let $R_v$ be the rotation through $\pi$ about the unit vector $v$,
and let $z$ denote the north pole. By the addition formula,
\[
 \sum_m\int Y_N^0(x)Y_N^m(R_v x)\overline{Y_N^m(x)}
 =D_N\int Y_N^0(x) Z_N(2(v\cdot x)^2-1)
 = Z_N(v\cdot z)\sum_m b_m .
\]
For the second equality we average $Y_N^0$ over rotations about
$v$ and compare with the case $v=z$. If $v\perp z$, the rotation
$R_v$ interchanges orders $m$ and $-m$ and fixes $Y_N^0$ since
$N$ is even. Hence only $m=0$ contributes to the sum of integrals.
Since $Z_N(0)=(-1)^{N/2}2^{-N}\binom{N}{N/2}$, we obtain
\[
 \left|\sum_m b_m\right|=|t_0/Z_N(0)|\asymp1 .
\]
For $i=j=k=N$ and $u=0$ we have $w_m=b_m$, since
$Y_N^{-m}=(-1)^m\overline{Y_N^m}$. Let $\lambda=N(N+1)$ and
$c_m=\lambda-m(m+1)$. The recurrence reduces to
\[
 (\mathcal D b)_m:=c_m(b_{m+1}-b_m)+c_{m-1}(b_{m-1}-b_m)
       =(4m^2-3\lambda)b_m .
\]
The coefficient on the right changes sign at $|m|=a$, where
$a=\sqrt{3\lambda}/2$. At distance $L=o(N)$ from either point it
has size $\asymp NL$. Since $c_m\asymp N^2$ there, the second
difference on the scale $L$ suggests the balance
$N^2/L^2=NL$, i.e.\ $L=N^{1/3}$.

With this choice of $L$, let $d_m=\big||m|-a\big|$ and
$p_m=\Re(4m^2-3\lambda+\mathrm i NL)^{-1}$.
By differentiation, the differences of $p_m$ of orders $j=1,2$
are $O(N^{-1}(L+d_m)^{-1-j})$. Hence for $|m|\le N$,
$|(\mathcal Dp)_m|\ll N(L+d_m)^{-3}=(1+d_m/L)^{-3}$.
By symmetry of $\mathcal D$,
\[
 1\ll\left|\sum_m b_m\left(1-(4m^2-3\lambda)p_m+
                 (\mathcal D p)_m\right)\right|
 \ll\sum_m |t_m|(1+d_m/L)^{-2}.
\]
The weights sum to $O(L)$ and their sum outside
$.85N<|m|<.88N$ is $O(L^2/N)=o(1)$. Since
$\sum_m|t_m|^2=U^2\asymp1$, each $|t_m|$ is bounded. Thus
the maximum of $|t_m|$ on this interval is at least a constant
times $L^{-1}=N^{-1/3}$. By symmetry we may choose $M>0$.

We now specify the real basis for $n=3$. For
$a\in M\Z_{\ge0}$ with $a\le i$, let
\[
 E_i^0=Y_i^0/t_M,\qquad
 E_i^a=\sqrt2\,\Re Y_i^a/t_M\quad(a>0).
\]
A product of two basis functions involves only the sum and the
absolute difference of their azimuthal orders. For $j\le k$,
permuting the three factors in the integral defining $C_{ijk}$
so that the largest degree is the degree of projection gives
\[
 |C_{ijk}|\ll N^{1/3}(1+j)^{1/4}.
\]
If any one of the degrees is $N$, this bound improves to
$O(N^{1/3})$. Indeed, after the permutation, if $j$ or $k$
equals $N$, its order is either $0$ or $M$ and we can apply
\eqref{pair:edge}. Otherwise $i=N$. If one of $j,k$ is less
than $M$, its order is zero and the same estimate applies.
If both are at least $M$, then $j+k-i\ge 2M-N\gg N$ and the
bound follows from the estimate for $U^2$.

\lead{The weighted norm}
Let $s_i=1+i/N$, with $w_i=1$ for $i\in\mathcal P$ and
$w_i=\delta^{-1}$ otherwise. We use the norm
\[
 \|z\|=\sum_i e^{i/N}s_i^3 v_i w_i|z_i|.
\]
For $\|z\|\le1$, the complementary modes contribute at most
$\delta$ if we omit the weights $w_i$.

Since $W_i\sim1$ and $L_i\asymp1$ on $\mathcal P$,
\eqref{mh:eq:bifQsum} gives
$\|(v_iw_iL_i)_{i\in\mathcal I_{\rm fin}}\|_{\ell^{p_n}}\ll1$,
counting each degree once. On complementary degrees
$i\le2\max\mathcal P$ the bound improves to $O(\delta)$ since
$v_i\asymp1$ there. Counting these degrees in the second sum
of \eqref{mh:eq:bifQsum} and using $L_i\ge T$ gives
$TN^{\tau_n}\ll\delta^2$.

\lead{Analyticity of the radial graph}
For $\|z\|$ bounded, Bernstein's inequality on great circles and
the exponential weight give, for $|y|\le2$ and $0\le a,b\le2$,
\[
 \|\partial_y^a\nabla_S^b P\|_\infty\ll
 T N^{b+\tau_n}(N/R)^a .
\]
Here we used $\|E_i\|_\infty\ll N^{\tau_n}s_i$. In particular,
for $n=3$ the addition formula gives
$\|E_i^a\|_\infty\ll N^{1/3}\sqrt{2i+1}\ll Ns_i$.

For orthonormal $x,v\in\R^n$, the value of a harmonic of degree $j$
at $x\cosh s+\mathrm i v\sinh s$ is bounded by $e^{j|s|}$ times
its supremum norm on the real sphere. For $|s|<1/(4N)$ and
$|y|\le2$, the weight $e^{j/N}$ dominates
$e^{j|s|}|1+y/R|^{-j}$ since $N=o(R)$. Thus the series in \eqref{eq:implicit}
converges normally in a complex neighbourhood of the sphere.

For $|y|\le1$ and large $R$, $|P|<1$ and $|P_y|<1/2$.
By Rouch\'e's theorem $y-P(y)$ has a unique zero in the unit
disc, simple and real for real coefficients. The analytic implicit
function theorem and two differentiations of \eqref{eq:implicit} give a
real-analytic graph with $\|h\|_{C^2}\ll TN^{2+\tau_n}$.
This justifies \eqref{eq:contour}. On $|y|=1$, the Taylor
coefficients of $\log(1-P/y)$ and $F(P_y,Q)/(y-P)$ in $P,P_y,Q$
are bounded by $C^l$ for terms of degree $l$ in $z$.

\lead{Estimates for the radial functions}
For $|y|\le1$, let $u_i=1+i/R$ and define
\[
 D_i(y)=(1+y/R)^{-i}d_i(R+y),\qquad
 U_i(y)=(1+y/R)^{-i}\cN g_i(R+y).
\]
We claim that
\begin{equation}\label{eq:radialbound}
 \frac{T}{|d_i|}\bigl(|D_i(y)|+\gamma_i u_i|U_i(y)|\bigr)\ll L_i.
\end{equation}
For $i\in\mathcal I_{\rm fin}$, the first-order system for
$(d_i,W_i e_i^{\rm rad})$ has uniformly bounded coefficients.
Indeed, by \eqref{mh:eq:bifQode} the coefficient of $e_i^{\rm rad}$
in $d_i'$ is
\[
 1+\cD\cN d/r-\cN^2((i+\nu)^2-c^2)/r^2=O(W_i).
\]
Integrating along the segment from $R$ to $R+y$ gives
\eqref{eq:radialbound}, since
$\cN g_i=\cD\cN d_i-\cN^2 e_i^{\rm rad}$ and $W_i\ge\cN^2\gamma_i$.

For $i+\nu>A_*R$, \eqref{eq:radialbound} holds with $\gamma_i$
replaced by one. To see this, let $b_m(r)=J_{m+1}(r)/J_m(r)$,
with the quotient extended by continuity at zero. We have
\[
 \frac{g_i'(r)}{g_i(r)}=\frac{i+d}{r}-b_{i+\nu}(r),\qquad
 b_m(r)=\frac{r}{2(m+1)-r b_{m+1}(r)}.
\]
For $|r|\le R+1$ the power series gives $|b_m(r)|\le1/2$ for
all sufficiently large $m$. The recurrence then gives the same
bound down to $m=i+\nu$. Hence the logarithmic derivative of
$(r/R)^{-i}g_i(r)$, namely $d/r-b_{i+\nu}(r)$, is uniformly
bounded on $|r-R|\le1$. The choice of $A_*$ ensures that
$|d_i/g_i|\asymp|\cD|+|\cN|u_i$ at $R$, even when $\cN<0$.
In particular, $d_i\ne0$ throughout this range.

\begin{lemma}[Product estimate]\label{lem:product}
Let $l\ge2$ and let $z^{(1)},\ldots,z^{(l)}$ be unit vectors in
the weighted norm, each supported on one mode. Suppose that $b$
of these modes are complementary. Then the symmetric $l$-linear
map associated with $G^{[l]}$, evaluated at these vectors, has
norm at most
\[
 C^l T^{l-2} A_l \delta^b,\qquad
 A_l=\begin{cases}
 N^{\tau_n(l-1)},&l\ge3,\\
 N^{2\tau_n/3},&l=2,\ b=2,\\
 N^{\tau_n/3},&l=2,\ b\le1.
 \end{cases}
\]
If $l=2$ and $b=0$, the bound for the projection onto the
complementary modes has an additional factor of $\delta$.
\end{lemma}
\begin{proof}
Order the degrees $j_1,\ldots,j_l$ so that $k=j_l$ is largest.
Let $J=\sum_a j_a$ and $S=\prod_{a<l}s_{j_a}$. By the product
formula, every degree $i$ in the product satisfies
\[
 |i-k|\le\sum_{a<l}j_a\le NS,\qquad i\le\sum_a j_a\le lk.
\]
The same bounds hold for scalar products of gradients by the
identity following \eqref{mh:eq:bifQsecond}. In dimension three
each order is a signed sum of the input orders, so there are
at most $2^l$ orders per degree.

Since $s_i\le l s_k$, we have $s_i^3/\prod_a s_{j_a}^3\le l^3S^{-3}$.
After extracting $D_i$ or $U_i$ in \eqref{eq:contour}, the
exponential weights and the remaining power of $1+y/R$ give
\[
 e^{(i-J)/N}|(1+y/R)^{i-J}|\le e^{-(J-i)/(2N)} .
\]
The sum of $v_iw_iL_i$ over the possible degrees in
$\mathcal I_{\rm fin}$ is $O(C^l)$. For $n\ge3$ this follows
from the $\ell^1$ estimate above. For $n=2$ we use the maximum
over at most $2^l$ degrees. If both factors of a quadratic term
are distinguished, the sum over complementary degrees is
$O(\delta)$ by \eqref{mh:eq:bifQsum}.

For $i\notin\mathcal I_{\rm fin}$, $v_i\ll1$ and $w_iL_i=T/\delta$.
For $n\ge3$, the sum of the exponential factors is bounded by
$\sum_{i=0}^J e^{-(J-i)/(2N)}\ll N$, whereas in the plane we
again have at most $2^l$ degrees. The resulting bound is
$O(C^lTN^{\tau_n}/\delta)=O(C^l\delta)$.

Next, the coefficient of $E_i$ in the product of the undifferentiated
harmonics is bounded by $C^l A_l S$. For $l=2$ this follows from
the bounds on $C_{ijk}$, since $1/3+1/4=7/12<2/3$.
For $l\ge3$, the Cauchy--Schwarz inequality gives the bound
\[
 \frac{\|E_k\|_2}{\|E_i\|_2}\prod_{a<l}\|E_{j_a}\|_\infty .
\]
The ratio is $O(C^l)$ since $i\le lk$. Indeed, the norms are
comparable in dimensions two and three, and the addition formula
gives $\|E_i\|_2\asymp(1+i)^{1-\nu}$ for $n\ge4$. The result
now follows from $\|E_j\|_\infty\ll N^{\tau_n}s_j$.

It remains to estimate the derivatives in the surface integral.
We show that these introduce a factor of at most
$C^l S^2\gamma_i u_i v_k$. Each differentiated factor of degree
$j$ contributes at most a further $C(1+j)/R$. For angular
derivatives this follows from Bernstein's inequality in the
supremum norm and integration by parts in $L^2$.
If at least three factors are differentiated, including derivatives
in $y$, at least two have indices $a<l$. For these we use
$(1+j_a)/R\le h_0s_{j_a}$, and for the factor of largest degree
we use $(1+k)/R\ll u_i S$.

If exactly two factors are differentiated, both derivatives
are angular. In this case we use
\[
 l(l-1)P^{l-2}\nabla_S P\cdot\nabla_S P=\Delta_S P^l-lP^{l-1}\Delta_S P.
\]
After polarisation, the average over ordered pairs is the
projection of the undifferentiated product multiplied by
$(\sum_a\lambda_{j_a}-\lambda_i)/(l(l-1))$. Since
$|k-i|\le NS$, we have
\[
 \frac{|\sum_a\lambda_{j_a}-\lambda_i|}{R^2}
 \ll h_0^2 S^2+u_i\frac{|k-i|}R \ll \gamma_i S^2 u_i v_k.
\]
Only $i=e_*$ needs care in the last inequality. If $k=i$ the
second term vanishes. Otherwise $d_*=|k-i|$ satisfies
$d_*(N+d_*)\le2N^2S^2$, so
\[
 \frac{d_*}{R}\le 2\left(\frac NR\right)^2 S^2
                     \frac{R}{N+d_*}\le 2\gamma_{e_*} S^2 v_k .
\]
This explains the choice $\gamma_{e_*}=(N/R)^2$.

Combining the estimates, $S^{-3}$ cancels the factors $S$ and
$S^2$ from projection and differentiation, respectively, and the
weight of the last vector cancels $v_k$. The remaining weights
give $\prod_a w_{j_a}^{-1}=\delta^b$. Finally, the $l$ factors
of $T$ in \eqref{eq:implicit}, the division by $Td_i$ and
\eqref{eq:radialbound} give $T^{l-2}L_i$ in degree $i$.
Summing over $i$ as above proves the result.
\end{proof}

\begin{proof}[Proof of Proposition~\ref{mh:prop:bifQnonlinear}]
The weighted $\ell^1$ norm allows us to sum the bounds in
Lemma~\ref{lem:product} over all choices of modes. On any fixed
ball the bounds for $l\ge3$ form a geometric series. Differentiation
introduces at most a factor of $l$, so the sum is
$O(TN^{2\tau_n})$ in $C^1$. The quadratic terms with a complementary
input or output have $C^1$ norm
\[
 O(N^{2\tau_n/3}\delta^2+N^{\tau_n/3}\delta)=o(1).
\]
For finitely supported $z$ we obtain this series by expanding
\eqref{eq:contour}. Truncation in the weighted norm gives
uniform convergence of $P,P_y,\nabla_S P$ on $|y|=1$. Thus for
all $z$ in the ball the $i$th component of the sum is
\eqref{eq:contour} divided by $Td_i$.

Let $\widetilde G$ be the map obtained by multiplying the
$i$th equation by $\delta_i^*$ for $i\in\mathcal P$. For
$i,j,k\in\mathcal P$ the expression in parentheses in \eqref{mh:eq:bifQsecond}
is $(1+o(1))e_i^{\rm rad}$ by \eqref{mh:eq:bifQode}. Thus
$\widetilde G=\mathcal B+o_{C^1}(1)$, where $\mathcal B$ is
the identity on complementary modes and has the following
form on the distinguished modes.

For $n\ge4$, the equation is $\delta_N^*s+C_{NNN}s^2/2=0$.
It has a simple nonzero root $-2\delta_N^*/C_{NNN}$.
For $n=2$ let $(s,t)$ denote the coefficients of degrees $(2N,N)$,
and for $n=3$ the coefficients of orders $(0,M)$ in degree $N$.
Define
\[
 (\alpha_1,\alpha_2,\beta)=(\delta_{2N}^*,\delta_N^*,1/2)\quad(n=2),\qquad
 (\alpha_1,\alpha_2,\beta)=(\delta_N^*,\delta_N^*,1)\quad(n=3).
\]
Using the product formula for cosines when $n=2$ and
$t_0/t_M=o(1)$ when $n=3$, we obtain
\[
 \mathcal B(s,t)=(\alpha_1s+\beta t^2/2,\ \alpha_2t+\beta st).
\]
Since $\alpha_1$ and $\alpha_2$ have the same sign, this map has
a real zero at
$(s,t)=\beta^{-1}(-\alpha_2,\sqrt{2\alpha_1\alpha_2})$.
The Jacobian determinant there is $-2\alpha_1\alpha_2$.
The profiles in Figure~\ref{fig:boundary-modes} are obtained
from these roots, taking $\alpha_1=\alpha_2>0$ in the plane.
Corollary~\ref{cor:planar-profile} gives the corresponding
asymptotic formula for $h$ in the plane.

Extend the indicated root by zero on the complementary modes
to obtain $z^0$. Since $(D\mathcal B(z^0))^{-1}$ and $D^2\mathcal B$
are uniformly bounded, the derivative of
\[
 z\longmapsto z-(D\mathcal B(z^0))^{-1}\widetilde G(z)
\]
has norm at most $1/2$ on a sufficiently small fixed ball about
$z^0$ for large $R$. Since $\widetilde G(z^0)=o(1)$, the map
takes the ball into itself. Its fixed point $z$ is a real zero
of $\widetilde G$ and satisfies
\[
 \|z-z^0\|\le 2\|(D\mathcal B(z^0))^{-1}\widetilde G(z^0)\|=o(1).
\]
In particular, a coefficient of degree $N$ stays bounded away
from zero.

Since $\|h/R\|_{C^2}=o(1)$, the domain is strictly convex for
large $R$. A ball would have constant $h$ by central symmetry,
forcing all coefficients of positive degree in \eqref{eq:implicit}
to vanish. Section~\ref{sec:moments} gives the solution $u$.
\end{proof}

\lead{The leading term of the boundary displacement}
Let $h^{(0)}=T\sum_i z_i^0 E_i$, so that only the distinguished
modes occur. We claim that
\begin{equation}\label{eq:boundary-profile}
 \|h-h^{(0)}\|_\infty=o(\|h^{(0)}\|_\infty).
\end{equation}
Indeed, let
\[
 A_N=
 \begin{cases}
  1,&n=2,\\
  \sqrt{2N+1}/|t_M|,&n=3,\\
  N+1,&n\ge4.
 \end{cases}
\]
By the addition formula, $\|E_i\|_\infty\le A_Ns_i$, so
$\|P(0)-h^{(0)}\|_\infty\le TA_N\|z-z^0\|=o(TA_N)$.
On the other hand, $\|h^{(0)}\|_\infty\gg TA_N$ by
orthogonality in the plane and evaluation at the pole in higher
dimensions. In dimension three the harmonic of order $M$ vanishes
there. Finally, $h=P(h)$ and the bound on $P_y$ give
$\|h-P(0)\|_\infty=o(\|h\|_\infty)$, proving~\eqref{eq:boundary-profile}.

\subsection{Choice of parameters}\label{sec:reduction}
The table gives our choices of $R,N,T$ and $\delta$ in
Proposition~\ref{mh:prop:bifQnonlinear}. In the plane we let
$\eps\downarrow0$ and choose $m_0$ sufficiently large for each
$\eps$. For all $n\ge3$ we fix $\omega>0$ sufficiently small
and let $H$ tend to infinity along a sequence.
\begin{center}
\begin{tabular}{@{}lcccc@{}}
\toprule
 & $R$ & $N$ & $T$ & $\delta$\\
\midrule
$n=2$ (Theorem~\ref{mv:main}) & $\sim4\pi m_0^2$ &
$\sim2\pi\sqrt2\,m_0^{3/2}$ & $\eps/m_0$ & $\sqrt\eps$\\
$n\ge3$ (Theorem~\ref{mh:vq:main}) & $\asymp H$ &
$\asymp H^{(1+\omega)/2}$ & $H^{-1.19}$ & $H^{-.18}$\\
\bottomrule
\end{tabular}
\end{center}

\begin{proof}[Deduction of Theorem~\ref{thm:main} from the radius estimates]
Theorems~\ref{mv:main} and~\ref{mh:vq:main} verify the hypotheses
of Proposition~\ref{mh:prop:bifQnonlinear} for $n=2$ and $n\ge3$,
respectively. Since $d_1(R)=0$, the ball $B_R$ also satisfies
the moment condition \eqref{eq:fourier}. Multiplying both
solutions by $\sqrt{a^2+b^2}$ restores the prescribed data.

Proposition~\ref{mh:prop:bifQnonlinear} gives $\|h/R\|_{C^2}=o(1)$.
Before rescaling, $h=P(h)$ and $|h|<1$, so the estimate on $P$
in Section~\ref{sec:solve} gives
\[
 R^{1/2}\|h\|_\infty\ll R^{1/2}TN^{\tau_n}\ll
 \begin{cases}
  \eps,& n=2,\\
  H^{-.19+\omega/2},& n\ge3.
 \end{cases}
\]
Both bounds tend to zero. The Hausdorff distance between
$\partial\Omega$ and $\partial B_R$ is exactly $\|h\|_\infty$.
Indeed, the distance from a point of $\partial\Omega$ to the
sphere is $|h|$ in that direction, and the reverse bound follows
by comparison along each radius.
The ratio of circumradius to inradius is invariant under
similarities, exceeds one for each domain and tends to one.
A subsequence therefore consists of pairwise nonsimilar domains.

Finally, if $u$ has one sign, we may assume $u\ge0$. Then
$\Delta u=-u\le0$, so $u>0$ in $\Omega$ by the strong minimum
principle. By the radial Helmholtz equation its spherical mean
about the centre of an inscribed ball is a positive multiple
of $r^{-\nu}J_\nu(r)$. This is impossible for large $R$, since
the inradius tends to infinity and $J_\nu$ has a positive zero.
\end{proof}

\section{Height estimates and sampling}\label{sec:height}
A small divisor in the oscillatory range forces a Bessel phase
close to a grid point. We show that sufficiently many such
coincidences imply a polynomial relation of bounded degree.

Here is the simplest case of the argument. At scale $B$ suppose
we have $\ell$ samples with integral free coordinates. Modulo
differentials of the common data, let $U$ bound the norm of the
exterior product of the coordinate differentials for one sample.
We adjoin to each sample an integer within $2/\Pi$ of the same rational
affine function of its coordinates. For a generic tuple
with the enlarged coordinates algebraically independent over
the common field, the $\ell$-th root $\mathcal V$ of the norm
at infinity of the resulting top form satisfies
\[
 B^{-o(1)}\le\mathcal V\ll B^{C/\ell+o(1)}U/\Pi .
\]
The height inequality gives the lower bound. For the upper
bound we subtract the affine function before differentiating.
The common data contribute only once, so $C$ is independent
of $\ell$. If $\Pi/U\ge B^\eta$ for some fixed $\eta>0$, we
obtain a contradiction by fixing $\ell>C/\eta$ and then
letting $B\to\infty$.

In Section~\ref{eh:s2} we explain how to work on a fixed
variety as $B$ varies. Section~\ref{eh:s9} gives the sampling
argument and Section~\ref{eh:s11} treats families of curves.
In the plane we need only the polynomial case of
Lemma~\ref{lem:angular-weights} from the latter section.

\subsection{The height inequality and its application to families}\label{eh:s2}
In Section~\ref{eh:s13} we enlarge the boundary divisor and use
the truncation in the following inequality to bound the contribution
of repeated prime factors.

\begin{proposition}[Truncated height inequality]\label{prop:V}
Let $X$ be a smooth integral projective variety over $\Q$, $D$ a
reduced divisor with simple normal crossings and $A$ an ample
divisor. For each $\varepsilon>0$ there is a proper closed subset
$Z\subset X$ such that every $x\in X(\Q)\setminus Z$ satisfies
\begin{equation}\label{eq:V}
 h_{K_X+D}(x)\le N^{(1)}(D,x)+\varepsilon h_A(x)+O_\varepsilon(1).
\end{equation}
Here $N^{(1)}(D,x)$ counts $\log p$ once for each prime at which
$x$ reduces into $D$ on a fixed model, excluding finitely many
bad primes. Thus $N^{(1)}(D,x)=0$ if $x$ is integral
relative to $D$ outside this set.
\end{proposition}
\begin{proof}
Vojta formulated the truncated inequality in
\cite[Conjecture~2.3]{Vojta}. Following the Lean proof of
Alp\"oge, Anonymous and Claude \cite{AAC}, Sernau gave a shorter
proof \cite{Sernau}. We use Sernau's declaration
\texttt{Theorems.vojta\_truncated} at commit \texttt{6b1a33c1a329}.
Sutherland \cite{MITAAC,MITSernau} describes the verification of
both formal proofs and the deduction of the original Lean statement
from Sernau's statements.

We specialise to $k=\Q$ and degree bound $r=1$. The variety $X$
is proper of pure dimension and $A$ is big by ampleness. We take
for $K_X$ the divisor of a nonzero rational top form. At each closed
point a local equation for $D$ is, up to a unit, a product of
distinct members of a regular system of parameters. The system
remains regular after completion. The exceptional set $Z$ contains
the supports of $K_X,D,A$ and is independent of the finite set of
places $S$ and the Weil functions.

To verify \texttt{IsWeilFunction} over each number field $F$,
express each divisor as a difference of globally generated divisors.
On a trivialising affine chart let $f$ be the local equation for
the difference and $s_i,t_j$ the two lists of generating sections.
We take the Weil function to be zero on the support and elsewhere
define
\[
 \lambda_w=-\log|f|_w+\log\max_i|s_i|_w-\log\max_j|t_j|_w .
\]
This is independent of the trivialisations. We use the product
formula normalisation, with squared modulus at complex places.
For $N>0$ let $B_w(N)=\max(|N|_w,|N|_w^{-1})$. Each list generates
the unit ideal. Its entries and the coefficients expressing $1$
are polynomials in the affine coordinates. When these coordinates
are bounded by $B_w(N)$, we can clear denominators and increase the
archimedean bound to obtain a single $N'>0$ such that
\[
 B_w(N')^{-1}\le
 \frac{\max_i|s_i|_w}{\max_j|t_j|_w}
 \le B_w(N')
\]
for all $F$ and $w$.

Both the height and the counting function are normalised by
$[F:\Q]=[F:k]$. For $F=k=\Q$ this is one and
$\log\operatorname{rootDiscr}(F)=\log|\Delta_F|/[F:\Q]=0$.
Include the infinite place and all bad primes in $S$. After
spreading out, both maxima equal one on any chart containing
the reduction of $x$ at $p\notin S$. Since $|p|_p=p^{-1}$,
\[
 \lambda_{D,p}(x)=\ord_p(x^*D)\log p,\qquad
 \sum_{p\notin S}\min\{\lambda_{D,p}(x),\log p\}=N^{(1)}(D,x).
\]
Thus even at an intersection of components of $D$, a prime contributes
only $\log p$. Now \eqref{eq:V} follows from
$h_{K_X}+h_D=h_{K_X+D}+O(1)$.
\end{proof}

\lead{Counting conventions}
If we expect $B^{\lambda+o(1)}$
distinct projections, a \emph{power saving} means a bound of
$O(B^{\lambda-c})$ for some fixed $c>0$. A bound $B^{o(1)}$ is
\emph{subpolynomial}. The equality $|z|=B^{o(1)}$ bounds both
$|z|$ and $|z|^{-1}$ by $B^{o(1)}$.

A fixed dilation makes a fixed rational grid integral. In varying
algebraic families we assume bounded numbers of variables and
equations, bounded degrees and coefficients of multiplicative
height $B^{O(1)}$. Implied constants may depend on these bounds.
We evaluate rational functions only where defined.

\lead{Interpolation}
When counting rational points of polynomial height on a variety
$V$ of bounded degree, we need no height bound on $V$ itself.
Indeed, $V$ is cut out set-theoretically by polynomials of bounded
degree. For each component of dimension $d$, a general linear
projection of its projective closure to $\mathbb P^{d+1}$ separates
it from any given point outside $V$. Taking the product over the
components of the pullbacks of the hypersurface equations gives
a polynomial vanishing on $V$ but not at this point.
The polynomials up to this degree vanishing on the points to be
counted have a rational basis of polynomial height, obtained by
taking minors of the matrix of monomial values. Their common zero
set contains the points and lies in $V$. By elimination its
irreducible components over $\Q$ have bounded degree and polynomial
height.

\lead{Specialisation}
Since the exceptional set in Proposition~\ref{prop:V} depends on
the variety, we include the numerators and denominators of the
varying rational coefficients among the integral coordinates
$\mathbf c$ common to all samples, together with a scale parameter
$h\asymp B$. For a fixed finite list of functions, the number of
common coordinates and their height exponents are independent of
the number of samples. They contribute only once to the height
bound for the tuple.

\begin{lemma}[Specialisation on a fixed model]\label{lem:fixed-model}
Let $B\to\infty$ along a sequence. For each $B$, consider a finite
set of integral points $(x,y)$ of polynomial size with common
data $\mathbf c=\mathbf c(B)$. We call the components of $x$ the
\emph{free coordinates}. Suppose that the least degree of a nonzero
polynomial vanishing on the projection onto $x$ tends to infinity.
The coefficients of this polynomial may depend on $B$.

Fix $\ell\ge1$. Along a subsequence we can choose $\ell$ points
at each scale such that the tuples
$(\mathbf c,(x_i,y_i)_{i=1}^\ell)$ lie on a fixed integral
affine variety over $\Q$ and eventually avoid every fixed proper
closed subset of it. In the function field of this variety the
components of $x_1,\ldots,x_\ell$ are algebraically independent
over $K=\Q(\mathbf c)$. The same avoidance property holds on
any fixed birational model and for the projection onto any
subtuple in the closure of its image.
\end{lemma}
\begin{proof}
By a diagonal argument we pass to a subsequence on which every
rational polynomial in $\mathbf c$ eventually vanishes or is
eventually nonzero.
The polynomials that eventually vanish form a prime ideal, giving
the function field $K$.

For any finite list of nonzero polynomials over $K$ in
$x_1,\ldots,x_\ell$, clear denominators in their product. It
specialises to a nonzero polynomial for all sufficiently large $B$.
By the degree hypothesis we can choose the first point so that
some coefficient in $x_2,\ldots,x_\ell$ remains nonzero, and
similarly for the other points. Since $K$ is countable, we may
exhaust the polynomials by increasing the list sufficiently slowly
with $B$. This gives the algebraic independence.

Apply the same diagonal argument to the full tuples. The resulting
prime ideal is finitely generated, so the tuples eventually lie on
its variety and avoid every fixed proper closed subset. For a
projection, pull back an equation on the image closure. For a
birational model, restrict to the dense open set of isomorphism.
\end{proof}

Hence if we can rule out generic tuples, the free coordinates
satisfy an equation of uniformly bounded degree. Otherwise the
least degree would tend to infinity along a subsequence.
Clearing denominators allows rational functions as free coordinates.
We retain the integral coordinates for height estimates.

Suppose $y_i$ is algebraic over $K(x_i)$. Let $\xi$ be the exterior
product of differentials of a transcendence basis among the common
integral coordinates, and $dx_i$ the corresponding product for $x_i$.
Then $\Omega=\xi\wedge\bigwedge_i dx_i$ is a nonzero top form.
If the free coordinates are rational functions, their differentials
may have poles and we must check regularity separately.

\lead{Bounds for differential forms}
For each finite list of functions take a log resolution $X$ of
a projective compactification, with $D$ the reduced inverse image
of the complement of the affine locus. For resolution and
principalisation in characteristic zero we use
\cite[Theorems~1.0.1--1.0.3]{Wlodarczyk}. We retain the integral
coordinates without inverting denominators that vary with $B$.
Even if we exclude their zeros when evaluating rational functions,
the finite-place estimates require regularity above these zeros.

The tuples of Lemma~\ref{lem:fixed-model} lift to $X$ on a fixed
dense open set. At each good prime the integral tuple extends over
the local ring, so properness over the affine locus makes the lift
integral relative to $D$. The rational inverse on the open set
bounds its ample height by $C_\ell\log B$ with $C_\ell$ fixed.

On the log canonical bundle of $(X,D)$ we use metrics from a fixed
integral model at good primes, continuous metrics at the other
finite places and a smooth metric at infinity. If $\Theta$ is a
nonzero rational element of the fibre of its $r$-th tensor power
at $x$, then
\[
 -\sum_v\log\|\Theta\|_v=r h_{K_X+D}(x)+O(1).
\]
By the product formula the sum is independent of $\Theta$.
For each $\varepsilon>0$ the tuples eventually avoid the exceptional
set in Proposition~\ref{prop:V}. Since the counting function vanishes,
the right-hand side is at most
$r\varepsilon C_\ell\log B+O_\varepsilon(1)$. Thus for fixed
$\ell,r$ we have $\prod_v\|\Theta\|_v\ge B^{-o(1)}$.

For a fixed finite family of tensors $a_j\Theta$ regular above
the affine locus, properness and spreading out bound their norms
at the finite places by one outside a fixed finite set and by a
constant on this set. Taking maxima at each place gives
\[
 \htn((a_j)_j)=\prod_v\max_j |a_j|_v
       \le B^{o(1)}\max_j\|a_j\Theta\|_\infty .
\]
For products with one independently chosen factor per sample,
the maximum factors at each place, so the heights multiply.

For a fixed finite family of regular functions $f$ and a fixed
positive integer $L$, we can choose the resolution so that in the
logarithmic cotangent bundle
\[
                  \|df\|_\infty\ll |f|+B^{-L}.
\]
Indeed, resolve the map $h$ to the projective line and principalise
the fractional ideal $(f,h^{-L})$ near the poles of $h$. Since
$h^{-L}$ is invertible off the boundary in these charts, a local
generator $m$ of the ideal is a monomial in local equations of the
boundary components times a unit. Hence
\[
 |m|\asymp\max(|f|,|h|^{-L}),\qquad
 \frac{df}{m}=du+u\,d\log m,\qquad u=f/m.
\]
Here $u$ is regular and $d\log m$ has at most logarithmic poles
along the boundary. If $Q$ is a common denominator, $dQ$ vanishes
modulo the common differentials. We can therefore factor $m/Q$
out of $d(f/Q)$ in these estimates. For general rational functions
we apply the quotient rule and increase $L$ if necessary, since
nonzero rational values have an inverse polynomial lower bound.

In particular, $\|\xi\|_\infty\ll B^C$ with $C$ independent of
$\ell$. Suppose $(b,\rho)$ lies in a rectangle of widths $U,V$,
each bounded below by an inverse power of $B$, and
$\rho=a-\phi(b)$ with $\phi$ a polynomial over the common field.
Modulo common differentials, $db\wedge da=db\wedge d\rho$.
Subtracting the centre of the rectangle therefore gives
$\|db\wedge da\|_\infty\ll UV$ in the quotient norm. For real
coefficients we first approximate them by rationals to sufficiently
high polynomial accuracy.

\lead{Order of the limits}
First fix a finite list of functions, the accuracy of the rational
approximations and an exponent $\eta>0$. These determine the height
bounds on the common coordinates. Next choose $\ell$ so that
$C/\ell<\eta$. With $\ell$ fixed, apply Lemma~\ref{lem:fixed-model}
and let $B\to\infty$. Each projection has its own model and
exceptional set, and finitely many estimates hold simultaneously
for large $B$. When we need arbitrarily high derivatives, we first
fix the order, then increase it and let $\eta\to0$ along a
diagonal sequence of scales. Thus we always apply
Proposition~\ref{prop:V} on a fixed model.

\lead{Successive derivatives}\label{par:chain}
For one sample let $f_j=\partial_{u_j}f_{j-1}$, $1\le j\le r$,
with $f_r\ne0$. In the $j$-th copy of $\Omega$ replace $du_j$
by $d\log f_{j-1}$. Only the term in $du_j$ contributes to the
exterior product, so the multiplier of $\Omega^{\otimes r}$ is
\begin{equation}\label{eq:chain}
 \prod_{j=1}^r\frac{f_j}{f_{j-1}}=\frac{f_r}{f_0}.
\end{equation}
If $f_0$ is regular above the affine locus, we may use $df_0$
in the first copy, giving the factor $f_r$. We can make these
substitutions simultaneously for all samples, leaving any unused
copies unchanged. Each resulting form has at most a simple pole
along an interior divisor. Indeed, for a local uniformiser $u$,
the polar parts of all the logarithmic differentials are multiples
of $du/u$.

Suppose the free coordinates are integral. For each $i$ let
$T_i$ be either $1$ or a partial derivative of a component
of $y_i$ in $x_i$ over $K$, of order between $1$ and $j$. Then
\begin{equation}\label{tool:jetform}
             \Omega^{\otimes(2j-1)}\prod_i T_i
\end{equation}
is regular above the affine locus. Along a prime divisor there,
this follows from Cramer's rule if $\Omega$ does not vanish.
Otherwise, start with $df_0$ for each integral coordinate $f_0$
being differentiated. The first form is regular and the last $j-1$
copies of $\Omega$ cancel the possible poles of the intervening
$j-1$ forms.

Let $L_{i,j}$ be the least common denominator of the derivatives
through order $j$ at sample $i$. As $T_i$ ranges over these
derivatives and $1$, the product of the finite maxima of $|T_i|_v$
is $L_{i,j}$. Applying the height estimate to all the products
in \eqref{tool:jetform} and cancelling the archimedean maxima
gives, for nonzero $T_i$,
\begin{equation}\label{eh:jet}
 \prod_i|T_i|^{-1}\le\prod_i L_{i,j}
                 \le B^{o(1)}\|\Omega\|_\infty^{2j-1}.
\end{equation}

\lead{Estimates at individual points}\label{par:angular-transfer}
Before choosing the tuple we group the samples dyadically by the
moduli of a fixed finite list of nonzero rational functions. The
height bounds give $O(\log B)$ intervals per function. In each
class the moduli agree with their respective geometric means to
within a factor of two. For upper bounds we may group all values
below a sufficiently small inverse power of $B$ together.

\subsection{Sampling and the Jacobian estimate}\label{eh:s9}\label{eh:sec:ajhash}
We adjoin an integer $w_*$ close to an affine function of the
sample coordinates. At infinity we subtract this function before
taking differentials. At the finite places we retain $w_*$ itself.

Consider $M$ samples with a fixed number of free coordinates, all
integers of modulus at most $B^A$ for fixed $A>0$. Suppose two
coordinates give distinct pairs $(x,y)$ with at most $L$ samples
per $x$, where $L$ is a positive integer. For $L=1$ we need only
distinct $x$ and take $y=0$ in the sampling formula, retaining
all the original free coordinates. Let $4L\le\Pi\le MB^{-h}$ for
some fixed $h>0$.

\begin{lemma}[Sampling]\label{eh:lem:ajhash}
For each fixed degree $d$ and all sufficiently large $B$, one of
the following holds.
\begin{enumerate}[label=\textup{(\roman*)}]
\item A nonzero polynomial of degree at most $d$ in the free
coordinates vanishes on at least half the samples.
\item For some integer $l\in[L,2L]$ and rationals $\gamma,\delta$
of polynomial height, we can assign to each member of a subset of
the samples an integer $w_*$ satisfying
\[
 |w_*-\gamma x-\delta-y/l|\le 2/\Pi.
\]
No nonzero polynomial of degree at most $d$ in the enlarged list
of free coordinates vanishes on this subset.
\end{enumerate}
\end{lemma}
\begin{proof}
Suppose (i) fails. Let $v_i$ be the vector of all monomials of
degree at most $d$ in the free coordinates at sample $i$. Then
$G=\sum_i v_i v_i^{\mathsf T}$ is invertible. Remove any $v_i$
with $v_i^{\mathsf T}G^{-1}v_i>(\log B)^2/M$, updating $G$ each
time. By the matrix determinant lemma, $\det G$ decreases by at
least this fraction at each step. Initially $\det G=B^{O_d(1)}$
since $M\le(2B^A+1)^2$. Removing half the samples would give
$\det G<1$, whereas the failure of (i) keeps it a positive integer
as long as at least half remain.

For the remaining samples let $u_i=G^{-1/2}v_i$, so that
$\sum_i u_i u_i^{\mathsf T}=I$. Choose $l$ uniformly among the
integers in $[L,2L]$, and $\gamma,\delta$ independently and
uniformly in $[0,1)$. For fixed $l$ the fractional parts $r_i$
of $\gamma x_i+\delta+y_i/l$ are uniform. For $x_i\ne x_j$,
$r_i$ and $r_j$ are independent since the corresponding affine
map on the two-torus is surjective. For
$v(t)=(1,t,\ldots,t^d)^{\mathsf T}$ the random matrix
\[
 \Pi\sum_{r_i\le 1/\Pi}u_i u_i^{\mathsf T}\otimes
                          v(\Pi r_i)v(\Pi r_i)^{\mathsf T}
\]
has positive definite expectation
$I\otimes\int_0^1 v(t)v(t)^{\mathsf T}\,dt$.
For $x_i=x_j$ and $i\ne j$, both samples contribute only if
$l$ divides $y_i-y_j$. As $0<|y_i-y_j|\le 2B^A$, the divisor
bound gives joint probability at most $B^{o(1)}/(L\Pi)$.
For each $i$ there are at most $L$ such $j$, so each entry has
variance
\[
 \ll_d \Pi B^{o(1)}\sum_i\|u_i\|^4
 \ll_d \Pi B^{o(1)}/M=o(1),
\]
using $\max_i\|u_i\|^2\le(\log B)^2/M$ and
$\sum_i\|u_i\|^2=\operatorname{tr} I$.

The matrix has fixed size, so some choice gives full rank. On
the subset $r_i\le1/\Pi$ the monomials of total degree at most $d$
in the free coordinates and $r_i$ are thus linearly independent.
The invertible affine substitution
$w_{*i}=\gamma x_i+\delta+y_i/l-r_i$ preserves independence.
Keeping these integers, we round $\gamma,\delta$ to the nearest
multiples of $1/\lceil4\Pi(1+\max_i|x_i|)\rceil$. This gives the
required accuracy with a height bound independent of $d$.
\end{proof}

If (i) eventually fails for every fixed $d$, we may increase $d$
sufficiently slowly with $B$ to meet the degree hypothesis of
Lemma~\ref{lem:fixed-model} for the enlarged samples.

\lead{The Jacobian estimate}
For a generic tuple of the enlarged samples, let $\theta$ be
a nonzero form of top degree in the original variables of one
sample over the common field. Define
\[
 \Omega=\xi\wedge\bigwedge_{i=1}^\ell (dw_{*i}\wedge\theta_i),
 \qquad \mathcal{V}=\|\Omega\|_\infty^{1/\ell}.
\]
Modulo common differentials, Section~\ref{eh:s2} bounds the norm
of $dg$ at infinity by $O(|g|+B^{-A})$ for any fixed $A>0$.
For exterior products we multiply these bounds.

\begin{lemma}[Jacobian estimate]\label{lem:ratio}
Fix a positive integer $r$ and a finite list of rational functions
before selecting the tuple. Include all varying coefficients in the
common data. Let $\eta=J\theta$ and denote by $J_i,\varphi_i$ the
values of $J,\varphi$ at sample $i$. Group the samples dyadically
by $|J_i|,|\varphi_i|$ as in Section~\ref{eh:s2}. Suppose $\eta$
has norm $O(C)$ at infinity in each sample, modulo the common
differentials, and $\Omega^{\otimes r}\prod_i\varphi_i$ is regular
above the affine locus on the fixed model and nonzero at
the tuple. Then
\begin{equation}\label{eq:ratio}
 \Pi \mathcal{V} |J|\ll B^{C_0/\ell+o(1)} C,\qquad
 \mathcal{V}^r |\varphi|\ge B^{-o(1)} .
\end{equation}
Here $C_0$ is independent of $\ell$, and $|J|,|\varphi|$ can be evaluated
at any of the selected points. The upper bound requires no regularity
assumption on the tensor. For the lower bound it suffices that some
fixed positive tensor power descends and is regular.
\end{lemma}
\begin{proof}
In $\Omega\prod_i J_i$, $\eta_i$ has top degree in the original
variables of sample $i$. We may therefore replace $dw_{*i}$ by
$d(w_{*i}-\gamma x_i-\delta-y_i/l)$ in the exterior product.
The latter differential has norm $O(1/\Pi)$ at infinity. Hence
\[
 \|\Omega\|_\infty\prod_i|J_i|\ll B^{C_0}(C/\Pi)^\ell.
\]
Taking $\ell$-th roots gives the upper bound. For the lower
bound retain the integral $w_{*i}$ at the finite places and
apply the height estimate of Section~\ref{eh:s2} to
$\Omega^{\otimes r}\prod_i \varphi_i$ or a fixed power of this tensor.
\end{proof}

For $\theta$ the exterior product of differentials of integral
free coordinates, $\Omega$ is regular above the affine locus,
so $\mathcal{V}\ge B^{-o(1)}$. Replacing any of these differentials
by differentials of rational functions gives the corresponding
Jacobian minor for $J$.

\lead{Projection}
Before projecting away $y$, replace $w_*$ by $\widehat w=lw_*-y$.
This change is invertible over the common field while $y$ is
retained, so the projected free coordinates remain algebraically
independent. Moreover, $\widehat w$ is integral even at primes
dividing $l$, and $|\widehat w-l(\gamma x+\delta)|\le2l/\Pi$.
Suppose the exterior product of the base differentials has norm
$O(U)$ and $\Pi=ULB^{-\tau}$. The base and auxiliary
differentials then contribute a factor $O(U/\Pi)=O(B^\tau/L)$
per sample before projection and $O(Ul/\Pi)=O(B^\tau)$
afterwards. Before projection we must also estimate the
differentials along the fibre.

In both applications we approximate the phase by polynomials on
narrow strips. The resulting polynomial relation may depend on the
strip, so we compare covers at two different widths.

\begin{lemma}[Concentration on a hypersurface]\label{tool:two-covers}
Consider $B^{\lambda-o(1)}$ distinct integral points of polynomial
size, where $\lambda$ tends to a positive limit. Suppose there is
a $c>0$ such that for every fixed degree bound $D$, each algebraic
set of degree at most $D$ and codimension at least two contains
$O_D(B^{\lambda-c})$ points. For each sufficiently small fixed
$h>0$, suppose $B^{h+o(1)}$ strips cover the points and
Lemma~\ref{eh:lem:ajhash} applies with $\Pi=B^{\lambda-3h}$ to
every subset of at least $B^{\lambda-2h}$ points on any one strip.
For the resulting generic tuples, assume the coordinate form
$\Omega$, including the auxiliary differentials, satisfies
$\|\Omega\|_\infty\ll B^{C-\eta\ell}$, where $C$ and $\eta>0$
may depend on $h$ but are independent of $\ell$. Then, along a
subsequence, an irreducible hypersurface of bounded degree and
polynomial height contains $B^{\lambda-o(1)}$ points.
\end{lemma}
\begin{proof}
On any strip with at least $B^{\lambda-2h}$ points a polynomial
of degree bounded in terms of $h$ vanishes on at least half the
points. Otherwise Lemmas~\ref{eh:lem:ajhash} and~\ref{lem:fixed-model}
give generic tuples with $\mathcal V\ll B^{C/\ell-\eta}$.
Choosing $\ell>C/\eta$ contradicts the lower bound in
\eqref{eq:ratio} with $r=1$ and $\varphi=1$.

Remove the points on the hypersurface and repeat until fewer than
$B^{\lambda-2h}$ remain on the strip. Interpolation and factorisation
give $O(\log B)$ irreducible components of polynomial height per
strip, leaving $O(B^{\lambda-h+o(1)})$ points uncovered in total.

Fix $h<c/4$. If the conclusion fails, each component of this
cover contains $O(B^{\lambda-c'})$ points of the original set for
some common $c'>0$. Repeat with $h'<\min(h,c')/4$, allowing a
larger degree bound. By the size of the second cover, common
components contain $O(B^{\lambda-c'+h'+o(1)})$ points in total.
Distinct components meet in codimension at least two, accounting
for $O(B^{\lambda-c+h+h'+o(1)})$ points. Even with the uncovered
points we have a power saving, a contradiction.
\end{proof}

\subsection{Forms and derivatives on marked curves}
\label{eh:s11}\label{eh:s12}\label{eh:sec:ajgm}
In Section~\ref{sec:osc}, fixing a candidate pair on a hypersurface
in four variables gives a curve in the other two. The poles of the
coordinate functions restrict which curves can contain many samples.

Choose some of the free coordinates as base coordinates. Over
the common field with these adjoined, suppose the remaining
coordinates lie on a geometrically integral curve with a
nonconstant free coordinate $m$. On its smooth projective model
of genus $g$ we mark the $s_\infty>0$ distinct geometric poles
of the integral coordinates. On each parameter stratum we choose
models, birational maps and parameters on the generic fibre and
spread them out over an open set where smoothness and the defining
identities persist. Noetherian induction and elimination give
bounded complexity and polynomial heights.

In genus zero, Riemann--Roch gives a parameter $T$ with a simple
pole at a chosen mark, defined over the field of the mark. With
one mark the coordinates are polynomials in $T$. With two we take
the other as the zero of $T$, obtaining Laurent polynomials over
the extension of degree at most two labelling the marks.

Let $K_0$ be generated by the common data and base coordinates of
all $\ell$ samples before adjoining the $w_{*i}$. For the exterior
product $\beta_0$ of the common and base differentials define
$\beta=\beta_0\wedge\bigwedge_i dw_{*i}$. Let $U$ bound the product
of the boundary monomials of Section~\ref{eh:s2} for the centred
base coordinates of one sample. Thus $U=1$ without base coordinates.
For $(b,a)$ with $(b,\rho)$ in a rectangle of widths $B,D_{\rm box}$,
we can take $U=BD_{\rm box}$, since $db\wedge da=db\wedge d\rho$
modulo common differentials.

\begin{lemma}[Heights on marked curves]\label{lem:marked-height}\label{eh:stable}
Suppose $2g-2+s_\infty\ge0$. There are two nonzero rational
relative differentials $\eta_j=a_j(dm)^{\otimes r}$, $j=0,1$,
of the same order $r$ on the generic curve, chosen before
adjoining $w_*$ or selecting the $\ell$ samples. In the stable
case $2g-2+s_\infty>0$, the ratio $G=a_1/a_0$ is nonconstant
on the curve. For $g=0$, $s_\infty=2$, both differentials equal
$(dT/T)^{\otimes2}$, so $G=1$.

On the fixed model of Lemma~\ref{lem:fixed-model}, each choice of
$j_i\in\{0,1\}$ gives a tensor $\Psi_{\boldsymbol j}$ regular above
the affine locus with
\begin{equation}\label{eq:marked-forms}
 \Psi_{\boldsymbol j}=
 \left(\beta\wedge\bigwedge_i dm_i\right)^{\otimes r}
 \prod_i a_{j_i,i},\qquad
 \|\Psi_{\boldsymbol j}\|_\infty
 \ll \big(B^C(U/\Pi)^\ell\big)^r ,
\end{equation}
where $a_{j,i}$ denotes $a_j$ in sample $i$ and $C$ is independent
of $\ell$. At generic tuples the multiplicative heights satisfy
\[
                 \prod_i\htn(G_i)
                      \ll B^{rC+o(1)}(U/\Pi)^{r\ell}.
\]
\end{lemma}

\begin{proof}
\emph{Choice of differentials.}
In genus zero with two marks, a change of parameter preserving
the pair sends $T$ to $cT$ or $c/T$ over the field of the marks.
Thus $(dT/T)^{\otimes2}$ descends even for conjugate marks.

In the stable case pass to a generic subsequence of the defining
coefficients. After labelling the marks we obtain a map from
the family with one moving point to the universal stable pointed
curve $\pi$. By Keel \cite[Theorem~0.4 and Corollary~4.9]{Keel},
the line bundle $\omega_\pi(\sum S_i)$, where the $S_i$ are
the marked sections, is big on every closed integral subvariety
meeting the locus of smooth curves with moving point away from
the marks. This assertion holds in characteristic zero.
A sufficiently divisible tensor power descends to the coarse
moduli space with unordered marks, since the finite stabilisers
act trivially on this power. Bigness can be checked after finite
surjective pullback to the space with labelled marks.

On the closure $Z$ over $\Q$ of the image in this quotient, a
sufficiently high power induces a birational map. Since the
pointed curve has finite automorphism group, varying the point
traces a curve in $Z$. Thus two sections over $\Q$ have nonconstant
ratio on the generic fibre. Their pullbacks give the required
differentials. The coefficients are rational in the coordinates
of one sample and the original data, of fixed degree on this locus.
The sections also apply to specialisations in $Z$.

\emph{Local generators.}
Restrict a divisorial valuation on the fixed model to $K_0$.
For a nontrivial restriction in the stable case, label the marks
and pass to a finite extension of the base. Properness of the
stack of stable pointed curves \cite[Theorem~2.7, p.~179]{Knudsen}
gives stable models over the extended valuation ring. By properness
each sample has a centre on its model. In an \'etale chart each
section is a regular multiple of the $r$-th power of a local
generator. We use a regular differential away from marks and nodes,
$dz/z$ at a mark $z=0$ and, at a node $z_1z_2=c$ with $c$ in the
base, the generator of the relative dualising sheaf
\[
                   dz_1/z_1=-dz_2/z_2\quad\text{relatively}.
\]
The two representatives of this residue differential differ by
$dc/c$, whose exterior product with $\beta_0$ vanishes.
For $g=0$, $s_\infty=2$ we only need $dT/T$. If the restriction
is trivial we work on the original smooth curves.

\emph{Regularity above the affine locus.}
If the restriction is trivial, no sample can specialise to a mark,
since some integral coordinate would have a pole. The extension
obtained by labelling the marks is then unramified and the forms
are regular.

For a nontrivial restriction, the residues of the base coordinates
have transcendence degree less than $\operatorname{trdeg}_{\Q}K_0$.
Hence $\beta_0$ restricts to zero on the divisor. For a local
uniformiser $u$ we have $\beta_0=du\wedge\mu+u\kappa$ with
$\mu,\kappa$ regular. In the extension, let $u=t^{e'}v$ with
$t$ a uniformiser and $v$ a unit. Then
\[
 \beta_0=t^{e'-1}dt\wedge\mu'+t^{e'}\kappa'
\]
with regular coefficients. In each exterior product the polar
parts of all logarithmic differentials are multiples of $dt/t$.
Consequently the first summand contributes no pole, and the second
has order at least $e'-1$ after multiplication by these differentials.
The pullback of $\Psi_{\boldsymbol j}$ thus has order at least
$r(e'-1)$. In characteristic zero the ramification contribution
for an $r$-fold canonical tensor is exactly $r(e'-1)$, so the
original tensor has nonnegative order.

\emph{Bounds at infinity.}
The common, base and relative differentials together have top
degree before adjoining the $w_{*i}$. As in Lemma~\ref{lem:ratio},
we may replace $dw_{*i}$ by $d(w_{*i}-\gamma x_i-\delta-y_i/l)$
in the exterior product, using representatives over the original field.

As in Section~\ref{eh:s2}, we factor out the boundary monomials
for the common coordinates, the centred base coordinates and the
differences $w_{*i}-\gamma x_i-\delta-y_i/l$. For a function
$f/Q$ with common denominator $Q$ this factor is $m/Q$, where
$m$ generates $(f,h^{-L})$ near the poles of $h$. Its reciprocal
$Q/m$ is regular off the boundary on these charts. Thus division by
the factors preserves regularity above the affine locus, including
above zeros of $Q$. Their product is $O(B^C(U/\Pi)^\ell)$ per
tensor factor. The local generators show that the remaining
differentials have at most logarithmic poles along the boundary.
This property descends since logarithmic orders multiply by $e'$
under ramification. Regularity in codimension one on the smooth
model now gives \eqref{eq:marked-forms}.

\emph{Height estimate.}
Regularity above the affine locus bounds the finite norms by a
constant, and by one outside a fixed finite set of primes.
Independent choices of $j_i$ give, at each place $v$,
\[
 \max_{\boldsymbol j}\|\Psi_{\boldsymbol j}\|_v
   =\|\Psi_{\boldsymbol 0}\|_v\prod_i\max(1,|G_i|_v).
\]
Multiplying over all places and applying the lower bound of
Section~\ref{eh:s2} to the product of norms of $\Psi_{\boldsymbol 0}$
gives the height estimate.
\end{proof}

For $g=0$ and $s_\infty=2$, the bound
$1\ll B^{rC+o(1)}(U/\Pi)^{r\ell}$ implies $\Pi\le UB^{o(1)}$
as $\ell$ increases. Suppose we have $B^{\lambda-o(1)}$ points
with $O(B^{\lambda-c})$ on each proper algebraic subset of
bounded complexity, for some fixed $c>0$. In the stable case,
discard the zeros and poles of $G$ and all points where $G$ has
height at most $B^{c/4}$. There are $O(B^{c/2})$ such rational
values, each defining a proper algebraic subset. On the remaining
tuples the product of heights exceeds $B^{c\ell/4}$. For
$\Pi\ge UB^{-\tau}$ this contradicts Lemma~\ref{lem:marked-height}
upon choosing $r\tau<c/8$ and then $rC/\ell<c/8$.

\lead{Derivatives along the curve}\label{sec:angular-calculus}\label{eh:s19}
It remains to treat genus zero with one or two marks. The case
of one mark also occurs in the plane. In the polynomial and
Laurent cases, respectively, let
\[
 (\varpi,\partial)=(dT,\partial_T)\quad\text{or}\quad
 (dT/T,T\partial_T),\qquad
 \Omega=\beta\wedge\bigwedge_i\varpi_i,\quad
 \mathcal{V}=\|\Omega\|_\infty^{1/\ell}.
\]
Interchanging the poles changes the signs of $\varpi$ and
$\partial$ modulo the base differentials, so even powers descend.

\begin{lemma}[Derivatives along the fibre]\label{lem:angular-weights}
For each integral coordinate $f$, assign weight $j$ to
$\partial^j f$, $j>0$. Let $\varphi_i$ be a sum of products of these derivatives of
total weight $r$ with coefficients in the integral coordinate ring up
to fixed denominators. Then $\Omega^{\otimes r}\prod_i \varphi_i$ is
regular above the affine locus for any transcendence basis of the
base consisting of integral coordinates. In the Laurent case we
may use weights at most $r$. For conjugate labels, all terms in
a given sum must have weights of the same parity, and we square
the tensor if necessary for descent.
\end{lemma}
\begin{proof}
Since $dg=(\partial g)\varpi$ modulo the base differentials,
\eqref{eq:chain} starting with $df$ uses exactly $j$ copies of
$\varpi$ for a derivative of order $j$. In the Laurent case use
$d\log T$ in the remaining copies. The preceding regularity
argument applies at divisors nontrivial on the base. Elsewhere
labelling is unramified and the derivatives are regular away
from the marks.
\end{proof}

It follows from \eqref{eq:ratio} that
$\mathcal V^r|\varphi_i|\ge B^{-o(1)}$ for nonzero $\varphi_i$.
With two poles, the squared logarithmic differential in
Lemma~\ref{lem:marked-height} gives
\[
 B^{-o(1)}\le\mathcal V\ll B^{C/\ell}U/\Pi.
\]
If $\mathcal V\le B^{o(1)}$, the squares of any fixed finite list
of derivatives $(T\partial_T)^j f$ of integral coordinates have
common denominator at most $B^{o(1)}$. As in \eqref{eh:jet}, we
take maxima at the finite places and group the denominators
dyadically before selection.

Let $W=\Pi\mathcal V/U$. For any fixed rational function $g$ of
the original sample over the common field and any fixed $L$,
\[
       W|\partial g|\le B^{C/\ell+o(1)}(|g|+B^{-L}).
\]
Replacing $\varpi$ by $dg$ in \eqref{eq:ratio} gives $J=\partial g$
and a form of norm $O(U(|g|+B^{-L}))$. For derivatives $J$ that
change sign on interchanging the poles, use $dJ=d(J^2)/(2J)$
and omit identically zero terms. Nonzero values are bounded below
by inverse powers of $B$, so increasing $L$ at the outset allows
iteration to any fixed order. The same holds for sufficiently
accurate rational approximations.

\section{Bessel phases and the planar case}\label{sec:plane}
In the plane we need $\delta_N^*$ and $\delta_{2N}^*$ of the same
sign and of order one, and an upper bound on the largest $Q_i$
among the complementary degrees.

\begin{theorem}[Planar radii]\label{mv:main}
Fix the normalised data and let $\eps>0$ be sufficiently small.
For all sufficiently large dyadic $M$ there exist an integer
$m_0\in[M,2M]$, an even integer
$N\sim2\pi\sqrt2\,m_0^{3/2}$ and a zero $R\sim4\pi m_0^2$
of $d_1$ such that, with
\begin{equation}\label{unified:plane}
 T=\eps/m_0,\qquad
 \delta_{jN}^*\in[1,2]\quad(j=1,2),\qquad
 Q_i\le m_0\quad (i\in\mathcal I_{\rm fin}\setminus\{N,2N\}).
\end{equation}
\end{theorem}

To apply Proposition~\ref{mh:prop:bifQnonlinear}, let $\eps\downarrow0$
and choose $M$ sufficiently large at each step. Then $T=o(1)$,
$TN^2/R\sim2\pi\eps$ and, by \eqref{unified:plane},
$L_i\le\eps(1+1/m_0)$ on $\mathcal I_{\rm fin}\setminus\mathcal P$.
Thus \eqref{mh:eq:bifQsum} holds with $\delta=\sqrt\eps$, since
the first bound is on the maximum and the second sum contains
only $L_0,L_{3N},L_{4N}$.

We first derive the Bessel estimates in all dimensions. We then
choose an arithmetic progression of pairs $(N,\ell)$, where $\ell$
indexes the zeros of $d_1$, satisfying the first part of
\eqref{unified:plane}. Section~\ref{sec:height} allows us to exclude
the pairs for which the second part fails.

\subsection{Radial estimates in every dimension}\label{eh:s16}\label{eh:sec:ftedge}
We use the notation of Section~\ref{sec:construction} and let $H\asymp R$.
Here and in Sections~\ref{sec:higher}--\ref{sec:osc},
$m=i+\nu$ is the Bessel order in degree $i$. For $m<R$, small
divisors occur when the phase of $d_i$ at a zero $R$ of $d_1$
is close to that of a zero of $d_i$.

For $r>m>0$, consider the change of variables
\[
 x=\sqrt{1-m^2/r^2},\quad s=rx-m\arccos(m/r),\quad
 t=x^2,\quad \rho=rx^3,\quad u=\sqrt{\pi rx/2}\,J_m(r).
\]
Then $s_r=x$, $\rho_s=3-2t\ge1$, and Bessel's equation becomes
$u_{ss}+(1+Q)u=0$ with $Q=(5-4t)/(4\rho^2)$. To construct
an asymptotic expansion for $u$, we use the identity
\[
 \partial_s(\rho^{-j}P(t))=\rho^{-j-1}D_j P(t),\qquad
 D_j=2t(1-t)\partial_t-j(3-2t).
\]
On polynomials of degree at most $j$, the matrix of $D_j$ in
the monomial basis is triangular with diagonal entries $2k-3j$,
$0\le k\le j$. Hence $D_j$ is invertible for $j>0$.

Starting with $a_0=1$, the recurrence
$2(a_{j+1})_s=(a_j)_{ss}+Qa_j$ therefore determines unique
coefficients $a_j=\rho^{-j}P_j(t)$ with $\deg P_j\le j$.
In particular, $a_1=(2t-5)/(24\rho)$. For $\rho\ge1$ we have
\begin{equation}\label{eh:fedge:vol}
 u=\Re\big(e^{\mathrm i(s-\pi/4)}h\big)+O_M(\rho^{-M-1}),
 \qquad h=\sum_{j=0}^M\mathrm i^j a_j ,
\end{equation}
with the same error after differentiation in $s$. For fixed $m$,
the expansions in \cite[(10.17.3) and (10.17.9)]{DLMF} give
agreement to $o(1)$ at infinity for both $u$ and $u_s$. Substitution in the differential
equation leaves a residual $O_M(\rho^{-M-2})$. Since $\rho_s\ge1$,
the $L^1$ norms of the residual and $Q$ on $[s,\infty)$ are
$O_M(\rho^{-M-1})$ and $O(\rho^{-1})$, respectively. Variation of
constants with the sine kernel and Gronwall's inequality give
both bounds uniformly in $m$.

\lead{The grids for the radius and the phase}
Let $p=\pi^2$ and $\alpha=1/p$. To include the Dirichlet case
in the phase estimates, we use the convention
\[
 (q,\epsilon_B)=
 \begin{cases}
  (\cN/\cD,0),& \cD>0,\\
  (0,1),&(\cD,\cN)=(0,1).
 \end{cases}
\]
Thus $q=0$ is a convention in the Dirichlet case.
Let $\theta=\arctan q$, $w=\theta-\cD\cN$ and
$S_x=\sqrt{\cD^2+\cN^2x^2}$. We index the zeros of $d_1$ by $a$
and those of $d_i$ for even $i$ by $k$, where
\[
 a\in\Z+c/2-1/4-\epsilon_B/2,\quad a\asymp H,\qquad
 k\in\Z+3/4-\epsilon_B/2.
\]
For $0\le m<\pi a$ define
\[
 z=m/a,\quad X=(1-z^2/p)^{1/2},\quad
 F(z)=X-\frac{z}{\pi}\arccos(z/\pi),\quad
 G(z)=\frac{\arctan(qX)-\theta X}{\pi}.
\]
Then $F-zF'=X$ and $F''=1/(pX)$. Let $U(X)=X+N/(HX)$.
We use \eqref{mh:sv:phasebound} to restrict the orders with
large $Q_i$, and \eqref{mh:sv:drel} to estimate $d_i/e_i^{\rm rad}$
at the distinguished degrees.

\begin{lemma}[Phase at a reference radius]\label{mh:sv:phase}
For each sufficiently large $a$ on the radius grid, $d_1$ has
a unique zero $R_a$ in $|r-(\pi a-\theta)|<1/4$ and
\[
 R_a=\pi a-\theta+\frac{\eta_0}{\pi a}+O(a^{-2}),\qquad
 \eta_0=-(4c^2-1)/8+(n-1)\cN^2/2.
\]
Let $0<\rho_T<1/10$, $R=R_a$ and $0<m\le R-R^{1/3+\rho_T}$.
Then $X\gg H^{-1/3+\rho_T/2}$. For $J_0$ sufficiently large,
depending on $\rho_T$, there is a phase function of the form
\begin{equation}\label{mh:sv:series}
 \mathcal L(a,m)=aF(z)+G(z)+\sum_{j=1}^{J_0} a^{-j}F_j(z).
\end{equation}
The functions $X^{3j}F_j$ for odd $j$ and $X^{3j-1}F_j$ for
even $j$ are real analytic in $X^2$ on a neighbourhood of $[0,1]$.
The first correction is
\begin{equation}\label{mh:sv:F1}
 pF_1=\eta_0 X+\frac{2X^2-5}{24X^3}
 +\frac{\theta(1-X^2)}{2X}\left(\theta-\frac{2\cD\cN}{S_X^2}\right)
 -\frac{\cN^2(cX^2-1/2)}{XS_X^2}.
\end{equation}
Uniformly in this range, $|\partial_m\mathcal L|\asymp X$.
For $m=i+\nu$ with $i$ even, if $Q_i$ is sufficiently large
then some $k$ on the phase grid satisfies
\begin{equation}\label{mh:sv:phasebound}
 |\mathcal L(a,m)-k|\ll U(X)/Q_i+H^{-6}.
\end{equation}
For any such $m=i+\nu$ with $i$ even, if $X\ge1/2$ and
$\Delta=\mathcal L-k=o(1)$ then
\begin{equation}\label{mh:sv:drel}
 \frac{d_i}{e_i^{\rm rad}}
 =\frac{\pi S_X^2}{X}\Delta+O(\Delta^2+H^{-1}|\Delta|+H^{-6}).
\end{equation}
\end{lemma}

\begin{proof}
Multiplying $g_i$ and $g_i'$ by $\sqrt{\pi rx/2}\,r^{-c}$
gives $u$ and $x(u_s+\Lambda u)$, respectively, where
$\Lambda=(ct-1/2)/\rho$. Hence the complex amplitude for
$d_i$ in \eqref{eh:fedge:vol} is
\[
 (\cD+\mathrm i\cN x)
 \left[h+\frac{\cN x}{\cD+\mathrm i\cN x}(h_s+\Lambda h)\right].
\]
The first factor has argument $\arctan(qx)+\epsilon_B\pi/2$,
which accounts for the shifts of the two grids. The quotient
in the second factor extends analytically to $x=0$, since for
$\cD=0$ it is simply $-\mathrm i$. Changing $x$ to $-x$ reverses
the sign of $\rho$ and conjugates the expression in square brackets.
Its argument is therefore odd in $x$, with leading term
$a_1-\cN^2x^2\Lambda/S_x^2$.

For $m=c$, $s=r-\pi c/2+c^2/(2r)+O(r^{-3})$.
By \eqref{eh:fedge:vol} and the radial equation, the normalised
$d_1$ is, up to sign, $\sin(r-\pi a+\theta)+O(a^{-1})$
in $C^1$ on $|r-(\pi a-\theta)|\le1/4$. It is therefore strictly
monotone with opposite signs at the endpoints. Inversion at
the simple zero gives the expansion of $R_a$ to any fixed order.

We evaluate $(s+\arg(\text{amplitude}))/\pi-\epsilon_B/2$
at $r=R_a$ by expanding about $r_0=\pi a$. This gives
\eqref{mh:sv:series}--\eqref{mh:sv:F1}. To check uniformity near
the turning point, note that $dx/dr=(1-x^2)/(rx)$, so each
radial differentiation of a term in the inverse-power expansion
introduces at most a factor $O((rx^2)^{-1})$ in the bound.
Since $s_r=x$, all terms following $s(r_0)$ have odd Laurent
expansions in $X$ at zero. At order $a^{-j}$ the pole has
order at most $3j$, which proves the asserted analyticity.
Throughout the interval between $r_0$ and $R_a$ we have
$x/X=1+O((HX^2)^{-1})$ and $HX^3\gg H^{3\rho_T/2}$.
Thus we can truncate both expansions with a uniform error
$O(H^{-6})$.

For the derivative estimate it suffices to differentiate
the finite sum \eqref{mh:sv:series} at fixed $a$. Since
$G'=O(X^{-1})$ and $F_j'=O_j(X^{-3j-2})$,
\[
 \partial_m\mathcal L=F'(z)
   +O\bigl(X((HX^2)^{-1}+(HX^3)^{-2})\bigr).
\]
The error is $o(X)$ and $-F'(z)=\arccos(z/\pi)/\pi\asymp X$.

For large $Q_i$, $|e_i^{\rm rad}|\ll x/S_x$ in the above normalisation.
For $\cD>0$ this follows by absorbing the term $\cN d_i$ in
$g_i'=\cD e_i^{\rm rad}+\cN d_i=O(x)$. For $\cD=0$ it follows
from $g_i=O(1)$. The amplitude is comparable to $S_x$ in
modulus, so the distance to the phase grid is
$O(W_iX/(S_X^2Q_i)+H^{-6})$. Since $W_i\ll S_X^2+N/R$,
this proves \eqref{mh:sv:phasebound}.

For $X\ge1/2$, the normalised $d_i$ and $e_i^{\rm rad}$ are
sinusoids in $\Delta$ up to errors of order $O(H^{-6})$.
At $\Delta=0$, the derivative of the first sinusoid and the
value of the second are $-\pi S_X$ and $-X/S_X$, respectively,
up to a common sign and errors of order $O(H^{-1})$. Expanding
the quotient gives~\eqref{mh:sv:drel}.
\end{proof}

\lead{Orders above the turning point}\label{eh:evanescent}
For $m\ge R$, integration of $(rJ_m')'=(m^2/r-r)J_m$ gives
$J_m,J_m'>0$ on $(0,R]$. The logarithmic derivative
$v=rJ_m'/J_m$ satisfies $rv'=m^2-r^2-v^2$. Comparison, starting
from the series at zero, shows that $v$ increases with $m$ and
$\sqrt{m^2-r^2}\le v\le m$.

For $m/R$ in a compact subinterval of $(1,\infty)$ let
$\Xi=\sqrt{m^2/r^2-1}$,
$U_1(\Xi)=c+1/(2\Xi^2)$ and
$U_2(\Xi)=-(4\Xi^2+5)/(8\Xi^5)$. At $r=R$,
\begin{equation}\label{mh:eq:bifQevric}
 \psi=g_i'/g_i=\Xi+U_1(\Xi)/r+U_2(\Xi)/r^2+O(R^{-3}).
\end{equation}
Indeed, let $Y$ denote the first three terms on the right.
Since $r\Xi'=-(1+\Xi^2)/\Xi$, substitution of $Y$ into
$\psi'+\psi^2=(n-1)\psi/r+\Xi^2-c^2/r^2$ gives a residual
$O(R^{-3})$ on $[R/2,R]$. The difference $\psi-Y$ satisfies
a linear equation with coefficient $\psi+Y-(n-1)/r\gg1$.
Its value at $R/2$ is $O(1)$ and hence contributes only an
exponentially small error at $R$.

\lead{Algebraic solutions of the phase equation}
To compare the phase with algebraic functions here and in
Section~\ref{sec:osc}, we use the identities for $f_*(x)=F(\pi x)$
\begin{equation}\label{eq:slope}
 f_*(x)-x f_*'(x)=\sqrt{1-x^2},\qquad
 (1-x^2) f_*''(x)=f_*(x)-x f_*'(x).
\end{equation}

\begin{lemma}[Nonalgebraicity of the phase]\label{lem:slope}
On an algebraic curve in characteristic zero let $x$ be a
nonconstant rational function. No rational function $s$ satisfies
$(1-x^2)(ds)^2=c_0(dx)^2$ for a nonzero constant $c_0$.
Consequently the only algebraic solutions of the differential
equation in \eqref{eq:slope} are constant multiples of $x$.
In particular no germ of $f_*$ is algebraic.
\end{lemma}
\begin{proof}
At a pole of $x$ on the smooth projective model, $ds$ would
have a simple pole, impossible since an exact differential
has zero residue.

For an algebraic solution $Y$ of the differential equation, let
$s=dY/dx$ on its curve. Since $d(Y-xs)=-x\,ds$, the equation
implies that $(Y-xs)^2/(1-x^2)$ is constant. This expression
equals $(1-x^2)(ds/dx)^2$, so the first part of the lemma shows
that the constant is zero. Hence $Y=xs$ and $ds=0$. The first
identity in \eqref{eq:slope} rules out this possibility for $f_*$.
\end{proof}

\subsection{Two resonant degrees}\label{sec:resonant-degrees}
In the plane $m=i=jN$. We denote the radius index by
$\ell\in\Z+1/4-\epsilon_B/2$ to distinguish it from $m_0$ in
Theorem~\ref{mv:main}. We need many pairs $(N,\ell)$ for which
$\mathcal L(\ell,N)$ and $\mathcal L(\ell,2N)$ both lie just
above points of the phase grid.

The mean requires no phase estimate. Indeed,
$g_0'=g_0/R-g_1$ and $(g_0,g_1)\parallel(\cD,-\cN)$ give
$e_0^{\rm rad}/d_0=\cD^2/(R+\cD\cN)$, so $Q_0\ll1/R$.

The quadratic and quartic terms in $\ell F(jN/\ell)$ are
\[
 A_2j^2+A_4j^4,\qquad A_2=\frac{N^2}{2p\ell},\qquad
 A_4=\frac{N^4}{24p^2\ell^3}=\frac{A_2^2}{6\ell}.
\]
When $N$ is even and $\ell$ lies on the radius grid, $\ell-jN/2$
lies halfway between consecutive points of the phase grid.
To find target values for $A_2,A_4$ giving resonance at $j=1,2$,
we first allow $N,\ell$ to vary continuously and solve
\[
 A_2+A_4\equiv 4A_2+16A_4\equiv\tfrac12\pmod 1.
\]
Eliminating $A_2$ gives $12A_4\equiv1/2\pmod 1$. The smallest
positive choice $A_4=1/24$ gives $A_2\equiv11/24\pmod 1$,
$\ell=4A_2^2$ and $N=2\pi\sqrt2\,A_2^{3/2}$.

We now impose the grid conditions on $N$ and $\ell$. Let
$L=\sqrt M$. Given $m_0\in[M,2M]\cap\Z$, we choose a target value
$A$ for $A_2$ and consider even $N$ and radius indices $\ell$ of the form
\[
 A=m_0+11/24,\qquad N=2\pi\sqrt2 A^{3/2}+\eta\sqrt{m_0},\qquad
 \ell=\frac{\alpha N^2}{2A}+\frac w\pi+v ,
\]
where $\eta$ and $v$ are bounded. Then $R\sim4\pi m_0^2$ and
$R/N=\sqrt{2A}+O(L^{-1})$. Since $G''(0)=w/(\pi p)$, the shift
$w/\pi$ in $\ell$ cancels the contribution $wj^2/(4\pi m_0)$
of $G$ at order $m_0^{-1}$.
Expanding \eqref{mh:sv:series} using $F''=1/(pX)$ gives, for
$1\le j\le L^{1/3}$,
\[
 \mathcal L(\ell,jN)=\ell-\frac{jN}{2}+Aj^2+\frac{j^4}{24}
   +\frac{P(j)}{m_0}+O\left(\frac{j^8}{M^2}\right),\qquad
 P(j)=-\frac v4j^2-\frac{\eta}{24\pi\sqrt2}j^4+\frac{j^6}{160}.
\]
Since $j^2(11+j^2)/24\in\frac12\Z$, the first four terms sum
to a grid point or a midpoint between consecutive grid points.
For $j=1,2$ the sum is on the grid.

Consider the square in the $(\eta,v)$-plane of side $\kappa\eps$
centred at the unique solution of $\pi P(1)=\pi P(2)=3\eps/2$.
For $\kappa$ sufficiently small, \eqref{mh:sv:drel} gives
\[
 \delta_{jN}^*=(\pi P(j)+o(1))/\eps\in[1,2],\qquad j=1,2,
\]
throughout this square. Moreover,
$P(j)=j^2(j^2-1)(j^2-4)/160+O(\eps j^4)$.
For sufficiently small $c_0,\eps$ the correction
$P(j)/m_0+O(j^8/M^2)$ lies in $[2/m_0,1/8]$ for
$3\le j\le c_0L^{1/3}$. This excludes $Q_{jN}>m_0$ in
this range. Indeed, since $X,W_{jN}\to1$, \eqref{mh:sv:phasebound}
and then \eqref{mh:sv:drel} would give a distance of at most
$(1+o(1))/(\pi m_0)$ to the grid.

\lead{An arithmetic progression of pairs $(N,\ell)$}
We need $(\eta,v)$ to stay in the square and the multiples of
$N$ to stay away from $R$ and, for $q<0$, the possible zero
above $R$.

Choose a power of two $p_0$ sufficiently large that
$1/p_0<\kappa\eps/10$ and the separation estimates below hold.
Let $a=2p_0$ and take $L$ sufficiently large in terms of $p_0$.
For odd $b>0$, round $\pi^2 b^2/(8a^2)$ to the nearest
$A\in\Z+11/24$. The condition $M<m_0<2M$ leaves an interval
of length $\asymp p_0L$ for $b$. We require
\[
 \zeta\sqrt{2A}=\frac{\zeta\pi b}{4p_0}+O(L^{-1})
\]
to be at distance at least $1/10$ from the integers for $\zeta=1$
and, if $q<0$, also for $\zeta=1/|\cN|$. Counting in unit
intervals shows that each condition excludes at most a proportion
$1/5+O_\zeta(1/p_0+1/L)$ of the choices.

Near the centre of the square we have
$\alpha N/A=2\sqrt{2A}/\pi+O(L^{-1})=b/a+O(L^{-1})$.
Increasing $N$ by two changes $v$ modulo one by
$-b/p_0+O_{p_0}(L^{-1})$. Since $b$ is odd, $p_0$ consecutive
even $N$ give a translated grid of spacing $1/p_0$ up to
$O_{p_0}(L^{-1})$, with $\eta$ varying by $O_{p_0}(L^{-1})$.
We can thus choose $N_0,\ell_0$ with $(\eta,v)$ in the concentric square of
half the side length. Along the progression
\[
 N=N_0+at,\qquad \ell=\ell_0+bt,\qquad t\in\Z,\quad |t|\le c_1L,
\]
the changes in $\eta,v$ are $O_{p_0}(c_1+c_1^2)$, so a sufficiently
small fixed $c_1$ keeps $(\eta,v)$ in the original square.

It follows from $R/N=\sqrt{2A}+O(L^{-1})$ that $|i/R-\zeta|\gg L^{-1}$
for the above choices of $\zeta$. For $R<i\le A_*R$ we deduce
$Q_i\ll L$ from Section~\ref{eh:evanescent}. Indeed, $g_i'/g_i$
is bounded, increases with $i$ and is at least $\sqrt{i^2/R^2-1}$.
When $q<0$ it differs from this lower bound by $O(1/R)$ near
$i/R=1/|\cN|$.

For $i=jN<R$, let $z=jN/\ell$. The separation from the turning
point gives $x=X=\sqrt{1-z^2/p}\gg L^{-1/2}$. Hence $U(x)\ll1$
and the sum of the terms following $G$ in \eqref{mh:sv:series}
is $O(L^{-4}x^{-3})=o(L^{-2})$. By \eqref{mh:sv:phasebound},
if the complementary bound in \eqref{unified:plane} fails at $t$,
there must be a pair $(j,k)$ satisfying
\begin{equation}\label{mv:phase}
 L^{1/3}\ll j\ll L,\quad k\in\Z+3/4-\epsilon_B/2,\quad
 f=k-\Phi=O(L^{-2}),\quad \Phi=\ell F(z)+G(z).
\end{equation}

\subsection{Excluding other resonances along the progression}
There are $\asymp L$ choices of $t$. For each $t$ admitting a
pair $(j,k)$ as in \eqref{mv:phase}, choose one such pair.
We bound the number of resulting triples on curves of bounded
degree. If every $t$ admits such a pair, Lemma~\ref{tool:two-covers}
then gives a surface on which we can differentiate independently
in $t$ and $j$.

\lead{Derivatives of the phase}
Since $bN/(a\ell)\sim2$, we have $|aj-bz|\asymp j$.
For fixed $j$, $(\ell F)_{tt}=(aj-bz)^2/(p\ell x)$. Together
with $G'=O(z/x)$ and $G^{(r)}=O_r(x^{1-2r})$ for $r\ge2$,
this gives
\begin{equation}\label{progress:curvature}
 \Phi_{tt}\asymp j^2L^{-4}/x,\qquad
 |\Phi_{ttt}|\ll j^2 L^{-7}x^{-3}.
\end{equation}
Suppose $x=L^{o(1)}$. Let $\mathcal D=\partial_j$ or
$\mathcal D=\partial_t+s\partial_j$ with $s$ constant along
the line and $|s|=L^{o(1)}$. In the latter case $sN/\ell$
dominates $\partial_t z=O(jL^{-4})$. In both cases
$|\mathcal D z|=L^{-1+o(1)}$ and, for $r\ge2$,
$\mathcal D^r z=O_r(|\mathcal D z|L^{-3(r-1)})$.
Since $F^{(5)}\asymp z x^{-7}$ and $z\gg L^{-2/3}$,
\begin{equation}\label{line:fifth}
 |\mathcal{D}^5\Phi|\sim\ell F^{(5)}|\mathcal{D}z|^5=zL^{-1+o(1)} .
\end{equation}
Indeed, the leading term has magnitude at least $L^{-5/3+o(1)}$.
All other terms from $\ell F(z)$ involve a derivative of $\ell$
or a higher derivative of $z$, so are $O(L^{-3+o(1)})$.
The contribution of $G(z)$ is $O(L^{-5+o(1)})$.

\lead{Derivatives at the sample points}
On each dyadic interval of $y=\sqrt{\pi-z}\asymp x$, use
strips of relative width $L^{-h}$ for small fixed $h>0$.
Since the phase is analytic in $y$ up to zero, we can expand it
in $z$ on each strip. Rounding the common coefficients gives
rational approximations to the phase and any fixed number of
derivatives to within any prescribed inverse power of $L$.

Since the values of $t$ are distinct, we apply
Lemma~\ref{eh:lem:ajhash} to this coordinate with multiplicity
one. After dyadic grouping choose $r_*$ samples with precision
$\Pi$, where $r_*$ is sufficiently large. Let
$\mathcal V=\|\Omega\|_\infty^{1/r_*}$ for the augmented
top form. For a free coordinate $u$, denote by $B_u$ the product
of the bounds on the other original free coordinates. Replacing
$du$ by $dg$ in \eqref{eq:ratio} and using \eqref{tool:jetform}
for a grid coordinate $K$ gives, for fixed $\delta>0$ and
arbitrarily large $a_0$,
\begin{equation}\label{direct:linejets}
 \mathcal{V}\ge L^{-\delta},\quad \mathcal{V}|g_u|\le L^\delta(B_u/\Pi)(|g|+L^{-a_0}),
 \quad \mathcal{V}^{2r-1}|\partial_u^r K|\ge L^{-\delta}\ \text{if nonzero}.
\end{equation}

\lead{Curves}
We claim that each curve of degree at most $D$ contains
$O_D(L^{1-c})$ triples for some $c>0$ independent of $D$.
Otherwise, for each sufficiently large integer $p_*$ there is
a degree bound $D_{p_*}$ for which at least $L^{1-\eta}$
triples lie on such a curve for arbitrarily large $L$, where
$\eta=1/p_*$.

Fix $p_*$. By the interpolation argument in Section~\ref{eh:s2}
we may restrict to an irreducible curve of polynomial height
containing a fixed positive proportion of these triples.
Since the values of $t$ are distinct, $j=J(t)$ and $k=K(t)$ are algebraic
functions.

Take $h=\delta=\eta$. After subdivision into $O(L^{\eta+o(1)})$
strips and dyadic grouping, one class contains at least
$L^{1-3\eta}$ triples. We use $\Pi=L^{1-4\eta}$. Before sampling
we exclude ramification points and the boundedly many zeros of
nonzero rational derivatives used in \eqref{direct:linejets} through
order five. As in Section~\ref{eh:s2}, we fix the bounds on the
common data before choosing the number of samples. Only then
do we let $p_*\to\infty$, choosing $L$ at each stage so that all
constants are at most $L^\eta$. Thus each application of the
height inequality uses a fixed degree bound.

The estimate for $dt$ gives $\mathcal V\le L^{1+o(1)}/\Pi$,
so $\mathcal V=L^{o(1)}$. Repeated application of
\eqref{direct:linejets} gives $|f^{(r)}|\le L^{-2-r+o(1)}$
for $r\le5$ and $|J''|\le L^{-1+o(1)}$. The lower bound in
\eqref{direct:linejets} therefore forces $J''$ to vanish
identically. If $J$ is constant, \eqref{progress:curvature} gives
$L^{-10/3}\ll|K''|\sim\Phi_{tt}\ll L^{-3/2}$, contradicting
the same lower bound.

If $J$ has nonzero slope, the $t$- and $j$-projections each
contain $L^{1-o(1)}$ distinct integers in an interval of length
$O(L)$. Comparing diameters gives $|J'|=L^{o(1)}$.
Applying \eqref{direct:linejets} to $\pi-z$ yields
$L^{-1+o(1)}=|z'|\le L^{-1+o(1)}x^2$, so $x=L^{o(1)}$.
With $s=J'$, \eqref{line:fifth} now gives
$|K^{(5)}|\sim|\mathcal D^5\Phi|=zL^{-1+o(1)}$.
This again contradicts \eqref{direct:linejets} and proves the
claim for curves.

\lead{Surfaces}
Suppose there are $L^{1-o(1)}$ triples. With $\Pi=L^{1-3h}$,
replacing $dk$ by $df$ in $dt\wedge dj\wedge dk$ gives a bound
$O(L\cdot L\cdot L^{-2}/\Pi)$ per sample after adjoining the
auxiliary integer. The estimate for curves handles codimension
two. Lemma~\ref{tool:two-covers} therefore gives an irreducible
surface of bounded degree containing $L^{1-o(1)}$ triples.
This surface dominates the $(t,j)$-plane. Otherwise $j$ is algebraic
over $t$ and $k$ is free over $t$. Modulo common differentials,
$dt\wedge dk=dt\wedge df$, so the bound per sample with free
coordinates $t,k$ is $O(L^{-1}/\Pi)$, contradicting
\eqref{direct:linejets}. Thus $k=K(t,j)$ is algebraic over $t,j$.

Let $D$ bound the degree of the surface. The function
$\phi(y)=F(\pi-y^2)$ is analytic on $[0,\sqrt\pi]$, even at
zero since $\arccos(1-y^2/\pi)=2\arcsin(y/\sqrt{2\pi})$.
For every polynomial $P$ of degree at most $2D$ and coefficient
norm one, $P(y,\phi(y))$ has no identically zero germ by
Lemma~\ref{lem:slope}, since $y$ is algebraic over $z$.
By compactness of the coefficient sphere times $[0,\sqrt\pi]$,
there exists $r_0\ge5$ depending only on $D$ with
\[
 \max_{0\le r\le r_0}\big|\partial_y^r P(y,\phi(y))\big|\gg_D 1 .
\]
We repeat the selection of samples used for curves, now taking
derivatives through order $r_0$. Passing to a subsequence we
have $\mathcal V=L^{v+o(1)}$ and $x=L^{-\sigma+o(1)}$.
Applying \eqref{direct:linejets} to $\pi-z$ and $f$, with
$B_j\asymp L$ and $B_t\asymp j$, gives, for $1\le r\le r_0$,
\[
 0\le v\le1-2\sigma,\qquad
 \mathcal{V}^r\big(|\partial_j^r f|+(L/j)^r|\partial_t^r f|\big)
 \le L^{-2+o(1)}.
\]
Fix $t$ at the sample. Substituting $j=\ell(\pi-y^2)/N$,
$k=\ell u$ in the surface equation and normalising gives such
a polynomial $P(y,u)$. On the \'etale locus, $P(y,K/\ell)=0$
locally. Since $\ell\asymp L^4$ and $j^{(r)}(y)=O(L)$ for
$r\ge1$, the chain rule gives
\[
 |\partial_y^r(f/\ell)|\le L^{-6+r(1-v)+o(1)}
 \qquad(0\le r\le r_0).
\]
If $v\ge1-1/r_0$, then $K/\ell-\phi=(f+G(\pi-y^2))/\ell$
is $O(L^{-4})$ through order $r_0$ by analyticity of $G(\pi-y^2)$.
Since $P(y,K/\ell)=0$, all derivatives of $P(y,\phi(y))$ through
order $r_0$ would be $O_D(L^{-4})$ at the sample, a contradiction.
Hence $v<1-1/r_0$.

We now use this strict upper bound together with $v\le1-2\sigma$.
By \eqref{progress:curvature}, the exponents of
$\mathcal V^5|K_{ttt}|$ and $\mathcal V^2|K_{tt}|$ are bounded
above by
\[
 \max(5v-5+3\sigma,2v-2)\quad\text{and}\quad
 \max(2v-2+\sigma,-2),
\]
respectively. Both are negative. The first bound contradicts
\eqref{direct:linejets} unless $K_{ttt}$ vanishes identically.
Indeed, if the zero set were proper, it would lie in curves
of bounded degree, already excluded by the estimate for curves.

The identity $K_{ttt}=0$ allows us to sharpen the lower bound
for $K_{tt}$. In the function field of the enlarged sample,
let $E$ be the relative algebraic closure of the field generated
by the common data and $j,w_*$. Then $E$ is the field of
constants of $\partial_t$, so $K\in E[t]$ has degree at most
two. The fibre has function field $E(t)$ with its only mark at
infinity. Its differential is $dt$, so the top form defining
$\mathcal V$ is unchanged. Lemma~\ref{lem:angular-weights} gives
$\mathcal V^2|K_{tt}|\ge L^{-o(1)}$ if $K_{tt}\ne0$.
The second negative exponent therefore forces $K_{tt}=0$.

It follows that $|f_{tt}|=\Phi_{tt}\asymp j^2L^{-4}/x$.
Substitution in $\mathcal V^2(L/j)^2|f_{tt}|\le L^{-2+o(1)}$
gives $\mathcal V^2/x\le L^{o(1)}$, so $2v+\sigma\le0$.
Hence $v=\sigma=0$ and $|\partial_j^5f|\le L^{-2+o(1)}$.
Equation~\eqref{line:fifth} now contradicts
\eqref{direct:linejets} for $\partial_j^5K$.

Thus some $t$ admits no pair $(j,k)$ satisfying \eqref{mv:phase}.
For this $t$, $\delta_N^*,\delta_{2N}^*\in[1,2]$ and
$Q_i\le m_0$ for every $i\in\mathcal I_{\rm fin}\setminus\mathcal P$,
which proves Theorem~\ref{mv:main}.

\begin{corollary}[The planar profile]\label{cor:planar-profile}
For $n=2$ the domains in Theorem~\ref{thm:main} can be chosen
so that, uniformly in $\phi$,
\[
 h_j(\phi)=3T_j\big(\sqrt2\cos(N_j\phi)-\cos(2N_j\phi)\big)+o(T_j),
\]
where $N_j\to\infty$ and $T_j=\eps_j/m_{0,j}$ in the notation
of Theorem~\ref{mv:main}. The rotational symmetry of $\Omega_j$
is exactly $N_j$-fold and
\[
 d_{\rm H}(\partial\Omega_j,\partial B_{R_j})\sim 3(1+\sqrt2)\,T_j.
\]
\end{corollary}
\begin{proof}
On the square in Section~\ref{sec:resonant-degrees} we have
$\delta_i^*=3/2+O(\kappa)+o(1)/\eps$ for $i=N,2N$.
Let $\eps,\kappa\downarrow0$. At each step choose $p_0$ and
then a dyadic $M$ sufficiently large that \eqref{unified:plane}
holds and the last error is at most $\kappa$ in modulus. Both
ratios tend to $3/2$, so in the order $(2N,N)$ the root in
Section~\ref{sec:solve} tends to $(-3,3\sqrt2)$. The formula for
$h_j$ follows from \eqref{eq:boundary-profile}. Since
$|\sqrt2\cos\theta-\cos(2\theta)|\le1+\sqrt2$ with equality
at $\theta=\pi$, the estimate for the Hausdorff distance follows.

By construction $\Omega_j$ is invariant under rotation through
$2\pi/N_j$. Every rotational symmetry fixes the centroid, which
is the origin. Since the cosine coefficient of degree $N_j$ is
$3\sqrt2\,T_j+o(T_j)$, the angle of any such rotation must be
a multiple of $2\pi/N_j$ for all sufficiently large $j$.
We pass to a subsequence as in Section~\ref{sec:reduction}.
\end{proof}

\section{Selecting radii in higher dimensions}\label{sec:higher}
For $n\ge3$ we choose $R$ and $N$ simultaneously to bound the
sum of $v_iL_i$ over complementary degrees in $\mathcal I_{\rm fin}$
in \eqref{mh:eq:bifQsum}.

\begin{theorem}[Radii in higher dimensions]\label{mh:vq:main}
Fix $n\ge3$ and the normalised data $(\cD,\cN)$. For each
sufficiently small fixed $\omega>0$, there exist arbitrarily
large $H$ for which we can choose an even degree $N$ and a zero
$R$ of $d_1$ satisfying the hypotheses of
Proposition~\ref{mh:prop:bifQnonlinear} with
\[
 R\asymp H,\qquad N\asymp H^{(1+\omega)/2},\qquad
 T=H^{-1.19},\qquad \delta=H^{-.18}.
\]
\end{theorem}

We group the pairs $(b,a)$, with $b=N+\nu$ and $R=R_a$ as in
Lemma~\ref{mh:sv:phase}, by the half-integer $s/2$ nearest to
$\mathcal L(a,b)-(a-b/2)$. Restricting $s$ to primes simplifies
the count up to degree $2N$. Near and above the turning point,
extra resonances lie close to two curves in the $(a,m)$-plane.
Too many would force $m$ to be a polynomial in $b,a$, contrary
to the expansions of the zeros. Section~\ref{sec:osc} treats
the remaining oscillatory degrees.

\subsection{The lattice of candidate pairs}\label{eh:s1}
Let $e=10^{-9}$. Fix $0<\rho_T<e/10^4$ and the expansion in
Lemma~\ref{mh:sv:phase}. We require $0<\omega<e/10^4$, with
a further restriction in Proposition~\ref{mh:sv:surface}.
For convergent denominators $Q$ of $8\alpha=8/\pi^2$ and odd
primes $s\in[S,2S]$, define $H,B,S,D_{\rm box}$ by
\begin{equation}\label{tool:scale}
 Q=B^{1.19},\qquad B=(HS)^{1/2},\qquad S=H^\omega,\qquad
 D_{\rm box}=H^{-.19}/s,\quad S\le s\le2S.
\end{equation}
The number of pairs per prime will be of order
\[
 BD_{\rm box}\asymp H^{.31-\omega/2}=B^\lambda,\qquad
 \lambda=\frac{.62-\omega}{1+\omega}>.619 .
\]
The width gives $sD_{\rm box}/H=T$ for the divisor in degree $N$.

Two estimates explain the choice of $.19$. If we replace it by
$\eta$ in \eqref{tool:scale}, then $T=H^{-1-\eta}$ and
$BD_{\rm box}\asymp H^{1/2-\eta-\omega/2}$. Near the turning
point (Section~\ref{mh:sv:primary}) we need
$BD_{\rm box}H^{-.32}=o(1)$, for which $\eta>.18$ suffices.
In the determinant of Section~\ref{eh:s4}, the two differentiation
operators in normalised coordinates contribute powers
$\eta+O(\omega)$ and $2\eta+O(\omega)$ of $B$. Their sum must
be less than the exponent $1-2\eta+O(\omega)$ of $BD_{\rm box}$.
Thus we want $3\eta<1-2\eta$, i.e.\ $\eta<.20$. Taking $\eta=.19$
leaves room for the losses in the derivative estimates.

With $T=H^{-1.19}$ we choose $\delta=H^{-.18}$ so that
\[
 N^{1/3}\delta=o(1),\qquad TH^{.8}=o(\delta^2),\qquad
 TH^{1.005+\omega}=o(\delta).
\]
The first bound is needed for the contraction in dimension
three. The other two correspond to the sums up to degree $2N$
and above it, respectively.

For $\alpha_s=\alpha/s$, real $\beta_s=O(S+1)$ and fixed
rational shifts $\nu,\mu_0$, consider the pairs
\begin{equation}\label{tool:primary-window}
 b\in2\Z+\nu,\quad B\le b\le2B,\qquad
 a\in\Z+\mu_0,\quad
 \rho=a-\alpha_s b^2-\beta_s,\quad |\rho|\le D_{\rm box} .
\end{equation}
Let $t=b/B$, $v=\rho/D_{\rm box}$ and $\|\cdot\|_{\rm box}$
be the supremum norm on $[1,2]\times[-1,1]$. For polynomials
of bounded degree this is equivalent to the maximum modulus of
the coefficients and to the supremum norm on any fixed enlargement
away from $t=0$. Since $2D_{\rm box}<1$, $b$ determines $a$, so
Lemma~\ref{eh:lem:ajhash} applies with $x=(b-\nu)/2$, $y=0$ and $L=1$.

For the spectral problem we choose $\nu=n/2-1$,
$\mu_0=c/2-1/4-\epsilon_B/2$ and $N=b-\nu$. Then
$a\asymp B^2/s\asymp H$ and $N\asymp B$, so
$U(X)=X+N/(HX)\ll1$ throughout the range of
Lemma~\ref{mh:sv:phase}. Recall that $p=\pi^2$.
For $i\le2N$ we have $\mathcal L(a,m)=a-m/2+P(m)$, where
\begin{equation}\label{mh:sv:lowphase}
 P(m)=\frac{m^2-c^2}{2pa}+\frac{m^4}{24p^2a^3}
             +\frac{w m^2}{2\pi p a^2}+O(H^{-2+3\omega}).
\end{equation}
This follows by expanding \eqref{mh:sv:series} at $z=0$, since
$F_1(0)=-c^2/(2p)$ and $G(z)=wz^2/(2\pi p)+O(z^4)$.
For even $i$, the phase grid for $P(m)$ is $\Z+1/2$.
Equating $b^2/(2pa)$ to $s/2$ gives the parabola
$a=\alpha_s b^2$ in \eqref{tool:primary-window}. To cancel
the next terms in \eqref{mh:sv:lowphase}, we choose $\beta_s$
and restrict $\rho$ by
\begin{equation}\label{mh:sv:box}
 \beta_s=s/12-c^2/(sp)+w/\pi,\quad -D_{\rm box}\le\rho\le-D_{\rm box}/2 .
\end{equation}
We call the pairs $(b,a)$ satisfying \eqref{tool:primary-window}
and \eqref{mh:sv:box} the \emph{candidate pairs at level $s$}.
For each such pair, $P(b)=s/2-s\rho/(2a)+O(H^{-2+3\omega})$,
so \eqref{mh:sv:drel} gives
$d_N/e_N^{\rm rad}\sim-\pi s\rho/(2a)\asymp T$.
In particular, $\delta_N^*>0$ and $\delta_N^*\asymp1$.

\subsection{Counting candidate pairs and estimating the low degrees}\label{sec:low-pairs}
We count the candidate pairs in residue classes for use in
Section~\ref{mh:sv:families}.

\begin{lemma}[Number of candidate pairs]\label{tool:primary-count}
For $1\le l\le H^{.005}$ each residue class of $a-\mu_0$
modulo $l$ contains $(1+o(1))BD_{\rm box}/(4l)$ candidate pairs.
\end{lemma}
\begin{proof}
Let $q_0=sl$, $\Delta=D_{\rm box}/(2l)$ and
$S_r=\sum_b\exp(2\pi\mathrm i r\alpha b^2/q_0)$, where the sum
is over all $b\in(2\Z+\nu)\cap[B,2B]$ before we impose the
condition on $\rho$. For polynomially bounded $L$,
differencing by $2j$ gives
\[
 \sum_{r=1}^L|S_r|^2\ll LB+\sum_{r\le L,\ j\ll B}
 \min(B,\|8rj\alpha/q_0\|_{\R/\Z}^{-1})
 \ll B^{o(1)}q_0(LB+Q).
\]
For the last bound use $\|x/q_0\|\ge\|x\|/q_0$, the divisor
bound for $n=rj$ and the spacing $\gg1/Q$ of $8\alpha n$
modulo one in blocks of $\lfloor Q/2\rfloor$ consecutive $n$.

The class condition selects an interval of length $\Delta$
for $\alpha b^2/q_0$ modulo one, with main term $(B/2+O(1))\Delta$.
Smooth majorants and minorants to any fixed relative precision
have Fourier coefficients $\ll_A\Delta(1+\Delta|r|)^{-A}$.
By Cauchy--Schwarz on dyadic intervals and rapid decay,
the contribution from $r\ne0$ is bounded by
\[
 B^{o(1)}(\sqrt{q_0B}+\sqrt{q_0Q\Delta})\ll H^{.254}=o(B\Delta).
\]
The result follows since the relative precision was arbitrary.
\end{proof}

\lead{The complementary degrees up to $2N$}
Of the $\sim BD_{\rm box}/4$ pairs per prime, all but
$o(BD_{\rm box})$ satisfy the second bound in \eqref{mh:eq:bifQsum}.
To prevent a single small divisor from dominating the sum over
pairs, we truncate at $H^{.8}$.

If $i\le2N$, $i\ne N$ and $Q_i\ge Y$ with $C\le Y\le H^{.8}$
for sufficiently large $C$, then
\[
 |m-\sqrt{l/s}\,b|\ll\sqrt H/Y,\qquad l\ll s\ \text{positive odd},
\]
by \eqref{mh:sv:phasebound} and \eqref{mh:sv:lowphase}, since
$m^2/(2pa)=s m^2/(2b^2)+O(H^{-1+2\omega})$.
For fixed irrational $\sqrt{l/s}$ the differences $m-\sqrt{l/s}\,b$
are separated by $\gg1/(sB)$, since $s(\Delta m)^2-l(\Delta b)^2$
is a nonzero integer for distinct pairs and
$|\Delta m+\sqrt{l/s}\,\Delta b|\ll B$. This gives
$O(1+sB\sqrt H/Y)=O(sB\sqrt H/Y)$ pairs.

If rational, $\sqrt{l/s}$ is an odd integer since $s$ is prime
and $l$ odd. The differences are integers even for half-integral
$\nu$, and nonzero since $m\ne b$ and $m<3b$. Each occurs
$O(B)$ times. As $b$ determines $a$, summing over $l$ gives
$O(s^2B\sqrt H/Y)$ triples $(b,a,i)$. Dyadic summation gives
\[
 \sum_{b,a,i}\min(1+Q_i,H^{.8})\ll s^2B\sqrt H\log H=o(BD_{\rm box} H^{.8}).
\]
For all but $o(BD_{\rm box})$ pairs the inner sum is below
$H^{.8}$, so no term was truncated and the sum of the $L_i$
is at most $TH^{.8}=H^{-.39}=o(\delta^2)$.

\subsection{Curves and derivatives on the lattice}
\label{eh:s3}\label{eh:s6}
To use $b,a$ as free coordinates in the sampling lemma, we bound
the number of pairs on a plane curve. Here and in the next
subsection we allow $|\rho|\le D_{\rm box}$.

Let $j_1/k_1$ be the convergent of $8\alpha$ with denominator
$Q$ and $j_2/k_2$ its predecessor. Consider the change of variables
\[
 Z_i=8sk_i a-j_i b^2-\lfloor8sk_i\beta_s\rfloor,\qquad
 R_0=sQD_{\rm box}\ge B^{.81}.
\]
Since $|8\alpha k_i-j_i|<1/Q$, the affine map
$(t^2,v)\mapsto(Z_1,Z_2)$ has entries $O(R_0)=O(B^{.811})$.
Its determinant has modulus $8sB^2D_{\rm box}=8R_0B^{.81}$,
so the inverse linear part has entries $O(B^{-.81})$.

We assign weights one and two to $b$ and $a$, respectively.
If $g$ is an integral polynomial of weighted degree $J=2h+\iota$,
$\iota=0,1$, then
\begin{equation}\label{mh:sv:lower}
 \|g(Bt,\alpha_s B^2t^2+\beta_s+D_{\rm box}v)\|_{\rm box}
 \gg_J B^{\iota+.80h}.
\end{equation}
Separating parities gives $g=g_0(Z_1,Z_2)+b g_1(Z_1,Z_2)$.
Since $|j_1k_2-j_2k_1|=1$, some coefficient of degree $h$ in
$g_\iota$ has modulus at least $(8s)^{-h}$. By equivalence of
norms, the coefficients of either parity in $t$ are bounded
by a constant times the norm in \eqref{mh:sv:lower}.
Applying the inverse linear map to the leading terms gives an
upper bound of $O_J(B^{-\iota-.81h})$ times this norm for the
same coefficient. This proves~\eqref{mh:sv:lower}.

\begin{lemma}[Pairs on a curve]\label{eh:cover}
A plane curve of degree $D$ contains $O_D(B^{.55})$ pairs in~\eqref{tool:primary-window}.
\end{lemma}
\begin{proof}
In the $(Z_1,Z_2)$-plane the image has bounded degree and the
points lie on a fixed grid in a square of side $L\ll B^{.811}$.
On a line there are $O(L)$ nonzero difference vectors. Each
determines a nonzero difference $b^2-\tilde b^2$, with
$B^{o(1)}$ representations by factorisation after clearing
fixed denominators. Counting pairs gives $O(L^{1/2}B^{o(1)})$
points on the line.

By B\'ezout's theorem the nonlinear part splits into boundedly
many points and strictly convex or concave monotone arcs. On
each arc the successive chords have distinct vectors and total
length $O(L)$. At most $O(L^{2/3})$ vectors have length at most
$L^{1/3}$, and the same bound holds for longer chords by total
length. Now $2(.811)/3<.55$.
\end{proof}

\begin{proposition}[Derivatives in the base coordinates]\label{eh:primary-jets-area}
Consider a dominant generically finite family over $(b,a)$ with
the complexity and height bounds of Section~\ref{eh:s2}.
Suppose the samples lie in the \'etale locus, have polynomial
size, belong to a fixed grid and project to pairs
in \eqref{tool:primary-window}. Fix an integer $j\ge1$ and
$u,L>0$. Let $f$ be a rational function of the grid coordinates
of bounded complexity and polynomial height, and let $P$ be a
real polynomial of degree at most $j$ in $t,v$. Both are fixed
before we select the samples for the height inequality. Then,
except on $O(B^{\lambda-c})$ projected pairs, where $c=\min(u,e)/10$,
\begin{align}
 L_j&\le B^{u(2j-1)},\label{eh:denbound}\\
 |\partial^\gamma f|&\le B^{u|\gamma|}(|f|+B^{-L}),
 \qquad 1\le|\gamma|\le j,\label{short:jet}\\
 \|P\|_{\rm box}&\ll_j B^{uj}|P(t,v)|.\label{short:poly}
\end{align}
Here $L_j$ is the common denominator of all derivatives of
the sample coordinates of orders $1$ through $j$ with respect
to $b,a$. In \eqref{short:jet} the derivatives are with respect
to $t,v$, and we allow rational approximations to any prescribed
inverse power of $B$.
\end{proposition}

\begin{proof}
Suppose an estimate fails on at least $B^{\lambda-c}$ projected
pairs. Select one such sample per pair and group values,
derivatives and denominators $L_j$ dyadically into $B^{o(1)}$
classes. On a largest class apply Lemma~\ref{eh:lem:ajhash} with
$\Pi=B^{\lambda-4c}$ and $x=(b-\nu)/2$.
Lemma~\ref{eh:cover} excludes the first alternative.

Modulo common differentials,
$\theta=db\wedge da=BD_{\rm box}\,dt\wedge dv$ has norm
$O(BD_{\rm box})$, using rational approximations as in
Section~\ref{eh:s2}. Hence \eqref{eq:ratio} with $J=\varphi=1$ and
$r=1$ gives
\[
 B^{-o(1)}\le\mathcal V\le B^{4c+o(1)}
\]
up to an arbitrarily small loss in the exponent from the common
data. Equation~\eqref{eh:jet} now gives~\eqref{eh:denbound}.

Replacing $dt$ or $dv$ by $df$ in $\theta$ gives $J=f_t$ or
$f_v$ and a form of norm $O(BD_{\rm box}(|f|+B^{-L}))$.
Since $4c<u/2$, \eqref{eq:ratio} bounds the first derivatives
by $B^{u/2}(|f|+B^{-L})$. With sufficiently high initial
precision, iteration gives \eqref{short:jet}.

For \eqref{short:poly} normalise $\|P\|_{\rm box}=1$, round
the coefficients and apply the derivative estimates with
$L'>uj+1$. Taylor expansion at the sample gives
$1\ll_j B^{uj}(|P(t,v)|+B^{-L'})$, as required.
\end{proof}

\subsection{Finite covers}\label{eh:s4}\label{eh:s5}\label{eh:s7}\label{eh:sec:ajbp}\label{eh:s8}
For a grid coordinate algebraic over $(b,a)$, sufficiently
many samples force the higher derivatives to vanish by
Proposition~\ref{eh:primary-jets-area}. We apply the resulting
polynomial representation to $m$, then to $(m,k)$ in
Section~\ref{mh:sv:families}.

\begin{theorem}[Finite covers]\label{eh:coverth}\label{tool:polynomial-degree}
Consider an irreducible surface over $\Q$ with the complexity
and height bounds of Section~\ref{eh:s2}. Suppose that its
projection onto the $(b,a)$-plane is dominant and generically
finite. If a set of points on the surface lies on a fixed grid,
has coordinates of polynomial size and projects to at least
$B^{\lambda-e/40}$ pairs in \eqref{tool:primary-window}, then
every coordinate is a polynomial in $b,a$.
If its values at the samples are $O(B^2)$, its weighted degree
is at most four.

If the samples project to $B^{\lambda-o(1)}$ pairs, the coefficients
of each polynomial have common denominator at most $B^{o(1)}$,
and its box norm is at most $B^{o(1)}$ times the largest absolute
value at the samples.
\end{theorem}

\begin{proof}
By Lemma~\ref{eh:cover} every proper subvariety of bounded degree
projects to $O(B^{.55})$ such pairs. Thus vanishing on
sufficiently many samples implies identical vanishing for
rational functions of bounded complexity.

Let $Y$ be a coordinate of the surface. By
\eqref{eh:denbound}--\eqref{short:jet} with $u=2e$, we may
discard $O(B^{\lambda-e/10})$ projected pairs so that all
derivatives of $Y$ in $b,a$ through a fixed order $j$ have
common denominator $O(B^{4ej})$ at each remaining sample.
The corresponding derivatives in $t,v$ are $O(B^{C+2ej})$,
where $C$ is independent of $j$.

For indeterminates $z_1,z_2$ define
\[
 \mathcal D=\sum_{r=1}^2 z_r(8sk_r\partial_b+2j_r b\partial_a).
\]
For large fixed $L$, apply the $d_L=\binom{L+2}2$ derivatives
in $b,a$ of orders zero through $L$ to the columns
$\mathcal D^i\partial_a^{h-i}Y$, $0\le i\le h\le L$.
In $t,v$ the coefficients of $\mathcal D,\partial_a$ and
their derivatives are $O(B^{.195}),O(B^{.385})$, respectively.
For $\mathcal D$ this holds coefficientwise in $z_1,z_2$ since
$sQ/B+B/(QD_{\rm box})\ll B^{.195}$.

We claim that the determinant vanishes identically in $z_1,z_2$.
Changing rows from derivatives in $t,v$ to those in $b,a$
multiplies it by $(BD_{\rm box})^{-d_LL/3}$, since the chain
rule gives successive symmetric powers of the Jacobian on
the diagonal of a block triangular matrix. Before the change,
entries in column $(h,i)$ are
$O_L(B^{C+4eL+.195i+.385(h-i)})$ coefficientwise, with $i$ and
$h-i$ each averaging $L/3$. In the original coordinates the
coefficients share a denominator $D\ll_L B^{8eL}$ by the bound
through order $2L$ and the fixed grid. Thus each coefficient
of the determinant times $D^{d_L}$ is an integer of modulus
\[
 \ll_L B^{d_L(C+12eL-(\lambda-.58)L/3)} .
\]
Since $(\lambda-.58)/3>12e$, this tends to zero for sufficiently
large fixed $L$. Thus all coefficients vanish at the remaining
samples and hence identically.

At $(z_1,z_2)=(k_2,-k_1)$ we have $\mathcal D=\pm2b\partial_a$,
so the columns correspond to $b^i\partial_a^hY$ up to constants.
For each $h$ use column operations to replace $b^i$ by $(b-b_*)^i$,
setting $b_*=b$ only after differentiation. Grouping rows by the
number of $b$-derivatives and columns by $i$ gives a block
triangular matrix. Up to factorials the diagonal blocks are the
Wronskian matrices of $\partial_a^iY,\ldots,\partial_a^LY$ with respect to $a$.

At a pole of $a$ on the curve over the algebraic closure of the
$\partial_a$-constants, let $t$ be a local parameter. Then
$\partial_a=(da/dt)^{-1}\partial_t$ strictly increases the order.
If $\partial_a^LY\ne0$, the functions in each Wronskian have
distinct orders. Their Wronskian in $t$ has leading coefficient
the product of their leading coefficients times the Vandermonde
determinant of their orders, hence is nonzero. Changing to $a$
only multiplies it by a nonzero factor, a contradiction.
Thus $\partial_a^LY=0$.

Returning to $t=b/B$ and $v=\rho/D_{\rm box}$, we have
\[
 B\partial_b=\partial_t-2\alpha_s B^2t\partial_v/D_{\rm box}.
\]
Both terms commute with $\partial_v$. Since $\partial_v^LY=0$,
only terms with fewer than $L$ occurrences of the second
operator contribute to $(B\partial_b)^jY$. Hence
$B^j\partial_b^jY\ll_j B^{C+2ej+3L}$.
For fixed $j$ large enough that $j>C+6ej+3L$, the denominator
bound forces $\partial_b^jY=0$, first at the retained samples
and then identically. The two partial derivations commute, so
every Taylor coefficient of $a$-order at least $L$ or $b$-order
at least $j$ vanishes. At a rational \'etale sample $(b_0,a_0,\ldots)$
the completed local ring is $\Q[[b-b_0,a-a_0]]$. The Taylor series
of $Y$ there is a rational polynomial. Injectivity of the map to
the completion gives this identity on the irreducible surface.

Suppose $Y$ has ordinary degree $l>0$. Taylor expansion at a
sample bounds the common denominator of its coefficients by
$O_l(B^{4el})$. Since $Y$ has degree at most $2l$ in $t,v$,
\eqref{short:poly} bounds its box norm by $O_l(B^{4el})$ times
the largest absolute value at the samples. If these values are
$O(B^2)$, applying \eqref{mh:sv:lower} after clearing denominators
gives $\iota+.80h\le2+8el+o(1)$. As $l\le J=2h+\iota$, we must
have $J\le4$. When the samples project to $B^{\lambda-o(1)}$
pairs we may repeat the last argument with $u>0$ arbitrarily
small, giving the stated bounds. The constant case is immediate.
\end{proof}

\subsection{The turning point and the evanescent region}\label{mh:sv:primary}\label{mh:sv:phases}
For each pair in \eqref{mh:sv:box}, let $\mathcal G$ consist
of the degrees $i\in\mathcal I$ with $i>2N$ and
$m=i+\nu\le R-R^{1/3+\rho_T}$.

\begin{proposition}[Degrees outside $\mathcal G$]\label{mh:sv:low}
For all but $o(BD_{\rm box})$ pairs at each level, the conditions
of Proposition~\ref{mh:prop:bifQnonlinear} hold if we omit the
degrees in $\mathcal G$ from the first bound of \eqref{mh:eq:bifQsum}.
Moreover, $v_i\asymp1$ on $\mathcal G$.
\end{proposition}
\begin{proof}
For $i\le2N$ we use Section~\ref{sec:low-pairs}. Near the turning
point the zeros of the Airy function or its derivative give a
correction of order $a^{1/3}$. For $q<0$ a zero above it may have
a correction of order $1/a$. The same count applies to both.

\lead{Counting points near the two curves}\label{new:thin}
For fixed $\xi_1,\xi_0$, let $Z=m-\xi_1a-\xi_0$. Consider
the two inequalities
\[
 \left|Z-Ca^{1/3}\right|\ll H^{-.32}\quad(1\ll|C|\ll H^{.001}),
 \qquad
 \left|Z-\tau/a\right|\ll H^{-1.005}\quad(\tau\text{ fixed}).
\]
Round constants to within $H^{-10}$ and let $P=Z^3-C^3a$
or $P=aZ-\tau$, respectively. Since $|P|/|P_m|\ll H^{-.32}$,
replacing $dm$ by $dP/P_m$ in $db\wedge da\wedge dm$ gives a
bound $O(BD_{\rm box}H^{-.32})$ per sample. As $BD_{\rm box}\ll
H^{.31}$, Section~\ref{eh:s2} gives a polynomial relation of
bounded degree among $b,a,m$. By Theorem~\ref{eh:coverth}, apart
from $O(B^{\lambda-e/40})$ pairs, the solutions lie on a
bounded number of polynomial graphs $m=m(b,a)$.

For $C,\tau$ nonzero let $Y=Z/(CH^{1/3})$ or $Y=HZ/\tau$,
respectively. On any graph containing more than
$B^{\lambda-e/40}$ pairs, \eqref{short:poly} with $u=2e$ gives,
uniformly on the box,
\[
 Y^3=a/H+o(1)\qquad\text{or}\qquad (a/H)Y=1+o(1).
\]
Equivalence of norms bounds the coefficients of $Y$. At $v=0$
pass to a subsequence on which $Y$ converges to a polynomial
and $a/H$ to a positive multiple of $t^2$. This is impossible
since $t^2$ is neither a cube nor a unit in the polynomial ring.

When $\tau=0$, a positive proportion of pairs satisfying the second
inequality would give $\|Z\|_{\rm box}\le H^{-1.005+o(1)}$ on one
graph. Since $\partial_v=D_{\rm box}\partial_a$, we have
$|m_a-\xi_1|\ll H^{-.8}$ throughout the box. For each fixed
$u>0$ choose a sample on this graph outside the exceptional
set in \eqref{eh:denbound} with $j=1$. Letting $u\downarrow0$
diagonally gives a rational value of $m_a$ of height $H^{o(1)}$,
since $m_a$ is bounded. We exclude this approximation below for
the value of $\xi_1$ arising in the evanescent region.

\lead{Orders near the turning point}\label{mh:sv:airy}
For $0\le u=(R-m)/m^{1/3}\ll H^{\rho_T}$ define
\[
 V(u)=m^{1/3}J_m(m+m^{1/3}u),\qquad
 A(u)=2^{1/3}\operatorname{Ai}(-2^{1/3}u).
\]
At $u=0$, $(V,V')=(A,A')+O(H^{-2/3})$ by
\cite[(10.19.8) and (10.19.12)]{DLMF}.
Each fixed solution of $Y''+2uY=0$ satisfies $Y=O(1)$ and
$Y'=O(\sqrt{1+u})$, since $(Y'^2+2uY^2)/u$ is decreasing for
$u>0$. Bessel's equation gives
$|V''+2uV|\ll m^{-2/3}(|V'|+u^2|V|)$. In a fixed basis of
solutions of the Airy equation the coefficient vector for
$(V,V')$ therefore satisfies a linear system with matrix norm
$O(m^{-2/3}(1+u)^3)$, using constancy of the Wronskian.
Integration gives $(V,V')=(A,A')+O(H^{-2/3+15\rho_T})$.

In units of $R^c m^{-1/3}$ we have $g_i=V$ and
$g'_i=m^{-1/3}V'+cV/R$. Let $D_*=\cD+\epsilon_B m^{-1/3}$.
Since $W_i\ll D_*$ and $e_i^{\rm rad}=O(1)$,
if $Q_i\ge H^{2/3-\rho_T}$ then Taylor expansion gives
\[
 (1-\epsilon_B)A(u+q m^{-1/3})+\epsilon_B A'(u)
     =d_i/D_*+O(H^{-2/3+16\rho_T})=O(H^{-2/3+16\rho_T}).
\]
The derivative of the function on the left is bounded away from
zero wherever this estimate holds. Indeed, $A(0)A'(0)\ne0$ by
\cite[(9.2.3)--(9.2.4)]{DLMF} and $(A'^2+2uA^2)'=2A^2$.
Where $A$ is this small, $2uA^2=o(1)$ and hence $|A'|\gg1$.
Where $A'$ is this small, $u\gg1$ and $|A''|=2u|A|\gg\sqrt u$.
Consequently, for some positive zero $v_*$ of $A$ or $A'$,
respectively, we have
\[
 |m-\pi a+\theta-q+v_*(\pi a)^{1/3}|
                 \ll H^{-1/3+20\rho_T}.
\]
Sturm comparison and interlacing give $O(H^{3\rho_T/2})$ choices
of $v_*$. For each choice the first inequality above applies
with $C=-v_*\pi^{1/3}$. Since $\rho_T<e/10^4$, the total number
of pairs excluded is $O(H^{3\rho_T/2}B^{\lambda-e/40})
=o(BD_{\rm box})$.

\lead{The evanescent region}\label{mh:sec:bifQev}\label{mh:prop:bifQev}
For $i\in\mathcal I_{\rm fin}$ with $m\ge R$,
Section~\ref{eh:evanescent} gives $Q_i\ll1$ when $\cD>0$ and
$q\ge0$. When $\cD=0$ we have $g_i'/g_i\gg(1+m-R)/R$ and
hence $Q_i\ll1+N/(1+m-R)$. In either case the contribution
to the first bound in \eqref{mh:eq:bifQsum} is $O(TH)$,
including the $O(H^{1/3+\rho_T})$ orders near the turning point.

For $q<0$ let $y=-1/q$, $P=\sqrt{1+y^2}$ and recall $d=n-1$.
By monotonicity $\psi=g_i'/g_i$ can be close to $y$ only near
$m/R=P$, where the approximation in \eqref{mh:eq:bifQevric}
has $m$-derivative comparable to $1/R$. Equating it to $y$ gives
$\Xi=y-U_1(y)/R+(U_1'U_1-U_2)(y)/R^2+O(R^{-3})$.
Substitution into $m=R\sqrt{1+\Xi^2}$ and expansion of $R$
give $m=m_*+O(H^{-2})$, where
\begin{equation}\label{mh:eq:bifQevtau}
 m_*=\pi Pa-P\theta-\frac{yU_1(y)}{P}+\frac{\tau}{a},\quad
 8\pi P^3 y^4\tau=2+(3-2d)y^2+y^4-2d^2y^6-d(d+2)y^8.
\end{equation}
For $\tau\ne0$ the second counting estimate gives
$|m-m_*|>H^{-1.005}$ for all but $o(BD_{\rm box})$ pairs.
If $\tau=0$, \eqref{mh:eq:bifQevtau} makes $P$ algebraic.
By Mahler's transcendence measure, nonzero integer polynomials
of fixed degree and height $B^{o(1)}$ have modulus at least
$B^{-o(1)}$ at $\pi$ (Nesterenko \cite[Theorem~6, p.~132]{Nesterenko}).
Evaluating the minimal polynomial of $P$ at $m_a/\pi$ and
clearing denominators therefore excludes the above approximation
to $\xi_1=\pi P$, giving the same separation.

We choose $e_*\in\mathcal I$ nearest to $m_*-\nu$. Since
$P\le A_*/8$, we have $e_*+\nu\le A_*R/2$ for sufficiently
large $R$, as required in Section~\ref{mh:sec:bifQnonlinear}.
Since $P>1$, $v_i\asymp1$ for $m\le R$. Also
$|e_*+\nu-m_*|\le1$, so for $i\in\mathcal I\setminus\{e_*\}$
we have $j=|i-e_*|\ge2$ and $|m-m_*|\ge j-1\ge j/2$.

The $O(H^{-2})$ error in the location of the root is
$o(H^{-1.005})$. The derivative estimate near $P$ and monotonicity
away from $P$ therefore give $|\psi-y|\gg j/R$ for
$i\in\mathcal I_{\rm fin}\setminus\{e_*\}$ with $m\ge R$.
For these degrees $W_i\ll(N+j)/R$, so $v_iL_i\ll T(1+R/j)$.
At $e_*$ we have $|\psi-y|\gg H^{-2.005}$ and $W_{e_*}\ll(N/R)^2$.
Summing gives a total contribution of
$O(T(R\log H+H^{1.005+\omega}))\ll\delta$.
\end{proof}

\section{The sum over oscillatory degrees}\label{sec:osc}
For each candidate pair $(b,a)$ we vary the Bessel order $m$
and compare the phase with a grid point $k$. We recall the
notation from Sections~\ref{sec:plane} and~\ref{sec:higher}.
\begin{center}
\begin{tabular}{@{}ll@{}}
\toprule
Candidate pair & $b=N+\nu,\quad B\le b\le 2B,\quad R=R_a$\\
Position in the strip & $\rho=a-\alpha_s b^2-\beta_s,\quad
 -D_{\rm box}\le\rho\le-D_{\rm box}/2$\\
Remaining degrees & $\mathcal G=\{i\in\mathcal I:i>2N,\ i+\nu\le R-R^{1/3+\rho_T}\}$\\
Order and phase index & $m=i+\nu,\quad k\in\Z+3/4-\epsilon_B/2$\\
Phase variables & $z=m/a,\quad X=(1-z^2/\pi^2)^{1/2}$\\
Term in the sum & $1+Q_i=1+W_i|e_i^{\rm rad}/d_i|$\\
\bottomrule
\end{tabular}
\end{center}
To prove Theorem~\ref{mh:vq:main}, it suffices to find, for
arbitrarily large $H$ as in \eqref{tool:scale}, a prime $s\in[S,2S]$
and a candidate pair satisfying the conclusion of
Proposition~\ref{mh:sv:low} and
\begin{equation}\label{eq:remaining-sum}
             \sum_{i\in\mathcal G}(1+Q_i)\le H^{1.005}.
\end{equation}
Indeed, $v_i\asymp1$ on $\mathcal G$, so the contribution to
the first bound in \eqref{mh:eq:bifQsum} is $O(TH^{1.005})=o(\delta)$.
The remaining size conditions follow from
$N^{1/3}\delta+TN^2+TN^3/R=o(1)$.

A single large term or many smaller ones can violate
\eqref{eq:remaining-sum}. We count quadruples $(b,a,m,k)$
with $Q_i$ large and $k$ the nearest grid point to
$\mathcal L(a,m)$. We first bound their number on algebraic
surfaces. If \eqref{eq:remaining-sum} fails for every pair outside certain
polynomial graphs, Section~\ref{eh:s9} gives a hypersurface
containing many quadruples. Its generic fibre over $(b,a)$ is
a curve in $(m,k)$ which, after rescaling, has high order of
contact with the graph of the phase. Varying $b,a$ then gives a
condition on the Taylor coefficients contradicting
Lemma~\ref{lem:rigidity}.

\subsection{Order of contact with the Bessel phase}\label{mh:vq:jets}
For $i\in\mathcal G$ and $k$ on the phase grid, consider first
\[
 |f|\le H^{-\Lambda},\qquad f=k-\mathcal L(a,m),\qquad\Lambda=1.001.
\]
\lead{Rational approximation on strips}
On each dyadic range $X\asymp X_0$ we use strips
$|z-z_0|\le H^{-h}X_0^2$ with $h>0$ fixed. For sufficiently
small $\kappa$, $1-z^2/p$ varies by at most half its central
value on $|z-z_0|\le\kappa X_0^2$. The functions in
\eqref{mh:sv:series} are analytic there with polynomial bounds
in $H$. As in the planar case, Taylor expansion and rounding
give rational approximations to $f$ and its derivatives of any
fixed order to within any prescribed inverse power of $H$.

We compute all the Taylor coefficients from the same rational
approximations to $z_0,X(z_0),\pi,q,\theta$ and the inverse
trigonometric functions at the centre. These are the only extra
coordinates needed in the common data. By the algebraic formulae
for the derivatives, the rounding error on a smaller disc is at most
$H^C$ times the largest error in these coordinates, with $C$
independent of the truncation degree. Thus we can fix the number and height
bounds of these coordinates before choosing $h$, although the
degree depends on $h$. We hold the common data fixed when
differentiating.

\lead{The residue field}\label{sharp:reduction}
For each real expression $a_H$ we pass to a subsequence on
which its sign is fixed and its exponent
\[
 \lim_{H\to\infty}\frac{\log|a_H|}{\log H}
\]
exists in the extended real line, with $\log 0=-\infty$.
We do this diagonally for the countable family of expressions
used below, including their sums, products and quotients where
defined. If we subsequently use a limiting exponent $\sigma$
to form $H^\sigma$, we include it in the family and pass to a
further subsequence, preserving all previous limits.

In the ring of expressions of exponent at most zero, those of
negative exponent form a convex ideal. The quotient is an ordered
field since the reciprocal of any expression of exponent zero
also has exponent zero. We refer to the quotient map as
\emph{reduction}. For example, $H^{-1}$ reduces to zero, whereas
$1/\log H$ has nonzero reduction. For complex coefficients we adjoin
$\mathrm i$ to the residue field.

Recall that $F(z)=f_*(z/\pi)$. If $1-x^2>0$ in the residue
field, then $1-x^2$ has exponent zero. Each fixed derivative
of $f_*$ is therefore bounded by $H^{o(1)}$, so the reduced
Taylor coefficients are independent of the representative
of $x$. As $t=\arccos x\downarrow0$,
\[
 f_*(\cos t)=\sin t-t\cos t=t^3/3+O(t^5).
\]
Consequently $f_*^2$ is analytic in $t^2$ and hence in $1-x$,
with leading term $8(1-x)^3/9$. The plane curve $v^2=f_*^2(x)$
has a cusp at $(1,0)$. We measure contact by the order of vanishing
of the difference, comparing the squares of the functions at the cusp.

\begin{lemma}[Order of contact]\label{mh:lem:contact}
Let $P,Y$ be polynomials of degree at most $r$ over the residue
field or its complexification, with $P$ nonconstant. At a point
where $P$ takes a real value in $(-1,1)$, the order of vanishing
of $Y-f_*(P)$ is at most $3r$, and at most four if $r=2$.
At a point where $1-P$ and $Y$ vanish to orders $2l$ and $3l$,
respectively, with $l\ge1$, the order of vanishing of
$Y^2-f_*(P)^2$ is at most $3r+l$. In either case, if the order
exceeds $2r$, the point belongs to the field generated by the
coefficients of $P$ and $Y$.
\end{lemma}
\begin{proof}
We translate the point to zero and denote $f_*$ by $f$.
It follows from \eqref{eq:slope} that
\[
 d\big((1-x^2)f'\big)=f\,dx-3x\,df=d(xf)-4x\,df .
\]
Substitute $x=P$ and replace $f(P)$ by $Y$ in the last expression.
Choose the constant in $I=PY-4\int P\,dY$ so that $I$ agrees with
$(1-P^2)f'(P)$ at zero. If $Y-f(P)$ vanishes to order $K>0$,
the two primitives agree to order at least $K$. The polynomials
\[
 \mathcal R=(1-P^2)Y'-P'I,\qquad D_1=P'\mathcal R'-P''\mathcal R
\]
have degrees at most $3r-2$ and $4r-4$, respectively, since the
terms of highest possible degree cancel. For $B=Y'/P'$ we have
\[
 D_1/P'^3=(1-P^2)dB/dP-Y+PB ,
\]
which is independent of the constant of integration. If $D_1=0$,
then $Y$ satisfies \eqref{eq:slope} with independent variable $P$.
Lemma~\ref{lem:slope} gives $Y=c_0P$. This is impossible at the
cusp. At a regular point $f''\ne0$, so $c_0x-f(x)$ has a zero
of order at most two and $c_0P-f(P)$ one of order at most $2r$.

Suppose $D_1\ne0$. At a regular point $\mathcal R$ vanishes to
order at least $K-1$. At the cusp, since $3l\le r$, we need only
consider the case where $Y^2-f(P)^2$ vanishes to order greater
than $6l$. Choose the sign of $f(P)$ to match the leading
coefficient of $Y$. The difference
of the squares then has order $K+3l$. Since $1-P^2$ and $P'$ have
orders $2l$ and $2l-1$, $\mathcal R$ vanishes to order at least
$K+2l-1$. Both bounds follow from $\deg\mathcal R\le3r-2$.

Let $m$ be the order of vanishing of $P-P(0)$. The corresponding
lower bounds on the order of $D_1$ are $K+m-3$ at a regular
point and $K+4l-3$ at the cusp. Hence, if the order in the
statement exceeds $2r$, then $D_1$ has a root of multiplicity
at least $2r-1$. Since $\deg D_1\le4r-4$, there is only one
such root. The formula for $D_1/P'^3$ shows that in the original
variable $D_1$ is defined over the coefficient field of $P,Y$.
The squarefree part of the greatest common divisor of $D_1$ and
its derivatives through order $2r-2$ is linear over this field.

It remains to sharpen the bound at a regular point when $r=2$.
If $P'(0)=0$, the coefficient of $t^4$ in $f(P(t))$ is nonzero
since $f''(P(0))\ne0$. Otherwise we rescale $t$ so that
$P=x_0+t+ct^2$. For the cubic coefficient to vanish we need
$c=-f'''/(6f'')$ at $x_0$. The coefficient of $t^4$ is then
\[
 \frac{3f''f^{(4)}-5(f''')^2}{72 f''}
 =\frac{3+x_0^2}{72(1-x_0^2)^{5/2}}\ne0 .
\]
\end{proof}

\lead{Rescaling the parameter}\label{new:dilate}
Squaring the phase removes the fractional power at the turning
point. We use the following argument with accuracies $H^{-1}$ and
$H^{-2-\rho_T}$ in Sections~\ref{mh:sv:families} and~\ref{mh:vq:bridge},
respectively.

Let $A,Z$ be Laurent polynomials of bounded degree in $y$.
Consider a point with $|y|\asymp1$, or zero if both are
polynomials. For $X=H^{-\zeta+o(1)}$, $0\le\zeta\le1/3-\rho_T/2$,
suppose that at this point, up to factors $H^{o(1)}$ and also
after any fixed number of differentiations,
\begin{equation}\label{direct:dil}
 A-\pi\ll X^2,\qquad Z\ll X^3,\qquad
 Z-F(A)\ll H^{-1},\qquad Z^2-\mathcal P(A)\ll H^{-\mu},
\end{equation}
where $0\le A<\pi$ and $\pi-A\asymp X^2$ at the point.
Here $\mu>0$ and $\mathcal P$ is the sum of $F^2$ and finitely
many functions analytic up to and including both endpoints,
each multiplied by a coefficient of negative exponent.

All nonconstant coefficients of $A,Z$ have negative exponent.
For $\zeta>0$ this follows from the first two bounds in
\eqref{direct:dil}, since finitely many derivatives determine
the Laurent coefficients. For $\zeta=0$, let $U$ be the reduction
of $A/\pi$. Since $X^{-1}=H^{o(1)}$, the bound on $Z-F(A)$ and
its derivatives gives equality of the Taylor series of $f_*(U)$
and the reduction of $Z$, again denoted by $Z$.
If $U$ is nonconstant, \eqref{eq:slope} with $s=dZ/dU$ gives
\[
 (1-U^2)\,ds=(Z-Us)\,dU,\qquad (Z-Us)^2=1-U^2 .
\]
These identities hold in the function field. Indeed we may
clear $U'$ before reduction and divide by it afterwards.
This contradicts Lemma~\ref{lem:slope}. Thus $U$ is constant,
and $dZ=f_*'(U)\,dU$ implies that $Z$ is also constant.

Returning to the original polynomials, let $D$ be the largest
positive index in $A$ or $Z$. When the maximum below has finite
exponent, it defines $\sigma>0$ by
\[
 H^{-\sigma+o(1)}
    =\max_{1\le j\le D}\max(|[y^j]A|,|[y^j]Z|)^{1/j}.
\]
Suppose $2D\sigma<\mu$. After the change of variable $y=H^\sigma t$,
$A/\pi$ and $Z$ reduce to polynomials $U$ and $V_0$ of maximum
degree $r\ge1$. We claim that
\begin{equation}\label{mh:effective-lower}
 V_0^2=f_*(U)^2\quad\text{through all indices }j\sigma<\mu,
 \qquad r\sigma\ge 3\mu/10 .
\end{equation}
Expand the analytic functions in $\mathcal P$ about $[y^0]A$.
Each further power of $A-[y^0]A$ contributes $O(H^{-c})$ for
some $c>0$, also after any fixed number of differentiations.
We can thus truncate with error $O(H^{-\mu})$ and recover the
Laurent coefficients using sufficiently many derivatives.
The substitution $y=H^\sigma t$ multiplies the coefficient of
index $j$ by $H^{j\sigma}$, so the error reduces to zero for
$j\sigma<\mu$. Negative powers disappear under reduction, leaving
only finitely many Taylor terms at each index. This proves the
first assertion in \eqref{mh:effective-lower}. If $U$ were
constant, $V_0^2$ would be constant through degree $2D$,
contrary to $r\ge1$.

At a regular point, $V_0(0)=f_*(U(0))\ne0$, so the order of
$V_0-f_*(U)$ is at least $\mu/\sigma$. Lemma~\ref{mh:lem:contact}
gives $3r\sigma\ge\mu$. At the cusp let $m=\ord(1-U)$. If
$V_0=0$, then $3m\sigma\ge\mu$. Otherwise the first nonzero
term of $V_0$ has degree $3m/2$, and the difference of the
squares has order at most $3r+m/2\le10r/3$ by
Lemma~\ref{mh:lem:contact}. This proves \eqref{mh:effective-lower}.

\subsection{Near resonances on algebraic surfaces}\label{mh:sv:families}
Throughout this subsection $(b,a)$ is a candidate pair,
$m=i+\nu$ with $i\in\mathcal G$, and $k$ lies on the phase
grid of Lemma~\ref{mh:sv:phase}. The restriction $i>2N$ is
essential. For the distinguished degree $i=N$ we have $m=b$ and, since $s$ is odd,
$k=a-b/2+s/2$ lies on the phase grid. By \eqref{mh:sv:lowphase}
and \eqref{mh:sv:box}, $|f|\asymp H^{-1.19}$ on this graph
for every candidate pair.

Let $\sigma_0=\omega/1000$. At a given level, consider the graph
of a pair $(m,k)$ of rational polynomials in $b,a$ of weighted
degree at most four. We call the graph \emph{exceptional} if
$|f|\le H^{-\Lambda}$ on it for at least
$BD_{\rm box}H^{-\sigma_0}$ distinct candidate pairs.

\begin{proposition}[Near resonances on surfaces]\label{mh:sv:surface}
Fix $\omega>0$ sufficiently small. On any surface of bounded
complexity in $(b,a,m,k)$, the quadruples above with
$|f|\le H^{-\Lambda}$ outside the exceptional graphs project to
$O(BD_{\rm box} H^{-\sigma_0})$ pairs per level. For all but
at most $S^{1/2}$ levels, at least a proportion $1/7-o(1)$ of
the candidate pairs remain after removal of the pairs for which
$|f|\le H^{-\Lambda}$ on an exceptional graph.
\end{proposition}
We obtain $1/7$ by excluding at most six residue classes of modulus at least seven.
\begin{proof}
For the first assertion apply Theorem~\ref{eh:coverth} to the
components dominating the $(b,a)$-plane, which have finite
generic fibre, and Lemma~\ref{eh:cover} to the others.
Indeed $B^{\lambda-e/40}=o(BD_{\rm box}H^{-\sigma_0})$.

\lead{Classification of the exceptional graphs}
Fix the boundary data, $n$ and $\rho_T$. We claim that for
every sufficiently small $\omega>0$ and all sufficiently large
$H$ depending on $\omega$, every exceptional graph has the form
\[
 m=A b^2/s+Ca+E,\qquad k=A'b^2/s+C'a+E'.
\]
If $A\ne0$, the coefficients satisfy \eqref{eq:graph-margins}
below. If $A=0$, then $A'=0$ and $0<C<\pi$. There are at most
six graphs of the latter type per level, each restricting $a-\mu_0$
to one residue class of modulus at least seven.

Suppose the claim fails. Choose $\omega_j\downarrow0$ with
failures at arbitrarily large scales for each $\omega_j$.
At most seven graphs at one level suffice to exhibit a failure.
We choose such a scale $H_j$ with $\omega_j\log H_j\ge j$.
Then $S=H^{o(1)}$ and
each chosen graph contains $BD_{\rm box}H^{-o(1)}$ samples.
The order of the limits matters since for fixed $\omega$ we
would lose a fixed power of $H$.
For any finite list of derivative orders, degrees and accuracies,
choose $u>0$ in Proposition~\ref{eh:primary-jets-area} and let
$c_0=\min(u,e)/10$. For $h<c_0/10$ and $j$ sufficiently large
that $\sigma_0=\omega_j/1000<c_0/10$, the total number of
exceptions over all strips is
\[
 O(H^h\log H\,B^{\lambda-c_0})=o(BD_{\rm box}H^{-\sigma_0}).
\]
The exponent $c_0$ is independent of the degree of the Taylor
polynomial, so we can choose this degree after $h$. We increase
the lists and let $u\downarrow0$ along a subsequence of the
$\omega_j$, choosing $H_j$ sufficiently large at each stage
to apply Lemma~\ref{lem:fixed-model}. The estimates involving
$H^{o(1)}$ in the classification are all along this subsequence.

\subsubsection{Bounding the weighted degree}
By interpolation and Lemma~\ref{eh:cover}, each chosen graph has
coefficients of polynomial height. The end of the proof of
Theorem~\ref{eh:coverth} with $u\downarrow0$ gives denominators
at most $H^{o(1)}$ and box norms at most $H^{1+o(1)}$. Some
dyadic range $X=H^{-\zeta+o(1)}$ contains $BD_{\rm box}H^{-o(1)}$
samples. On each strip we use \eqref{short:jet} for $f,\pi-m/a$
and \eqref{short:poly} for polynomial coefficients in $(t,v)$.

Let $a_0=b^2/(sp)$. Restrict the graph to the two parabolas
$t=y$, $v=v_*+c_*y^2$, $v_*=0,1$, through a selected sample.
On each, $A=m/a_0$ and $Z=k/a_0$ are Laurent polynomials with
indices between $-2$ and $2$ satisfying \eqref{direct:dil} with
$\mathcal P=F^2$ and $\mu=1$. Indeed $a-a_0=O(H^{o(1)})$,
and each fixed derivative of $X^2$ is $O(X^2 H^{o(1)})$ at
the sample. Since $HX^3$ grows at least as a positive power of $H$,
replacing $a$ by $a_0$ in the denominators and omitting lower-order
phase terms gives an error of at most $H^{-1+o(1)}$.

If the largest weighted degree is $2+i$ with $i=1$ or $2$,
a nonzero homogeneous part $g$ of this weight satisfies
\[
 g(Bt,a_0+D_{\rm box}v)/a_0=t^i P(v/t^2).
\]
Since the coefficients of $g$ have common denominator at most
$H^{o(1)}$, \eqref{mh:sv:lower} with $\beta_s=0$ gives a box
norm of at least $B^{1.80-o(1)}$ for the numerator if $i=1$
and $B^{1.60-o(1)}$ if $i=2$. As $a_0\asymp H$, the quotient
has box norm at least $H^{-.1i-o(1)}$.
On either parabola the coefficient of $y^i$ is $P(c_*)$.
Terms involving $\beta_s$, the offset $v_*$ or a lower weight
contribute only smaller powers of $y$. Applying \eqref{short:poly}
to $P((v-v_*)/t^2)$ after clearing powers of $t$ gives
$|P(c_*)|\ge H^{-.1i-o(1)}$. Thus $\sigma\le .1$.
As $r\le D\le2$, we have $2D\sigma<1$ and $r\sigma\le .2$,
contradicting \eqref{mh:effective-lower} with $\mu=1$.

In fact $(\pi-A)/X^2$ reduces to a constant on each parabola,
where $X$ in the denominator is evaluated at the sample.
For $\zeta=0$ this follows from Section~\ref{mh:vq:jets}.
For $\zeta>0$ let $U,W$ denote the reductions of
$(\pi-A)/X^2,Z/X^3$, respectively. The expansion at the cusp
gives $W^2=c_1 U^3$ with $c_1>0$. Neither Laurent polynomial
has positive powers, and $W$ has a pole of order at most two at
zero. A pole of $U$ would have even order and force a pole of
order at least three in $W$. Thus $U$ is constant.

\subsubsection{Eliminating the linear terms}
At a fixed level, the bound on the weighted degree gives
\[
 m=A b^2/s+C a+M b+E,\qquad
 k=A' b^2/s+C'a+M'b+E',\qquad z=m/a,
\]
where $A$ now denotes a coefficient. Define
$z_0=C+pA$, $K_0=C'+pA'$, $J=E-pA\beta_s$ and
$J'=E'-pA'\beta_s$. Thus $m=z_0a+Mb+J-pA\rho$.
The coefficients of $y^{-1},y^{-2}$ in $m/a_0$ on the two
parabolas are $spM/B$ and $sp(E+C\beta_s+CD_{\rm box}v_*)/B^2$.
Both have negative exponent after division by $X^2$. Subtracting
the $y^{-2}$ coefficients for $v_*=0,1$ gives
\[
 |M|B+|E+C\beta_s|+|C|D_{\rm box}\ll H^{1-\eta}X^2
\]
for some $\eta>0$. At the sample $m/a_0$ is bounded and
$a-a_0=\beta_s+\rho=O(H^{o(1)})$. Hence
$m/a_0=z_0+(Mb+E+C\beta_s+C\rho)/a_0$ implies $z_0=O(1)$.
Since $J=E+C\beta_s-z_0\beta_s$ and $pA=z_0-C$, it follows
that $|z-z_0|/X^2=O(H^{-\eta'})$ throughout the box for some
$\eta'>0$.

Let $Y=spM^2$ and $\xi=J-pA\rho$. Evaluate $X$ and the phase
functions at $z_0$. At fixed $\rho$ we expand $\mathcal L-k$
in $(Mb+\xi)/a$, using
$a^{-1}=sp b^{-2}(1+sp(\beta_s+\rho)b^{-2})^{-1}$.
The preceding bound allows a finite truncation with uniform
error at most $H^{-\Lambda}$. After clearing negative powers,
\eqref{short:poly} bounds the Laurent coefficients in
$b/B,\rho/D_{\rm box}$ by $H^{-\Lambda+o(1)}$. Hence the
coefficient of $b^{-j}\rho^l$ is $O(B^j D_{\rm box}^{-l}
H^{-\Lambda+o(1)})$. Comparing $b^2,b,\rho,1$ respectively
gives, up to factors $H^{o(1)}$,
\begin{align}
 K_0-F&\ll H^{-1-\Lambda},& M'-F'M&\ll H^{-.5-\Lambda},\label{mh:sv:centers}\\
 A'-AF'&\ll H^{.19-\Lambda},& J'-F'J-G-F''Y/2&\ll H^{-\Lambda}.\notag
\end{align}
For $j\ge2$ the expansion of $a^{-j}F_j$ starts at $b^{-2j}$,
so only $aF$, $G$ and $F_1/a$ contribute to the next two coefficients.
\[
\begin{array}{c@{\qquad}l}
\toprule
 j & [b^{-j}](\mathcal L-k)/(sp)\\
\midrule
 1 & M\bigl(F''\xi+G'+F'''Y/6\bigr)\\[3pt]
 2 & \dfrac{F''}{2}\xi^2+G'\xi+F_1
       +\dfrac{Y}{2}\bigl(F'''\xi+G''-(\beta_s+\rho)F''\bigr)
       +\dfrac{F^{(4)}}{24}Y^2\\
\bottomrule
\end{array}
\]
Setting $\rho=0$ in the second row and completing the square in
$J$, we obtain from $F^{(4)}/F''-3(F'''/F'')^2=1/(pX^2)$ that
\begin{equation}\label{mh:sv:quadratic}
 \frac{F''}2\left[\left(J+\frac{F'''}{2F''}Y\right)^2
   +\frac{Y^2}{12pX^2}-\beta_sY\right]
       +G'J+G''Y/2+F_1\ll H^{1-\Lambda+o(1)}.
\end{equation}
The coefficients of $\rho$ in the first row and $\rho^2$ in the
second give, after restoring the factor $sp$,
\[
 sp^2 M F'' A \ll H^{.69-\Lambda+o(1)},\qquad
 sp^3 F'' A^2 \ll H^{1.38-\Lambda+o(1)}.
\]
Since $F''\ge1/p$ and the denominators of $M,A$ are at most
$H^{o(1)}$, the first estimate forces $MA=0$. The second gives
$|A|\le H^{.1895+o(1)}$.

If $A=0$, then $z_0=C$ is rational of subpolynomial height,
so $X^{-1}=H^{o(1)}$ by Mahler's estimate. In
\eqref{mh:sv:quadratic} the two squares have coefficients at least
$H^{-o(1)}$ and all other coefficients are bounded by $H^{o(1)}$.
Completing the squares in $J,Y$ with $J=E$ gives
$|E|+|M|\le H^{o(1)}$. By \eqref{mh:sv:centers}, $A'=0$.
If $M\ne0$, the same estimates and $X=F-z_0F'$ give
\[
 X(C)=C'-CM'/M+O(H^{-\eta''})
\]
for some $\eta''>0$. The rational number on the right has
subpolynomial height. Substituting it for $X(C)$ in
$p(1-X(C)^2)=C^2$ contradicts Mahler's estimate unless $C=0$.
In that case $m=Mb+E$ and $i>2N$ imply $M>3/2$. However,
at $z_0=0$, multiplying \eqref{mh:sv:quadratic} by $2p$ gives
\[
 E^2+(M^2-1)(c^2+s^2pM^2/12)=o(1).
\]
This contradiction gives $M=0$ when $A=0$, and hence $C>0$
since $m=Ca+E>2N+\nu$ and $|E|\le H^{o(1)}$.
When $A\ne0$, $M=0$ follows from $MA=0$. In both cases
\eqref{mh:sv:centers} and the denominator bound for $M'$
imply $M'=0$, and $Y=0$.

When $A\ne0$, the bounds we need at fixed $\omega$ are
\begin{equation}\label{eq:graph-margins}
\begin{aligned}
 \max(|A|,|C|,|A'|,|C'|)&\le H^{.1905},&
 -1<z_0<\pi,\quad X(z_0)&\ge H^{-1/3},\\
 |K_0-F(z_0)|&\le H^{-1.995},&
 |A'-AF'(z_0)|&\le H^{-.810}.
\end{aligned}
\end{equation}
Indeed, the bound on $z-z_0$ gives
$X(z_0)\asymp X(z)\gg H^{-1/3+\rho_T/2}$. The remaining estimates
follow from \eqref{mh:sv:centers} and the bound on $A$, since
$F,F'$ are bounded on $[-1,\pi]$.

\subsubsection{The number of affine graphs}

For $A=0$, we have $0<C<\pi$, $A'=0$ and $C,E,C',E'$ rational
of subpolynomial height. Such rationals represent a subfield $K$
of the residue field of Section~\ref{sharp:reduction}. Nonzero
differences have exponent zero, so reduction is injective on these
sequences. By Mahler's estimate, $p=\pi^2$ is transcendental over $K$.

Distinct graphs at a given level have distinct slopes $C$.
Indeed $C,E$ determine $C',E'$ by \eqref{mh:sv:centers}.
If two values of $E$ occurred for the same $C$, subtraction
would give $F'(C)\in K$, hence $X(C)=C'-CF'(C)\in K$.
This contradicts $p(1-X(C)^2)=C^2$ since $C\ne0$.

Let $x=C^2$, $y=E/C$, $g=y^2-n^2/(4x)$, $t=\theta/\pi$ and
$U=1+q^2(1-x/p)$. The expression $2pXU F_1(C)/x$ is rational
in $x$ with at most linear growth at infinity and possible simple
poles only at $0,p$ by \eqref{mh:sv:F1}.
Since $F_1(0)=-n^2/(8p)$, it equals
\[
 -\frac{n^2U}{4x}-\frac{\gamma}{p-x}+L(x),
 \qquad L\text{ affine},
\]
where the coefficient of $X^{-3}$ gives $\gamma=5/12$
for $\cD>0$ and $-7/12$ for $(0,1)$.
Since $\Lambda>1$, multiplication of \eqref{mh:sv:quadratic}
by $2pXU/x$ followed by reduction gives
\begin{equation}\label{sharp:pole}
 \frac{\gamma}{p-x}=U(g+2ty)-2qy/\pi+L(x).
\end{equation}
The right sides lie in the $K$-span of the six coefficients
of $1,x,y,xy,g,xg$, which are common to all graphs at this
level. For distinct $x=C^2$ the left sides are independent over
$K$, since any relation would be an identity in $p$ by
transcendence, contrary to uniqueness of partial fractions.
Hence there are at most six affine graphs per level.

\lead{Residue classes}
Let $l=\operatorname{lcm}(\den(C/2),\den(C'))$.
The grid conditions on $m,k$ restrict $a-\mu_0$ to a single
residue class modulo $l$. We claim that $l\ge7$. If $l\le6$,
we can pass to a subsequence with $l$ and $C=2j/l$ fixed.
By \eqref{mh:sv:centers}, the integers $lC'$ converge to
$lF(C)$, so $lF(C)$ is an integer. Let $R(z)=F(z)-1+z/2$.
Bounding $1/X$ between one and its chord on $[0,z]$ and
integrating $F''$ twice gives
\[
 \frac{z^2}{2p}\le R(z)\le\frac{z^2}{6p}(2+1/X).
\]
In particular $6R(5/3)<1$, $6F(7/3)<1$ and $.20<F(2)<.23$,
using $3.14<\pi<3.15$. If $j<l$, then $C\le5/3$ and
$0<lR(C)<1$, contradicting $lR(C)=lF(C)-l+j\in\Z$.
If $j>l$, then $C\ge7/3$ and $0<lF(C)<1$. Finally for $j=l$
the bounds on $F(2)$ also exclude an integer. This proves the
classification.

\subsubsection{Counting the exceptional levels}\label{sharp:two}
Now fix a sufficiently small $\omega>0$ and let $H\to\infty$.
By \eqref{eh:denbound} with $j=2$ and
$u=\omega/10$, each exceptional graph has a sample satisfying
the denominator bound since $B^{-\omega/100}=o(H^{-\sigma_0})$.
The second derivatives in $b$ and first in $a$ give a common
denominator $d_*\le 2B^{3u}\le S^{1/4}$ for $A/s,C/2,A'/s,C'$.

Suppose at least $S^{1/2}$ prime levels admit a graph with
$A\ne0$. Choose one per level. At least $S^{1/4}$ have the same
$d_*$. In this argument $A,C,U,Y$ denote the integers
$d_*A,d_*C,d_*A',d_*C'$, respectively. With $z=C+pA$ and $\Phi(z)=d_*F(z/d_*)$,
\eqref{eq:graph-margins} and $d_*\le S^{1/4}$ show that
these integers are $O(H^{.191})$ and
\[
 f=Y+pU-\Phi(z)\ll H^{-1.99},\qquad g=U-A\Phi'(z)\ll H^{-.809}.
\]
The two convergents of $8\alpha$ from Section~\ref{eh:s3} give,
for scalars or differentials $v,w$,
\[
 L_i(v,w)=j_i v+8k_i w\ll H^{.596}|v+pw|+H^{-.595}|w|.
\]
Suppose two graphs have equal ratios $U/A$. Their values of
$z$ differ by $O(H^{-.809})$, since $\Phi''\gg1/d_*$ and
$s\mid A\ne0$. The corresponding integers $L_i(C,A)$ then
differ by $O(H^{-.21})$, so they coincide for $i=1,2$.
The two integers determine $A$. Since $|A|=O(H^{.191})$,
only $O_\omega(1)$ primes $s\ge H^\omega$ can divide it.

For any fixed $0<h<\omega/8$, some strip in $z/d_*$ as in
Section~\ref{mh:vq:jets} therefore contains
$\gg_\omega S^{1/4} H^{-h}/\log H$ distinct ratios. Analyticity
extends the strip construction to $-1\le z/d_*\le0$. Since
the number of ratios tends to infinity, Lemma~\ref{lem:fixed-model}
gives $\ell$ ratios algebraically independent on the fixed model
over the common data, including $d_*$ and the convergents.

Consider the forms $v=A\,dY-U\,dC$ and $w=A\,dU-U\,dA$.
Modulo the common differentials,
$v+pw=A\,df-g\,dz\ll H^{-.808}$ and $w\ll H^{.382}$.
Thus the integral forms $L_i(v,w)$ have norm $O(H^{-.21})$.
By algebraic independence the exterior product of the forms
$w=A^2d(U/A)$ with the common differentials is nonzero. Since
the change of basis from $v,w$ to $L_1,L_2$ is invertible,
multilinearity gives a nonzero product with one of $L_1,L_2$
per sample.

Since $A\ne0$, the forms $L_1,L_2,dA,dC$ span the differentials
of each sample. Hence we can extend the product to a nonzero form
of top degree. The factor from $dA,dC$ is $O(H^{.192})$, even if
both occur, since $dA\wedge dC=dA\wedge dz$ and $\|dz\|\ll d_*$.
Thus each sample contributes $O(H^{-.21+.192})$ to the bound
on the norm. For sufficiently large $\ell$, this contradicts the
lower bound from Proposition~\ref{prop:V}.

At every remaining level the modulus $l$ of an affine graph
divides its $d_*$. Hence $7\le l\le S^{1/4}\le H^{.005}$.
There are at most six classes, so Lemma~\ref{tool:primary-count}
bounds the fraction of pairs in their union by $6/7+o(1)$.
\end{proof}

\subsection{Counting large terms in the sum}\label{mh:vq:bridge}
Fix $\omega$ as in Proposition~\ref{mh:sv:surface} and choose
one of the $\gg S/\log S$ primes in $[S,2S]$ outside the
$S^{1/2}$ possible exceptions. After excluding pairs with
$|f|\le H^{-\Lambda}$ on exceptional graphs and the exceptions
in Proposition~\ref{mh:sv:low}, at least
$1/7-o(1)$ of the candidate pairs remain. Suppose all violate
\eqref{eq:remaining-sum}.

\subsubsection{A hypersurface containing many near resonances}\label{mh:single-projection}\label{mh:projection}
For each pair arrange the $Q_i$, $i\in\mathcal G$, in decreasing
order. For some power of two $L_*\ge1$ the first $L_*$ terms
exceed $H^{1.004}/L_*$. Otherwise every block of ranks
$L_*,\ldots,2L_*-1$ contributes at most $H^{1.004}$, giving
$O(H+H^{1.004}\log H)=o(H^{1.005})$ in \eqref{eq:remaining-sum}
since $|\mathcal G|\ll H$. By \eqref{mh:sv:phasebound} and
$U(X)\ll1$, each of the first $L_*$ terms gives a distinct pair
$(m,k)$ satisfying
\begin{equation}\label{joint:threshold}
 |f|=|k-\mathcal L(a,m)|\ll L_*H^{-1.004}.
\end{equation}
Of the $O(\log H)$ choices of $L_*$, one applies to
$BD_{\rm box}H^{-o(1)}$ pairs $(b,a)$. Retain exactly $L_*$
quadruples per pair. Then any $BD_{\rm box}L_*H^{-o(1)}$ of
them project to $BD_{\rm box}H^{-o(1)}$ distinct pairs.

We apply Lemma~\ref{tool:two-covers} at scale $H$ with
$H^{\lambda_{\rm w}}=BD_{\rm box}L_*$, passing to a subsequence
on which $\lambda_{\rm w}$ converges. By interpolation as in
Section~\ref{eh:s2}, it suffices to consider irreducible
subvarieties over $\Q$ of dimension at most two, bounded degree
and polynomial height. Those not dominating the $(b,a)$-plane
project to curves or points and hence contain $O(B^{.55}L_*)$
quadruples by Lemma~\ref{eh:cover}.

Consider a dominant surface. If $L_*\le H^{.002}$,
\eqref{joint:threshold} gives $|f|\ll H^{-1.002}$, hence
$|f|\le H^{-\Lambda}$. Proposition~\ref{mh:sv:surface} gives
$O(BD_{\rm box}H^{-\sigma_0})$ projected pairs, each with at
most $L_*$ preimages. If $L_*>H^{.002}$, the fibres are bounded
off a curve of bounded degree, giving $O(BD_{\rm box}+B^{.55}L_*)$
quadruples. In each case the power saving is independent of the
degree bound.

For the strip estimate the free coordinates are $(b,a,m,k)$.
After clearing the fixed grids, we use $(b,m)$ as the two
distinguished coordinates in Lemma~\ref{eh:lem:ajhash}, with
$L=L_*$ and $\Pi=BD_{\rm box}L_* H^{-3h}$. In the exterior
product with $db,da$, we can replace $dm,dk$ by $d(m-\pi a),df$.
Including the auxiliary differential, we obtain the bound
\[
 O\left(\frac{BD_{\rm box}}{\Pi}\,HX^2\,L_*H^{-1.004}\right)
 =O(H^{3h-.004}X^2)
\]
per sample. This tends to zero as a negative power of $H$ for
$3h<.004$. By Lemma~\ref{tool:two-covers}, an irreducible
hypersurface contains $BD_{\rm box}L_*H^{-o(1)}$ quadruples.
It dominates the $(b,a)$-plane by Lemma~\ref{eh:cover}.

\lead{The generic fibre}
The generic fibre over $\Q(b,a)$ is a curve in $(m,k)$.
Suppose it is not geometrically integral. The Galois group acts
transitively on the geometric factors, each normalised to have
the same nonzero coefficient equal to one. The locus where they
degenerate or coincide projects to a curve in $(b,a)$, and
intersections of distinct factors lie in a proper closed subset
of the hypersurface. We can exclude both by the preceding bounds.
Each remaining rational point lies on exactly one component.
Galois invariance therefore makes the corresponding normalised
coefficients rational at this pair $(b,a)$.

These coefficients define a generically finite cover of the
$(b,a)$-plane. After multiplication by a common polynomial
denominator they are integral over the ring generated over $\Z$
by the base coordinates with their fixed denominators cleared.
Their rational specialisations are then integers. Elimination
bounds the complexity and heights. Since the cover projects onto
at least $BD_{\rm box}H^{-o(1)}$ candidate pairs,
Theorem~\ref{eh:coverth} makes the coefficients after clearing
denominators polynomials in $b,a$. This gives a factor over
$\Q(b,a)$, contradicting transitivity on more than one factor.

Both $m$ and $k$ vary on this curve. Otherwise we apply
Lemma~\ref{eh:lem:ajhash} with $b$ and the varying coordinate,
taking $L=L_*$. If $m$ is constant on the fibre, $k$ is unique
by \eqref{joint:threshold} since $L_*=O(H)$. If $k$ is constant,
Lemma~\ref{mh:sv:phase} gives $|\partial_m\mathcal L|\asymp X$.
In either case, replacing the differential of the varying
coordinate by $df$ gives a bound of $O(H^{3h-1.004}/X)$
per sample after adjoining the auxiliary integer. This contradicts
Proposition~\ref{prop:V}.

Let $M,K$ be the coordinate functions on the curve, with values
$m,k$ at the sample. We mark their poles and apply
Lemma~\ref{eh:lem:ajhash} with free coordinates $(b,a,m)$,
distinguished coordinates $(b,m)$ and precision
$\Pi=BD_{\rm box} L_* H^{-\tau}$. Since $M$ varies, the curve
is generically finite over the $m$-line. A polynomial relation
of bounded degree among the three free coordinates would therefore
restrict the samples to a proper algebraic subset of the
hypersurface, contrary to the estimate for surfaces.

In the notation of Section~\ref{eh:s11}, $U=BD_{\rm box}$.
Since the power saving on proper algebraic subsets is uniform,
Lemma~\ref{lem:marked-height} excludes $2g-2+s_\infty>0$
for sufficiently small $\tau$. Since $s_\infty\ge1$, the curve
has genus zero and one or two marked points. With one mark
the coordinates are polynomials in a parameter $T$ over
$\Q(b,a)$. With two marks they are Laurent polynomials over
the field of definition of the marks. In the latter case
$\Pi\le U H^{o(1)}$, so $L_*=H^{o(1)}$ as $\tau\downarrow0$.

Besides differentiating along the curve we shall project the
same samples to $(b,a,\widehat w)$ as in Section~\ref{eh:s9}.
The projected form has norm $O(H^\tau)$ per sample.

For each finite list of derivatives, fix the approximation
accuracy, then choose $\epsilon$ in \eqref{eh:trunc} and $\tau$
sufficiently small and $\ell$ sufficiently large. Choose the strip
exponent $h$ smaller than $\tau$ and the exponents in the power
savings. Before sampling we group the derivatives dyadically.
In the Laurent case we do the same for the terms of nonzero
index with both labellings of the poles, and for their common
denominator at each point. For each fixed list there are
$O(H^h(\log H)^C)$ classes, including the choice of strip.
A largest class contains at least $BD_{\rm box}L_*H^{-h-o(1)}$
quadruples. Since $h<\tau$, we can sample from this class with
precision $\Pi$ by Lemma~\ref{eh:lem:ajhash}. As in
Section~\ref{eh:s2}, we increase the derivative orders and let
$h,\tau,\epsilon\to0$ along a diagonal sequence. The class then
contains $BD_{\rm box}L_*H^{-o(1)}$ quadruples.

\subsubsection{Repeated prime factors}\label{eh:s13}
To treat conjugate poles and the orders of vanishing in
Section~\ref{mh:pv:transport}, we use the fact that
Proposition~\ref{prop:V} counts each prime once for the whole tuple.

Let $x$ denote the candidate pair with the fixed grid denominators
cleared. Before selecting the tuple, fix a finite list of primitive
squarefree integral polynomials $P$ of bounded degree and polynomial
height. Their coefficients may vary with the scale and belong to the
common data, as do those of the rational functions below and the
irreducible factors of their numerators and denominators.
For a generic projected tuple, $P(x_i)\ne0$ for all $i$.

\begin{lemma}[Repeated prime factors]\label{tool:primary-gcd}\label{eh:sqfree}
Given $\epsilon>0$, for sufficiently small $\tau$ and sufficiently
large $\ell$ depending on $\epsilon,\tau$, each polynomial in the
list satisfies
\begin{equation}\label{eh:trunc}
 Z=\prod_i |P(x_i)|,\qquad
 Z/\operatorname{rad}(Z)\le B^{\ell\epsilon},
\end{equation}
where $\operatorname{rad}(Z)$ is the product of the distinct
prime divisors of $Z$.
\end{lemma}
\begin{proof}
Assume $d=\deg P>0$. Since $P(X)=\sum_\alpha c_\alpha X^\alpha$
is primitive with a bounded number of coefficients, the extended
Euclidean algorithm gives integers $u_\alpha$ of polynomial
height with $\sum_\alpha u_\alpha c_\alpha=1$. We include
them in the common data. The identity holds on the fixed model,
so the charts where some $c_\alpha$ is a unit cover the affine
locus, including all finite centres of the tuple.
On the product of a smooth model of the common data with the affine
spaces of free coordinates, $F=\prod_i P(x_i)$ has no vertical divisor.
By constructibility the generic polynomial is squarefree, so its
divisor is reduced.

We take a log resolution, adding $E=(F=0)_{\rm red}$ to the
boundary. Above these charts the top form $\Omega$ for the
projected tuple, including the auxiliary coordinates, satisfies
$\operatorname{div}F\le E+2d\operatorname{div}\Omega$, where
the orders are those of ordinary differentials.
On strict transforms this follows from reducedness.
Along an exceptional divisor the Jacobian vanishes, so
$a=\ord\Omega\ge1$. By Taylor's formula, for each $i$ some
partial derivative of $P(x_i)$ of order at most $d$ is a unit.
Applying \eqref{eq:chain} simultaneously for all $i$, starting
with logarithmic differentials, gives $\Omega^{\otimes d}/F$
up to a unit.
This tensor has order at least $-d$, and hence
$\ord F\le d(a+1)\le2da$.

At a prime $p\mid Z$ of good reduction, let $m_p=v_p(Z)$ and
let $e_p,a_p$ be the local orders of $E$ and of the ordinary
top form $\Omega$, respectively. Since $e_p\ge1$ and
$m_p\le e_p+2d a_p$, the logarithmic order satisfies
\[
 a_p+e_p\ge 1+\frac{m_p-1}{2d}.
\]
At each bad prime the error is bounded independently of $m_p$.
Indeed the divisor inequality makes $\Omega^{\otimes 2d}/F$ a
regular section of the $2d$-th canonical power twisted by $E$
above the affine locus. Clearing a fixed denominator on finitely
many charts extends this section, giving
$m_p\le e_p+2d a_p+O_p(1)$ with $e_p\ge-O_p(1)$.

In Proposition~\ref{prop:V} with the enlarged boundary the
truncated count includes only $\log p$ for each good prime
dividing $Z$. Summing the remaining orders gives
\[
 \log(Z/\operatorname{rad}Z)\le
 2d\log\|\Omega\|_\infty+o(\log B).
\]
Enlarging the boundary increases the norm by at most a constant
factor. By the projection estimate in Section~\ref{eh:s9}, we
can make $\log\|\Omega\|_\infty/(\ell\log B)$ smaller than
$\epsilon/(2d)$ by first decreasing $\tau$ and then increasing
$\ell$. This proves \eqref{eh:trunc}.
\end{proof}

We apply the lemma to the product of a fixed list of distinct
primitive irreducible polynomials. Given a nonzero common integer
$R$ of polynomial height, call a prime \emph{good} if it divides
exactly one of the values in the tuple, divides it only once
and does not divide $R$. The contribution of all other primes
to $Z$ is at most $|R|(Z/\operatorname{rad}Z)^2$. Choosing a
smaller exponent in \eqref{eh:trunc} gives a bound of
$B^{\ell\epsilon}$, even if we multiply $R$ by a further factor
of size $B^{o(\ell)}$ after selecting the tuple.

\lead{Orders modulo a fixed integer}\label{direct:residue}\label{eh:s14}
For a nonzero rational function $R$ of the base coordinates
and an integer $n_0\ge2$, factor
\[
 R=C G W_R^{n_0},
\]
where $C\in\Q^\times$, $W_R$ is rational and $G$ is a primitive
integral polynomial. The multiplicities in $G$ are the least
nonnegative residues of those in $R$ modulo $n_0$. We let the
exponents $\tau,\epsilon$ tend to zero, with $\ell$ sufficiently
large at each stage. For a nonzero rational scalar $\xi$, or a
nonzero rational element of the fibre of the log canonical
bundle, define $\Psi=\xi^{\otimes n_0}\prod_i R(x_i)$. We claim
\begin{equation}\label{direct:residuebound}
 \prod_p\max(1,\|\Psi\|_p)\le B^{o(\ell)}
 \quad\Longrightarrow\quad
 \|G\|_{\rm box}\le B^{o(1)}\|\Psi\|_\infty^{1/\ell}.
\end{equation}
Exclude the fixed bad primes, the prime divisors of the numerator
or denominator of $C$, and the poles of $\Psi$. At each remaining
good prime the model order of $\Psi$ is nonnegative and congruent
to $\sum_i v_pG(x_i)$ modulo $n_0$. Hence it is at least this sum,
which is less than $n_0$. By Lemma~\ref{tool:primary-gcd} on the
projected tuple and the bounded multiplicities in $G$, the other
primes contribute at most $B^{o(\ell)}$ to $\prod_i|G(x_i)|$.

For $\Psi$ we use its own model with the original boundary,
so the counting term vanishes. The product formula or
Proposition~\ref{prop:V} gives $\prod_i|G(x_i)|\le B^{o(\ell)}\|\Psi\|_\infty$.
Applying \eqref{short:poly} to $G$ before selecting the tuple gives
\eqref{direct:residuebound}.

\subsubsection{Rescaling the parameter on the curve}
\label{mh:sv:pairlaurent}\label{mh:sec:poleV}\label{mh:pv:strong}
Fix $(b,a)$. Differentiation along the curve will cancel the
factor $L_*$ in \eqref{joint:threshold}. Here $i$ indexes the
sample. With $\mathcal V$ as in Section~\ref{sec:angular-calculus},
define the local variable $y$ at $T_i$ by
\[
 \begin{array}{lll}
 T=T_i+\mathcal V y,& y=0\text{ at the sample},&
 \partial_y=\mathcal V\partial_T\quad\text{(one pole)},\\
 T=T_i y,& y=1\text{ at the sample},&
 y\partial_y=T\partial_T\quad\text{(two poles)}.
 \end{array}
\]
Let $A=M/a$, $Z=K/a$, $A_i=M(T_i)/a$, $X=X(A_i)$ and
$f=K-\mathcal L(a,M)$. In the notation of
Section~\ref{sec:angular-calculus},
$W/\mathcal V=\Pi/(BD_{\rm box})=L_*H^{o(1)}$.
For two poles we also have $\mathcal V=H^{o(1)}$.
Thus each differentiation in $y$ at the sample introduces a
factor $H^{o(1)}/L_*$ in the derivative estimates. We obtain
\begin{equation}\label{mh:vq:bounds}
 M-\pi a\ll H X^2 H^{o(1)},\qquad
 K\ll HX^3 H^{o(1)},\qquad f-f_i\ll H^{-\Lambda} ,
\end{equation}
where $f_i$ is the value in \eqref{joint:threshold}. The same
bounds hold for derivatives of any fixed order in $y$.

With one pole, the upper estimate for $T$ and the lower estimate
for a derivative of highest order bound $\mathcal V$ and its
reciprocal by powers of $H$. For $P=M,K$ and $j>0$,
Lemma~\ref{lem:angular-weights} gives
\[
 j!\,|[y^j]P|=\mathcal V^j|\partial_T^j P(T_i)|
 \ge H^{-o(1)}
\]
whenever the coefficient is nonzero.

With two poles, let $P=\sum_k P_kT^k$ for $P=M$ or $K$.
If there are $d$ nonzero indices, the values
$[(T\partial_T)^jP](T_i)=\sum_{k\ne0}k^jP_kT_i^k$, $1\le j\le d$,
determine the terms $P_kT_i^k$ for $k\ne0$. The matrix is
Vandermonde times the diagonal matrix with entries $k$, so
its inverse has bounded rational denominators. Thus each term
satisfies the same upper bounds and has denominator at most
$H^{o(1)}$ by Section~\ref{sec:angular-calculus}. For conjugate
poles we clear denominators in the ring of integers using the
squares of the derivatives and consider both labellings.

For the comparison along the curve alone we replace $Z$ by
$(K-f_i)/a$. This leaves all nonconstant coefficients unchanged
and has no effect on reduction since $f_i=O(H^{-.004})$.
As $HX^3\gg H^{3\rho_T/2}$, the phase expansion
\eqref{mh:sv:series} gives \eqref{direct:dil} with $\mu=2+\rho_T$.
Indeed $Z=F(A)+O(H^{-1+o(1)})$ and
\begin{equation}\label{mh:sv:fsquare}
 Z^2=F^2+2FG/a+(G^2+2FF_1)/a^2+O(H^{-\mu})
\end{equation}
where the phase functions are evaluated at $A$. By parity the
displayed coefficients are analytic at the turning point.
The error from $f-f_i$ is $O(H^{-1-\Lambda+o(1)}X^3)$.
The next two terms are of orders $H^{-3}X^{-2}$ and $H^{-4}X^{-6}$
up to factors of $H^{o(1)}$. The subsequent terms decrease in
pairs since $HX^3$ grows at least as a positive power of $H$.
The same estimates hold for each fixed derivative since the
derivatives of $A-A_i$ are $O(X^2 H^{o(1)})$.

Choose the pole at infinity to be a pole of $K$. For $D,\sigma$
as in Section~\ref{mh:vq:jets}, the coefficients of $y^j$,
$1\le j\le D$, in $M,K$ are $O(H^{1-j\sigma+o(1)})$.
Dyadic grouping of the unscaled derivatives or Laurent terms
and the common factor $\mathcal V$ give the same exponents
at every sample.

For rational poles, $D\sigma\le1$ by the lower bound on the
leading derivative or the denominator bound. For conjugate poles,
the terms of indices $D,-D$ in a coordinate of degree $D$ have
nonzero rational product with denominator at most $H^{o(1)}$.
Of the two choices of the pole at infinity we use the one with
smaller $\sigma$, or, when $D=1$, the one for which the larger
term of $K$ has positive index. Again $D\sigma\le1$. Thus
$2D\sigma<\mu$, and \eqref{mh:effective-lower} gives
$r\sigma\ge .6+.3\rho_T$.

\lead{Conjugate poles}
Suppose the poles are conjugate, and let $\sqrt R$ generate
the quadratic extension over $\Q(b,a)$ on which they are defined.
We apply \eqref{direct:residuebound} with $n_0=2$ and
$\Psi=\Omega^{\otimes2}$. Indeed
$\xi=\Omega/\prod_i\sqrt{R(x_i)}$ is rational since $dT/T$
changes sign modulo base differentials when the poles are
interchanged. The tensor $\Psi$ is regular above the affine
locus and $\|\Psi\|_\infty=H^{o(\ell)}$. By \eqref{mh:sv:lower}
the polynomial $G$ is constant, so the extension is obtained
by adjoining a quadratic constant.

We claim that $D=1$. Suppose $D>1$. The terms
$A_\pm=C_\pm T^{\pm D}$ in a coordinate of degree $D$ have
product $R=A_+A_-\in\Q(b,a)$. Apply \eqref{direct:residuebound}
with $\xi=1$ and $n_0>\deg R+2$, where $\deg R$ is the larger
of the numerator and denominator degrees. Since the denominators
of $A_\pm$ are at most $H^{o(1)}$, the coefficient bounds for
both choices of pole give
\[
 \|G\|_{\rm box}\le H^{2-2D\sigma+o(1)}\le H^{.8-.6\rho_T+o(1)}.
\]
By \eqref{mh:sv:lower}, $G$ has weighted degree at most two. A quadratic
in $b$ alone has box norm $\gg B^2$ and is excluded. Thus $G$
is constant, linear in $b$ alone, or of the form $ca+P(b)$ with
$c\ne0$. In the last two cases it remains irreducible over the
quadratic field. All multiplicities of $R$ are therefore $0$ or
$1$ modulo $n_0$. Our choice of $n_0$ makes these the actual
multiplicities, so $R=C G$.

If $G$ is constant, $A_+A_-$ is fixed at each scale. We return
to the entire dyadic class from which we chose the tuple.
The common denominator varies by at most a factor of two, so
the bound $H^{o(1)}$ at a selected sample holds throughout the
class. For each of the $H^{o(1)}$ possible denominators $d$,
$dA_+$ is a quadratic integer of prescribed nonzero norm
$d^2A_+A_-$ of polynomial size. Its principal ideal divides the
ideal generated by this norm, giving $H^{o(1)}$ possibilities by
the divisor bound. Each
ideal has $O(\log H)$ generators in the allowed range, by
uniform separation of the absolute values of real quadratic
units modulo sign, or finiteness of the units in the imaginary
quadratic case. Since $T$ varies along the
curve, each prescribed value of $A_+=C_+T^D$ defines a proper
algebraic subset of the hypersurface. Taking the field norm
gives a surface of bounded degree over $\Q$. The uniform power
saving for surfaces excludes $BD_{\rm box}L_*H^{-o(1)}$
quadruples on the union of these $H^{o(1)}$ surfaces.

If $G$ is nonconstant we include the other irreducible factors
of the norms of the factors of $C_+$ in the list of polynomials.
We exclude primes dividing the common scalars, discriminant or
denominators of the terms. By \eqref{mh:sv:lower},
\eqref{short:poly} and Lemma~\ref{tool:primary-gcd}, there is
a remaining good prime dividing some $G(x_i)$ exactly once.
At each prime above it, the valuation of $A_+$ is congruent to
$\ord_G C_+$ modulo $D$, since $T$ occurs to the power $D$.
By conjugation the same holds for $A_-$. The two valuations
are nonnegative and sum to one, a contradiction for $D>1$.

\subsection{A rigidity lemma for the rescaled polynomials}
\label{mh:vq:global}\label{mh:pv:finish}\label{sec:obstruction}

Let $\Delta=1/\sigma$. Section~\ref{mh:vq:bridge} gives
$D\sigma\le1$ and $r\sigma\ge3\mu/10$ with $\mu=2+\rho_T>2$,
so $3\Delta/5<r\le D\le\Delta$. By \eqref{mh:effective-lower},
$V_0^2$ and $f_*(U)^2$ agree through degree $2\Delta$. To
exclude such contact we use the dependence on $(b,a)$.

Let $t$ denote the parameter along the curve and $x$ the radial
variable. The coefficients are rational functions of $x$ over a
constant field of characteristic zero, extended to include the
pole labels if necessary. We use the notation
\[
 d=d_t,\qquad \mathcal E=x\partial_x,\qquad \nu_x=\ord_{x=0}.
\]
For polynomials $P,Q$ of degree at most $n$ in $t$ define
\[
 [P,Q]_n=\sum_{i=0}^n(-1)^i P^{(n-i)} Q^{(i)},\qquad
 I_j(P)=[P,P]_{2j}\quad(2j\ge\deg P).
\]
Differentiating in $t$ cancels adjacent summands, so the pairing
is independent of $t$. In particular $I_j$ is translation invariant.
If $\deg P=j$, only the middle term is nonzero.

The congruences below leave at most two positive indices of
weight zero, one twice the other. At a regular point this
reduces the problem to the quadratic case of Lemma~\ref{mh:lem:contact}.
At the cusp the phase has leading power $h^{3/2}$, where
$h=\pi(1-U)$. Thus $2F_0/F_0'\sim4h/3$ for $F_0(h)=F(\pi-h)$.
The least Laurent index in the radial identity of
Section~\ref{mh:pv:transport} will give the contradiction.

\begin{lemma}[Rigidity at the cusp]\label{lem:rigidity}
Let $\Delta\ge1$ be real and let $U,Z$ have degree at most
$\Delta$ in $t$, with $U$ nonconstant and $0\le U(0)\le1$ in
the ordered constant field. We allow complex coefficients and
assume that the real Taylor coefficients of the phase (of its
square at the cusp) at $U(0)$ are independent of $x$. Suppose that
\begin{equation}\label{eq:rigcontact}
             Z^2=f_*(U)^2 \qquad\text{through index }2\Delta .
\end{equation}
Here $t^j$ and $t^{j-1}dt$ both have index $j$, and an identity
through index $s$ means equality of the coefficients for all
integer indices $j\le s$. Suppose further that for
$3\Delta/5<j\le\Delta$,
\begin{equation}\label{eq:ordcong}
 \nu_x I_j(P)\equiv -4,-3\ \text{or }-2\pmod {2j}
 \quad(P=U,Z,\ I_j(P)\ne0).
\end{equation}
Then $U(0)=1$. Moreover, let $h=\pi(1-U)$ and let
$Q(h)=4h/3+O(h^2)$ be any power series over the constant field.
No nonconstant Laurent polynomial $Y$ supported on $|k|\le\Delta$
satisfies
\begin{equation}\label{eq:rigidminor}
 (\mathcal{E}h+Q(h))\,dY-(\mathcal{E}Y)\,dh=C\,dh
\end{equation}
through index $\Delta+\max(0,\deg Y)$ for any $C$ independent
of $t$.
\end{lemma}

\begin{proof}
Let $\alpha$ be the minimum of $\nu_x(a_j)/j$ over all nonzero
coefficients $a_j$ of positive index in either polynomial.
We assign $a_jt^j$ and $a_jt^{j-1}dt$ weight $\nu_x(a_j)-j\alpha$.
For a series of weight at least $w$, retain only terms of
weight $w$ and replace each coefficient by its leading coefficient
in $x$. This gives its part of weight $w$. The operation
is linear. For series of weights at least $w_1,w_2$, multiplying
these parts gives the part of weight $w_1+w_2$ of their product.
Taking the part of weight $w$ commutes with $d$ and replaces
$\mathcal E$ by $w+\alpha t\partial_t$ on functions.

Let $d_0>0$ be the larger of the degrees of the parts of $U,Z$
of weight zero. These satisfy \eqref{eq:rigcontact} since the
Taylor coefficients of the phase are constant in $x$. The part
of $U$ is nonconstant, or the square of the part of $Z$ would
be constant through its entire degree. At a regular point choose
the sign of the phase to match the constant coefficient of $Z$.
As in \eqref{mh:effective-lower}, Lemma~\ref{mh:lem:contact}
bounds the order of the difference of squares by $10d_0/3$,
or $3d_0$ if the part of $Z$ vanishes. Thus $d_0>3\Delta/5$.

Choose $P=U$ or $Z$ whose part of weight zero has degree $d_0$.
In $I_{d_0}(P)$ evaluated at $t=0$, each term except the middle
one contains a coefficient of index greater than $d_0$, hence
of strictly positive weight if nonzero. The middle term alone
has order $2d_0\alpha$ in $x$. It follows that
\[
  \nu_x I_{d_0}=2d_0\alpha,\qquad
  d_0\alpha\equiv-j_0\pmod{d_0},\quad j_0\in\{1,2\},
\]
where the congruence follows from \eqref{eq:ordcong} since
$d_0\alpha$ is an integer.

For every index $j$ of weight zero, $j\alpha$ is an integer
and hence $d_0\mid j_0j$. Thus the only possible positive
indices are $d_0/2$ and $d_0$. As polynomials in
$t^{d_0/\gcd(d_0,2)}$ the parts of weight zero have degree
at most two. At a regular point their order of contact in $t$
would be at most $2d_0$ by curvature in degree one and
Lemma~\ref{mh:lem:contact} in degree two. This contradicts
\eqref{eq:rigcontact}, since $d_0\le\Delta$.

Hence $U(0)=1$. If the part of $Z$ of weight zero were nonzero,
its square would start at an index at most $2\Delta$. The initial
indices of the parts of $1-U$ and $Z$ would then be in the ratio
$2:3$, which is impossible. Thus the part of $Z$ of weight zero
vanishes and that of $h$ starts at an index greater than
$2\Delta/3\ge2d_0/3$. It is therefore a monomial $ct^{d_0}$
with $3d_0>2\Delta$.

Subtract the constant term of $Y$ in \eqref{eq:rigidminor},
absorbing its radial derivative into $C$. Let $w$ be the least
weight of the remaining terms and $Y_0$ the part of weight $w$.
Comparison at index $d_0$ gives $\nu_x(C)\ge w$. At weight $w$
the terms in $\alpha t\partial_t$ cancel. Thus, through the
same indices,
\[
 Q(ct^{d_0})\,dY_0-wY_0\,d(ct^{d_0})=C_0\,d(ct^{d_0}),
\]
where $C_0$ is the part of $C$ of weight $w$.

Let $k$ be the least index of $Y_0$. Compare coefficients at
index $d_0+k\le\Delta+\max(0,\deg Y)$. The right side vanishes
at this index since $k\ne0$. A power $h^s$ in $Q$ with $s\ge2$
would require a term of index $k-(s-1)d_0<k$ in $Y_0$.
Thus only the linear term of $Q$ contributes, giving $3d_0w=4k$
even when $k=-d_0$. Since $w+k\alpha$ is an integer,
\[
 3d_0\mid (4-3j_0)k,\qquad
 0<|(4-3j_0)k|\le2|k|\le 2\Delta<3d_0 .
\]
This contradiction proves the lemma.
\end{proof}

\subsection{Variation of the base coordinates}\label{mh:pv:transport}
We vary $b,a-\beta_s$ with weights one and two, preserving
$\rho=0$. We now use $f=K-\mathcal L(a,M)$ since the subtraction
of $f_i$ in Section~\ref{mh:vq:bridge} applied only at fixed $(b,a)$.

Let $h=\pi-A$. We denote $F,G,F_j$ as functions of $h$ by
$F_0,G_0,F_j$, respectively. Define
\[
 \mathcal{E}=b\partial_b+2(a-\beta_s)\partial_a,\quad\lambda=1-\beta_s/a,\quad
 J(W)=(\mathcal{E}h)dW-(\mathcal{E}W)dh
\]
where $d$ acts along the curve at fixed $(b,a)$. A change of
parameter depending on $(b,a)$ introduces two terms that cancel
in $J(W)$. As before, $y^{j-1}dy$ has index $j$.

In the exterior products below the differentials act in all
three variables. To obtain the factor $1/L_*$ for both $df$ and
$J(f)$ we use
\[
 \chi=\iota_{\mathcal{E}}(db\wedge da)=b\,da-2(a-\beta_s)\,db=b\,d\rho-2\rho\,db.
\]
In Lemma~\ref{lem:ratio} we take $\theta=db\wedge da\wedge\varpi$.
The ratios of the two test forms to $\theta$ and the bounds on
their norms, up to factors $H^{o(1)}$, are
\[
 \begin{array}{c|c|c}
 \eta & \eta/\theta & \text{bound on }\|\eta\|_\infty\\ \hline
 db\wedge da\wedge df & \partial f & BD_{\rm box}|f|\\
 dh\wedge\chi\wedge df & J(f)/\varpi & BD_{\rm box}X^2|f|
 \end{array}
\]
where in the last column we replace $|f|$ by $|f|+H^{-L}$ for
sufficiently large $L$. Indeed $\|\chi\|_\infty\ll BD_{\rm box}$
modulo common differentials, and $h\asymp X^2$ at the sample.
Since $BD_{\rm box}/\Pi=H^{o(1)}/L_*$, Lemma~\ref{lem:ratio}
and \eqref{joint:threshold} bound the coefficient of $J(f)$ in
$dy$ or $dy/y$ by $O(H^{-\Lambda}X^2)$. Iterating the estimate
along the curve gives the same bound for derivatives of each
fixed order.

With primes denoting derivatives in $h$, let
$P_0=F_0/F_0'$ and $P=P_0(1-G_0'/(aF_0'))$. Both functions
are analytic in $h$, with $P_0\sim2h/3$ at zero. We claim that
\begin{equation}\label{mh:vq:E}
 J(K)+2\lambda P\,dK
 =-2\lambda(a\partial_a-P\partial_h)\mathcal L\,dh
      +O(H^{-\Lambda+o(1)}).
\end{equation}
Indeed, $J(\mathcal L)=-2\lambda a\partial_a\mathcal L\,dh$,
where the partial derivative is taken at fixed $h$. Substituting
$K=\mathcal L+f$ and using the bounds on $J(f)$ and $df$ gives
\eqref{mh:vq:E}.

The Euler derivative on the right and its derivatives along
the curve of each fixed order are bounded by
$O(H^{-1}X^{-1}+H^{-2}X^{-5})$ up to factors $H^{o(1)}$.
Indeed $aF_0+G_0$ contributes $F_0(G_0'/F_0')^2/a$. For odd $j$ the leading term
$(ah^{3/2})^{-j}$ cancels to relative order $O(h+a^{-1}/h)$.
For even $j$ the bound follows directly from
\eqref{mh:sv:series}. Since $dh\ll X^2H^{o(1)}$ and $dh$ has
negative exponent even when $\zeta=0$, the right side of
\eqref{mh:vq:E} is $O(H^{-1-\eta})$ for some $\eta>0$.

For each nonzero index $k$ occurring in $K$ before dilation,
define
\[
 \alpha_k=\lim\frac{\log |[y^k]K|}{\log H},\qquad
 u=1-\max_{k\ne0}(\alpha_k+k\sigma).
\]
By the coefficient bounds, $\alpha_k\le1$ and
$\alpha_k+k\sigma\le1$. Some positive index has $\alpha_k\ge0$.
This follows from the scaled derivative estimate for one pole,
the denominator bound for two rational poles, and the choice of
the pole at infinity for conjugate simple poles. Hence
$0\le u\le1-\sigma$.

After the dilation $y=H^\sigma t$, the nonconstant part of
$H^{u-1}K$ has nonzero reduction. For each index $k$ with
nonzero reduced coefficient, $0\le u+k\sigma=1-\alpha_k\le1$.
Indeed $\alpha_k\ge0$ for all nonzero terms in the rational cases.
For conjugate simple poles the term of negative index reduces
to zero, since the term of positive index was at least as large
before dilation. In particular $|k|\sigma\le1$ for each term of
the reduction.

\subsubsection{The point of contact in the new coordinates}\label{mh:pv:apolar}
We need a parameter in which the coefficients are rational in
the base coordinates and the Taylor expansion and radial
identity hold at the same point.

\lead{Choice of affine parameter}
In the polynomial case let $B_0\asymp\mathcal V H^\sigma$ be
a power of two. Choose $P=M$ or $K$ for which the degree after
reduction is $r$. Since $2r>D$, we can define
\[
 T_c=\frac{[P,TP']_{2r-1}}{[P,P']_{2r-1}},\qquad
 [P,P']_{2r-1}=-I_r(P),
\]
where primes here denote derivatives in $T$. Both pairings are
independent of $T$, hence rational in $b,a$. Evaluating the
same quotient for $P/H$ as a polynomial in $t=(T-T_i)/B_0$
gives $(T_c-T_i)/B_0$. The coefficients of this polynomial are
bounded by $H^{o(1)}$, and the denominator of the quotient has
nonzero reduction by the middle term in $I_r$. Thus
$|(T_c-T_i)/B_0|\le H^{o(1)}$.

In the Laurent case take $T_c=0$ and a power of two
$B_0\asymp |T_i|H^\sigma$. In either case define $z$ by
$T=T_c+B_0z$. For polynomials, contact occurs at the reduction
of $z_i=(T_i-T_c)/B_0$. For Laurent polynomials it occurs at zero
by the coefficient comparison in \eqref{mh:effective-lower}.

We now use $y$ for the second of the normalised base coordinates
$x=b/B$, $y=\rho/D_{\rm box}$. Choose a power of two
$c_u\asymp H^u$, with $c_0=1$, and let $W=c_u K/H$. We hold both dyadic scales fixed
when differentiating. The change from the dilated variable to
$z$ reduces to an invertible affine change. Hence the coefficients
in $z$ of $M/(\pi a),K/a$ and the nonconstant coefficients of
$W$ are bounded by $H^{o(1)}$. Let $\mathbb K$ denote the field
of rational functions in the reductions of $x,y$ over the field
of scalars specified in the proof below.

\begin{lemma}[Change of parameter at the point of contact]\label{lem:transport}
The point of contact $z_*$ belongs to $\mathbb K$. In the variable
$t=z-z_*$ the reduced polynomials $U,V_0$ satisfy
\eqref{eq:rigcontact} at zero. Let $h=\pi(1-U)$ and let $Y$
denote the reduction of $W$ modulo its constant term in $t$. Then
\begin{equation}\label{sharp:radial}
 (\mathcal{E}h+2P_0(h))\,dY-(\mathcal{E}Y)\,dh\ \in\ \langle dh\rangle
       \qquad (j\sigma\le 2-u),
\end{equation}
where the scalar multiplying $dh$ is independent of $t$ and common
to all the indicated indices. For $u=0$ we may retain the full polynomial $Y=(a/H)V_0$,
in which case the left side vanishes through the indicated range.
\end{lemma}

\begin{proof}
The parameter may depend on the sample. For the scalar field
we use the countable family generated by the fixed constants,
the common coefficients of the parametrisations, pole labels and
dyadic scales, including rational combinations and normalisations
of coefficient lists. The reductions of expressions of size at
most $H^{o(1)}$ generate the field. We exclude $T_i,z_i$ and
$\mathcal V$ from the generators.

At each finite stage we test all degrees, pole labels and
admissible dyadic values of $B_0,c_u$. There are at most a
fixed power of $\log H$ choices, as both scales lie between
fixed powers of $H$. In each case normalise nonzero numerators
and denominators of the rational coefficients in $x,y$ separately
to norm one. Before choosing samples, apply \eqref{short:poly}
to these polynomials and a finite list of polynomial combinations
over the scalar data, clearing scalar denominators and treating
real and imaginary parts separately. The power saving in
Proposition~\ref{eh:primary-jets-area} absorbs the logarithmic
factors. As in Section~\ref{eh:s2}, we increase the lists and
decrease the losses along a diagonal sequence.

Every polynomial in these tests with nonzero reduction has exponent
zero at the sample. Hence the reductions of $x,y$ are algebraically
independent over the scalar field. Moreover, if a rational coefficient
has size at most $H^{o(1)}$ at the sample, its numerator has norm
at most $H^{o(1)}$ when its denominator has norm one. By the
quotient rule, $\mathcal E=x\partial_x+2y\partial_y$ therefore
commutes with reduction on these functions.

For polynomials the original dilated variable is
$B_0(z-z_i)/(\mathcal V H^\sigma)$, so we must compare Taylor
coefficients in powers of $z-z_i$. For Laurent polynomials only
a rescaling is involved. Since contact exceeds $2r$,
Lemma~\ref{mh:lem:contact} recovers $z_*$ by greatest common
divisors over $\mathbb K$, whose degrees are preserved by the
embedding above. If $V_0=0$, use instead the unique root of
$1-U$ of multiplicity greater than $2r/3$. In either case
\eqref{eq:rigcontact} holds in $t$.

Let $x_0=U(0)$, $v_0=V_0(0)$ and $m=\ord_t(U-x_0)$.
At a regular point the agreement of the Taylor coefficients gives
\[
 f_*(x_0)=v_0,\qquad f_*'(x_0)=s_0:=\frac{[t^m]V_0}{[t^m]U}
                         =(dV_0/dU)(0).
\]
This holds also for $m>1$. Since $1-x_0^2\ne0$, the differential
equation \eqref{eq:slope} gives all higher derivatives as rational
functions of $x_0,v_0,s_0$. At the cusp the Taylor coefficients
of $f_*^2$ and $P_0$ are fixed. Thus all the coefficients needed
for the comparison belong to the same field.

For an affine change $T=c_1+c_2t$ depending on the base coordinates,
the chain rule gives
\[
 \mathcal{E}\big|_t=\mathcal{E}\big|_T+\frac{\mathcal{E}c_1+t\,\mathcal{E}c_2}{c_2}\,\partial_t .
\]
The extra terms in $(\mathcal E h)dW-(\mathcal E W)dh$ cancel,
both for the rational change before reduction and for translation
by $z_*$ afterwards. We never differentiate the sample location
$z_i$.

We multiply \eqref{mh:vq:E} by $c_u/H$ and compare coefficients
at the new point of contact. At index $j$ with $j\sigma\le2-u$,
the change of scale introduces a factor
$H^{u-1+j\sigma+o(1)}\le H^{1+o(1)}$. The right side therefore
reduces to zero. For Laurent polynomials we first truncate the
Taylor expansion as in \eqref{mh:effective-lower}. We retain enough
derivatives to account for the shifts of index due to the finitely
many powers in $dW$. Since $P_0G_0'/F_0'$ is analytic even at
the cusp, $\lambda P$ reduces to $P_0$.

If $u=0$, all coefficients admit reduction, giving the asserted
equality. Otherwise we subtract $[z^0]W$ before reduction.
This changes the left side by a possibly unbounded scalar multiple
of $dh$. To eliminate this scalar, we take the two-by-two minors
of the coefficients of the left side and those of $dh$, pairing
index $j$ with index $m$. Subtraction leaves the minors unchanged,
so each reduces to zero. Since $m\le D\le(2-u)/\sigma$ and
the coefficient of $dh$ at index $m$ is $-\pi m[t^m]U\ne0$,
division gives \eqref{sharp:radial} even at a ramification point.
\end{proof}

The radial variation fixes $y/x^2$. To check the congruence in
Lemma~\ref{lem:rigidity}, we include this ratio in the constant
field and work over a rational function field in $x$ with
\[
 \mathcal{E}=x\partial_x+2y\partial_y=x\partial_x\big|_{y/x^2},
 \qquad \nu_x=\ord_{x=0}.
\]

\lead{Orders of vanishing modulo $2j$}
For $3\Delta/5<j\le D$ we have $j\sigma>.6$. To verify
\eqref{eq:ordcong} for each nonzero $I_j(U),I_j(V_0)$, we use
the estimate of Section~\ref{eh:s13} modulo $2j$.
For conjugate poles $j=1$ and the invariant is a signed square,
so its order is even. Otherwise, for $P=M$ or $K$, let $P_+$
denote the sum of its terms of nonnegative degree in $T$.
We apply \eqref{direct:residuebound} with $R=I_j(P_+)$,
$n_0=2j$ and $\xi=\beta\wedge\bigwedge_i dT_i$.

For polynomials, since $2j>D$, only derivatives of positive
order occur in $I_j(P_+)$. Their total weight in each term is
$2j$, so Lemma~\ref{lem:angular-weights} applies.
For Laurent polynomials, $\xi=\Omega\prod_i T_i$ with $\Omega$
regular. Since $T_i^k P_+^{(k)}(0)=k!\,T_i^k[T^k]P$, evaluation
of the pairing at zero shows that $T_i^{2j}I_j(P_+)$ has
denominator at most $H^{o(1)}$. In either case we obtain
\[
 \|G\|_{\rm box}\le H^{o(1)}\|\Psi\|_\infty^{1/\ell}
                  \le H^{2-2j\sigma+o(1)} .
\]
Indeed the two factors of indices $k$ and $2j-k$ are bounded,
in the angular variable before dilation, by $H^{1-k\sigma+o(1)}$
and $H^{1-(2j-k)\sigma+o(1)}$, respectively.
Since $2-2j\sigma<.8$, \eqref{mh:sv:lower} implies that $G$
has weighted degree at most two. This bound persists in the normalised
coordinates, so the nonzero reduction of the normalised $G$
has order $0,1$ or $2$ in $x$.

Let $\kappa=\pi$ for $P=M$ and $\kappa=1$ for $P=K$.
Translation invariance of the pairing and the total derivative
order $2j$ give
\[
 I_j\left(\frac{P_+(T_c+B_0z)}{\kappa a}\right)
   =\frac{B_0^{2j}}{\kappa^2 a^2}\,I_j(P_+).
\]
In the Laurent case $T_c=0$ and negative powers disappear on
reduction. Translation by $z_*$ preserves the pairing. For
$R=I_j(P_+)$, normalise each factor in $R=CGW_R^{2j}$ separately
before reduction.
All reduced factors are nonzero in $\mathbb K$, so this preserves
the product up to a nonzero scalar. The $2j$-th powers have order
zero modulo $2j$, and division by $(a/H)^2$ subtracts four since
$a/H$ reduces to a nonzero constant times $x^2$. This proves
\eqref{eq:ordcong}.

\begin{proof}[Completion of the proof of Theorem~\ref{mh:vq:main}]
At a regular point of contact in Lemma~\ref{lem:transport}, $s_0\ne0$,
so $V_0$ is nonconstant and $u=0$. Consider the coefficient
of index $m$ in \eqref{sharp:radial} with $Y=(a/H)V_0$.
Since $\mathcal E(a/H)=2a/H$ and $P_0(\pi(1-x_0))=-\pi v_0/s_0$,
dividing by $(a/H)\,dh$ and evaluating at $t=0$ gives
\[
                 s_0\mathcal{E}x_0+2v_0=\mathcal{E}v_0+2v_0 .
\]
Thus $\mathcal E v_0=s_0\mathcal E x_0$. For $x_0\ne0$,
applying $\mathcal E$ to $(v_0-x_0s_0)^2=1-x_0^2$ gives
$(1-x_0^2)(\mathcal E s_0)^2=(\mathcal E x_0)^2$.
Lemma~\ref{lem:slope} implies that $x_0$ and hence $s_0$ are
constant in $x$. For $x_0=0$ the slope is already fixed.
Equation~\eqref{eq:slope} gives the same conclusion for the
higher derivatives. Lemma~\ref{lem:rigidity} thus excludes
regular contact.

At the cusp, $Q=2P_0=4h/3+O(h^2)$. The Laurent polynomial $Y$
is nonconstant and supported on $|k|\le\Delta$. Since $u\le1$
and $u+k\sigma\le1$ on its support, \eqref{sharp:radial} holds
through index $\Delta+\max(0,\deg Y)$, again contradicting
Lemma~\ref{lem:rigidity}.

Thus some candidate pair satisfies \eqref{eq:remaining-sum},
which proves Theorem~\ref{mh:vq:main}.
\end{proof}

For each radius $R$ chosen as in Section~\ref{sec:reduction},
both the ball $B_R$ and the strictly convex perturbation
constructed in Section~\ref{sec:solve} admit the prescribed Cauchy
data at frequency one. This proves Theorem~\ref{thm:main}.

\pdfbookmark[1]{References}{refs}

\end{document}